\documentclass[A4paper,10pt]{article}

\usepackage[numbers]{natbib}
\usepackage{graphicx}
\usepackage{algorithm,algorithmic}
\usepackage{setspace}
\usepackage{rotating}
\usepackage{xcolor}
\usepackage{amsmath}
\usepackage{enumerate}
\usepackage{hyperref}
\usepackage{authblk}
\usepackage{geometry}
\usepackage{indentfirst}
\usepackage{amssymb}
\usepackage{subfigure}
\usepackage{nicefrac}
\usepackage{bm}
\usepackage{multirow}
\usepackage{amsfonts,amsthm}
\usepackage[title]{appendix}
\usepackage{epstopdf}
\usepackage{mathrsfs}

\newcommand{\dt}{\Delta t}
\newcommand{\p}{\bm{P}}

\newcommand{\U}{\bm{U}}
\newcommand{\V}{\bm{V}}
\newcommand{\F}{\bm{F}}
\newcommand{\G}{\bm{G}}
\newcommand{\J}{\bm{J}}
\newcommand{\K}{\bm{K}}
\newcommand{\R}{\bm{R}}
\newcommand{\A}{\bm{A}}
\newcommand{\B}{\bm{B}}

\newcommand{\D}{\bm{D}}

\newcommand{\bL}{\bm{L}}
\newcommand{\bR}{\bm{R}}
\newcommand{\w}{\bm{\omega}}

\newcommand{\T}{\bm{T}}
\newcommand{\bH}{\bm{H}}
\newcommand{\mF}{\bm{\mathcal{F}}}

\newcommand{\z}{\bm{z}}
\newcommand{\n}{\bm{n}}
\newcommand{\bPsi}{\bm{\Psi}}
\newcommand{\mG}{\mathcal{G}}
\newcommand{\md}{\mathrm{d}}

\newcommand{\half}{\frac{1}{2}}

\newcommand{\jmh}{{j-\frac{1}{2}}}
\newcommand{\jph}{{j+\frac{1}{2}}}
\newcommand{\kmh}{{k-\frac{1}{2}}}
\newcommand{\kph}{{k+\frac{1}{2}}}

\newcommand{\dint}{\displaystyle\int}
\newcommand{\dsum}{\displaystyle\sum}
\newcommand{\CFL}{{\rm CFL}}
\newcommand{\dvert}[1]{\left\vert #1 \right\vert}
\newcommand{\dVert}[1]{\left\Vert #1 \right\Vert}
\newcommand{\zrho}[1]{z_{#1}\rho_{#1}} 
\newcommand{\rhoe}[1]{\rho_{#1}e_{#1}} 
\newcommand\chfrac[2]{\frac{\; #1\;}{\;#2\;}}

\newtheorem{remark}{Remark}
\newtheorem{lemma}{Lemma}
\newtheorem{theorem}{Theorem}
\newtheorem{corollary}{Corollary}
\newtheorem{example}{Example}

\makeatletter
\newcommand{\dwidetilde}[1]{%
  \mathpalette\dwidetilde@aux{#1}%
}
\newcommand{\dwidetilde@aux}[2]{%
  \begingroup
  \sbox0{$\m@th#1#2$}%
  \sbox2{$\m@th#1\widetilde{\phantom{#2}}$}%
  \mathord{%
    \ooalign{%
      \hidewidth
      \raisebox{0.5ex}{\copy2}%
      \hidewidth\cr
      \hidewidth\copy2\hidewidth\cr
      \copy0\cr
    }%
  }%
  \endgroup
}
\makeatother



\title{Bound-preserving Adaptive Moving-mesh Path-conservative Central-upwind Scheme for Two-dimensional Hyperbolic Systems with Non-conservative Products: General Formulation and Application to Two-medium Flows}

\author[1]{Yaguang Gu
\thanks{guyaguang@scut.edu.cn}}

\author[2]{Mengqing Liu
\thanks{Corresponding author. mengqingliu@m.scnu.edu.cn}}

\affil[1]{School of Mathematics, South China University of Technology, Guangzhou 510641, China}

\affil[2]{School of Mathematical Sciences, South China Normal University, Guangzhou 510631, China}
 
\date{}

\begin{document}

\maketitle

\begin{abstract}
We propose a high-order bound-preserving adaptive moving-mesh path-conservative central-upwind scheme for hyperbolic systems with non-conservative products in two dimensions. A new flux-localization procedure combines the contributions of conservative fluxes and non-conservative products at each cell interface into a single localized numerical flux operator, providing a compact formulation on irregular moving meshes and facilitating both the application and analysis of the scheme. The discrete geometric conservation law is used to derive a convex decomposition of the fully-discrete scheme into sub-cell schemes. Bound preservation is enforced by blending each high-order sub-cell scheme with its first-order bound-preserving counterpart, while maintaining the discrete geometric conservation law. The bound-preserving conditions depend solely on the first-order sub-cell schemes, allowing mild time-step restrictions. We apply this general formulation to the five-equation model of compressible two-medium flows with ideal-gas and stiffened-gas equations of state. A reformulation of the model, together with a compatible discretization of the non-conservative products and suitable modifications of wave speeds, enables simultaneous preservation of physical admissibility and uniform pressure and velocity across material interfaces. These properties are rigorously established under suitable conditions. Numerical experiments demonstrate high-order accuracy, robustness, and efficiency of the proposed scheme.
\end{abstract}



\section{Introduction}
Hyperbolic systems with non-conservative products have a broad range of applications in computational fluid dynamics, including two-medium flows, shallow water flows, gravity-driven gas dynamics. In two dimensions, the system can be written as
\begin{equation}\label{EQ:Govern-Eq}
\U_t + \nabla\cdot \bH(\U) = B^x(\U)\U_x + B^y(\U)\U_y,
\end{equation}
where $\U=[U_1,U_2,\dots,U_m]^\top\in\mathbb{R}^m$ denotes the vector of conservative variables, $B^x(\U),\,B^y(\U)\in\mathbb{R}^{m\times m}$ are the coefficient matrices of the non-conservative products, and $\bH(\U) = (\F(\U),\, \G(\U))$ denotes the flux tensor, with $\F(\U)$ and $\G(\U)$ denoting the physical fluxes in $x$- and $y$-directions, respectively. 

It is well known that nonlinear hyperbolic systems can develop discontinuities in finite time even if the initial data are sufficiently smooth. In practical applications, interactions among shock waves, contact discontinuities, and rarefaction waves can generate fine flow structures over a wide range of spatial scales. The design of numerical schemes for efficiently resolving these structures can be considered from two aspects. The first is to improve the order of accuracy. Compared with low-order schemes, high-order schemes can provide better solution resolution on coarse meshes. The second is to make effective use of the available mesh points. Adaptive moving-mesh (AMM) methods achieve this by redistributing mesh points toward discontinuities and regions of steep gradients, thereby improving local resolution. With suitable mesh redistribution, the AMM methods can achieve higher resolution with fewer computational cells than their fixed-mesh counterparts at comparable computational cost. Therefore, combining high-order discretizations with adaptive moving-mesh methods offers an effective way to improve both solution resolution and computational efficiency.

Several approaches have been developed for computations on moving meshes. In Lagrangian methods \cite{CHENG20071567, Maire2007A}, mesh points move with the local fluid velocity, allowing the computational mesh to follow the flow naturally. The adaptive mesh method developed in \cite{Tang2003Adaptive}, separates the computation into PDE evolution step followed by mesh adaptivity step. In this type of methods, the solution is evolved using a suitable numerical solver, while mesh adaptivity contains mesh redistribution and conservative solution remapping. 
The arbitrary Lagrangian--Eulerian (ALE) framework combines features of Lagrangian and Eulerian descriptions by allowing the mesh velocity to differ from the fluid velocity. Depending on the implementation, ALE methods can be classified as indirect and direct ALE methods. In indirect ALE methods \cite{BARLOW2016603, GALERA20105755}, a Lagrangian evolution step is followed by mesh rezoning and conservative remapping. This approach allows existing Lagrangian solvers to be combined with mesh optimization techniques. Direct ALE methods \cite{Boscheri2013Arbitrary} incorporate the prescribed mesh velocity into the numerical fluxes and evolve the solution directly on moving control volumes, avoiding a separate remapping step and allowing high-order spatial reconstruction and temporal integration to be incorporated directly into the solution update. In this work, we adopt a direct ALE formulation and use the mesh redistribution algorithm in \cite{Tang2003Adaptive} to determine reference positions for the mesh points, from which the mesh velocities are defined. This approach allows the mesh to adapt to the evolving numerical solution, thereby improving the computational efficiency of the direct ALE method. 

The presence of non-conservative products introduces the first challenge. For discontinuous solutions, these products are generally not defined in the classical distributional sense. The theory developed in \cite{dalMaso1995Definition} provides an interpretation of these products as Borel measures. This interpretation forms the basis of path-conservative (PC) numerical methods, which account for non-conservative contributions across cell interfaces through a prescribed family of paths; consult \cite{CASTRO20088107, ParesNumerical2006, ZHANG2025113473} and the references therein. In \cite{Diaz2019Path}, the Riemann-solver-free central-upwind (CU) finite-volume scheme is incorporated into the path-conservative framework. The resulting PCCU scheme provides an efficient, highly accurate and robust solver for hyperbolic systems with non-conservative products. In this paper, we will develop the PCCU scheme on adaptive moving meshes, which is referred to as the AMM-PCCU scheme. Following \cite{Diaz2019Path}, we first derive the semi-discrete PCCU scheme on fixed irregular quadrilateral meshes and then incorporate the contributions due to mesh motion to obtain the semi-discrete AMM-PCCU scheme. Like the semi-discrete PCCU scheme on uniform meshes (UM), the semi-discrete AMM-PCCU scheme contains three components: conservative fluxes across cell interfaces, cell integrals of the non-conservative products, and contributions of the non-conservative products across cell interfaces. To obtain a compact formulation, we seek to combine the contributions of the conservative flux and non-conservative products across each cell interface into a single numerical flux operator.
On uniform meshes, this can be done by following the flux globalization procedure proposed in \cite{KURGANOV2023111773}. In this procedure, non-conservative products are incorporated into global fluxes, recasting the governing equations in a quasi-conservative form and facilitating the construction of semi-discrete PCCU schemes.
Extending this approach to irregular moving meshes, however, is complicated by the evolving cell geometry and interface normals that are generally not aligned with the coordinate axes. To address this difficulty, we propose a simple and easy-to-use flux localization procedure that combines the contributions of both the conservative flux and the non-conservative products at a single cell interface into a localized numerical flux, facilitating the subsequent application and analysis of the scheme. The semi-discrete AMM-PCCU scheme is finally integrate in time by the third-order strong-stability-preserving Runge--Kutta method \cite{GOTTLIEB1998Total, Shu2001Strong}, in which the cell areas must be updated accordingly, as the mesh points move with time. Following \cite{Fu2019Arbitrary}, we update them using the same SSP-RK3 method that satisfies the discrete geometric conservation law (D-GCL), ensuring that the resulting fully-discrete AMM-PCCU scheme preserves uniform flows.

Although the proposed AMM-PCCU scheme improves resolution of numerical solutions, numerical errors may cause the numerical solutions to violate the physical constraints. Such violations would destroy the hyperbolicity of the governing equations and even lead to computational failure. A bound-preserving (BP) mechanism is therefore essential to ensure the robustness of the high-order AMM-PCCU scheme.
Two major classes of methods have been developed for hyperbolic systems to achieve the BP property. The first class applies the Zhang--Shu framework \cite{ZHANG20103091,ZHANG20108918,
Zhang2012Maximum}, in which the high-order scheme is decomposed into a convex combination of monotone schemes with provable BP properties. Bound preservation is then achieved under suitable time-step restrictions by modifying the reconstruction polynomials to satisfy the prescribed bounds at all quadrature points involved in the decomposition.
The second class employs flux limiters; see the early studies in \cite{BOOK1975248,BORIS1976397,BORIS197338}. 
In \cite{XU2014Parametrized}, the parametrized BP flux limiter was proposed, in which the complete numerical scheme within each cell is considered and the limiting parameters on its interfaces are determined by solving a linear programming subject to BP constraints.
Within this framework, the CFL condition under which the BP limiter preserves the accuracy of the underlying scheme is optimal. 
Another approach employs convex limiting procedure \cite{GUERMOND2019143,KUZMIN2020112804}. In particular, BP methods based on the monolithic convex limiting \cite{KUZMIN2020112804} decompose the high-order scheme into a convex combination of sub-cell schemes and enforces BP property by blending each high-order sub-cell scheme with its first-order BP counterpart through monolithic convex limiting; see also recent advances in \cite{Abgrall2025bound,Duan2025Active, Fu2025Bound,Gao2023High,GU2023112190,Gu2021A, Kuzmin2023Property,WONG2021A}. For fully-conservative hyperbolic systems, this procedure is equivalent to introducing a BP flux limiter. Since the limiting procedure acts locally at each cell interface, it does not require solving a linear programming problem and is therefore easier to implement. Moreover, the BP conditions depend solely on the first-order sub-cell schemes, allowing mild time-step restrictions in practice. For a comprehensive review of these bound-preserving frameworks, we refer to \cite{Wu2025High} and the references therein.

Constructing a BP method on adaptive moving meshes poses the second challenge. The evolving mesh geometry and the contributions of mesh motion to the numerical discretization make the extension of existing BP frameworks nontrivial. Existing approaches on moving meshes primarily follow the Zhang--Shu framework; see, for example, \cite{CHENG2014143,Fu2019Arbitrary,
FU2022111600,ZHANG2025113801}. Recently, a BP method based on monolithic convex limiting was proposed in \cite{Gu2026Adaptive} for both fully-conservative hyperbolic systems and systems with non-conservative products on one-dimensional adaptive moving meshes.
The method makes use of the discrete geometric conservation law required by the moving-mesh discretization to express the high-order scheme as a convex combination of sub-cell schemes, whose BP property is then enforced through convex limiting. The authors also established an accuracy-preserving CFL condition of $\nicefrac{1}{6}$ for the third-order finite-volume methods. This mild accuracy-preserving CFL restriction further supports the effectiveness of this class of BP methods. It is worth noting that, in practical computations involving discontinuous solutions, the time-step size can be chosen based solely on the BP CFL condition, while the high-order BP method still produces high-resolution numerical solutions; see the numerical results in \cite{Abgrall2025bound,Duan2025Active, Fu2025Bound,Gao2023High,GU2023112190,
Gu2021A,Kuzmin2023Property,WONG2021A,
Wu2025High}. In \cite{Gu2026Bound}, this approach was extended to two-dimensional scalar conservation laws and the compressible Euler system in fully conservative form. By accounting for the properties and evolution of the two-dimensional mesh geometry and incorporating the D-GCL, a convex decomposition of the high-order scheme is derived and the BP property is enforced by convex limiting of the sub-cell schemes.
In this paper, we extend this approach to two-dimensional hyperbolic systems with non-conservative products on adaptive moving meshes, developing a general formulation of the BP AMM-PCCU scheme. The presence of non-conservative products makes the extension nontrivial. To address this difficulty, we use the operator form obtained through the proposed flux localization procedure, together with the D-GCL, to derive the required convex decomposition and construct a BP method based on convex limiting. Since the D-GCL is essential to this decomposition, we further prove that the BP AMM-PCCU scheme retains its ability to preserve uniform flows after the BP corrections. The proposed BP AMM-PCCU scheme is applicable to a broad class of hyperbolic systems with non-conservative products, provided that the relevant admissibility conditions of the first-order sub-cell schemes can be established. In practical applications, its design must also account for other properties of the governing equations.

We use the five-equation model of compressible two-medium flows \cite{ALLAIRE2002577} as a representative example to illustrate the application of the proposed BP AMM-PCCU scheme. 
This model is widely used to describe compressible flows involving two immiscible fluids. Ideal-gas and stiffened-gas equations of state (EOS) are considered to model both gas-gas and gas-liquid interactions. 
In the computation of the five-equation model, admissible bounds of certain physical quantities are required. 
For ideal gas EOS, BP conditions can be analyzed within several numerical frameworks. For example, \cite{CHENG2020A} and \cite{Zhang2024A} developed BP discontinuous Galerkin (DG) schemes within the Zhang--Shu framework on fixed and ALE moving meshes, respectively, while \cite{Gu2021A} constructed a BP compact finite-difference alternative WENO (AWENO) scheme based on convex limiting on uniform meshes. Gas-liquid interactions introduce additional difficulties because liquids are described by the stiffened gas EOS, in which the pressure is no longer proportional to the internal energy, complicating the analysis of the BP conditions. Within the Zhang--Shu framework, a BP finite-volume method was developed in \cite{ZHANG2022106649}, where enlarged estimates of the wave speeds are needed to ensure the BP property of high-order discretization. An alternative approach was developed in \cite{WONG2021A}, which introduced a BP weighted compact nonlinear finite-difference scheme using HLLC Riemann solver. In \cite{Fu2025Bound}, a BP finite-difference PCCU-AWENO scheme was developed on fixed meshes using convex limiting. In this framework, the BP conditions are determined solely by the first-order sub-cell schemes. Bound preservation can therefore be enforced by carefully choosing the paths for the velocity and volume fraction and modifying the estimates of the wave speeds in the first-order sub-cell schemes.
In addition to bound preservation, the numerical scheme should also preserve uniform pressure and velocity across material interfaces, a property referred to as the E-property. Preserving the E-property is essential to avoiding spurious oscillations near material interfaces. For studies on numerical discretizations that preserve the E-property, we refer to \cite{CHENG2020A,CORALIC201495,
Gu2021High,GU2022An,Luo2021AI,
SHYUE2014326,TIAN2021104756,Tsoutsanis2021} and the references therein. 

Designing a numerical scheme that simultaneously satisfies the D-GCL and preserves both the admissible set and the E-property poses the third challenge. Since the D-GCL has already been established for the proposed BP AMM-PCCU framework, it remains to construct a discretization of the five-equation model that preserves both the admissible set and the E-property. In particular, a direct application of the BP AMM-PCCU scheme to the original form of the five-equation model may destroy the E-property. 
To address this difficulty, we design our BP AMM-PCCU scheme as follows. First, we reformulate the five-equation model and exploit the rotational invariance of the new form. Then, the contributions of the reformulated non-conservative products are specified. The contribution within each sub-cell is approximated using WENO reconstruction polynomials obtained through characteristic projection. Specifically, we adopt the $k$-exact-based WENO reconstruction \cite{DUMBSER2007693,
DUMBSER2007204,HU2016235,Li2012High,
Meng2023A,PAN2020109558} with affine-invariant nonlinear weights \cite{WANG2022630}. For the path term at each cell interface, we perform a further reformulation using rotational invariance. The path integral appearing in the resulting expression is evaluated by prescribing a family of paths following \cite{Fu2025Bound}, with the high-order one-sided states obtained using the same WENO reconstruction. Finally, following \cite{Fu2025Bound}, we modify the sound speeds in the first-order sub-cell schemes and apply the proposed BP convex limiting procedure. With the D-GCL already established for the general BP AMM-PCCU framework, we further prove that the resulting scheme preserves both the admissible set and the E-property under suitable time-step restrictions.

The main contributions of this paper are summarized as follows.
\begin{enumerate}[1)]
\item An AMM-PCCU framework satisfying the D-GCL is developed for two-dimensional hyperbolic systems with non-conservative products. We propose a new flux localization procedure, which combines the contributions of the conservative flux and non-conservative products at each cell interface into a single numerical flux operator, yielding a compact formulation of the AMM-PCCU scheme. 

\item A BP convex limiting procedure is developed by decomposing the high-order scheme into a convex combination of sub-cell schemes and blending each high-order sub-cell scheme with its first-order BP counterpart. The procedure preserves the D-GCL, and the resulting BP conditions depend only on the first-order sub-cell schemes, allowing mild time-step restrictions.

\item The proposed BP AMM-PCCU framework is applied to the five-equation model of compressible two-medium flows. By reformulating the original model,  constructing a compatible discretization of the conservative fluxes and the non-conservative products using affine-invariant WENO (AI-WENO) reconstruction in characteristic space, and modifying the wave speeds in the first-order sub-cell schemes, we rigorously establish both the BP property and the E-property under suitable conditions, with the D-GCL inherited from the general framework.
\end{enumerate}

The remainder of this paper is organized as follows. In \S\ref{Sec:BP-AMM-PCCU}, we develop a general formulation of the BP AMM-PCCU scheme for hyperbolic systems with non-conservative products. Its application to the five-equation model is developed in \S\ref{Sec:App-5EQ}. Finally, numerical experiments for the five-equation model are presented in \S\ref{Sec:Num} to validate the theoretical analysis and demonstrate the high-order accuracy, robustness, and superior computational efficiency of the proposed scheme.

\section{General formulation of the BP AMM-PCCU scheme}\label{Sec:BP-AMM-PCCU}

In this section, we develop a bound-preserving finite-volume path-conservative central-upwind scheme on adaptive moving meshes, which is referred to as the BP AMM-PCCU scheme for brevity.

To facilitate the subsequent derivations, we first introduce the time-dependent computational mesh. Let the physical domain $\Omega$ be covered by a time-dependent, structured, yet irregular quadrilateral cells $C_{j,k}(t)$, with centroids located at $\z_{j,k} = [x_{j, k}, y_{j, k}]^\top$, where $j=1,2,\dots,N_x$, $k=1,2,\dots,N_y$. The four vertices of each cell $C_{j,k}$ are denoted by $\z_{j\pm\half,k\pm\half}$, and the area of $C_{j,k}$ is represented by $\dvert{C_{j,k}(t)}$. Let $L_{j,k,s}$ denote the length of the $s$-th edge of the cell $C_{j,k}$, and let $\n_{j,k,s}=[\cos\theta_{j,k,s}, \sin\theta_{j,k,s}]^\top$ represent the corresponding outward unit normal vector to this edge, with $\theta_{j,k,s}$ being the angle of $\n_{j,k,s}$ and the positive \(x\)-axis, where $s = 1, 2,3,4$. Despite the time-dependent motion of mesh vertices, we assume that each vertex $\z_{\jph,\kph}$ evolves from the time level $t^n$ to $t^{n+1}$ according to the prescribed mesh velocity $\w_{\jph,\kph}=\w(\z_{\jph,\kph})$, which is held fixed throughout the time step. 

In the rest of this section, we first develop the semi-discrete AMM-PCCU scheme in \S\ref{Sec:Semi-AMM-PCCU}. The third-order strong stability-preserving Runge--Kutta (SSP-RK3) temporal discretization is then introduced in \S\ref{Sec:SSP-RK3}, together with a discussion of the discrete geometric conservation law (D-GCL).
Moreover, the adaptive mesh redistribution algorithm is briefly described in \S\ref{Sec:AMM}, based on which the mesh velocity $\w_{\jph,\kph}$ is defined. Finally, we introduce a bound-preserving framework for a broad class of hyperbolic systems with non-conservative products in \S\ref{Sec:BP-Correct}. 

\subsection{Semi-discrete AMM-PCCU scheme}\label{Sec:Semi-AMM-PCCU}
In this section, we propose the semi-discrete AMM-PCCU scheme in four steps. First, we recall the classical semi-discrete CU scheme for fully-conservative systems on fixed quadrilateral meshes in \S\ref{SubSec:CU}, and incorporate the contributions due to mesh motion to obtain the semi-discrete AMM-CU scheme in \S\ref{SubSec:AMM-CU}. Then, we develop a semi-discrete PCCU scheme for the governing equations \eqref{EQ:Govern-Eq} on fixed quadrilateral meshes in \S\ref{SubSec:PCCU}. In particular, we introduce a flux-localization procedure that combines the contributions of conservative fluxes and non-conservative products at each cell interface into a single numerical flux. Finally, we incorporate mesh motion to obtain the proposed semi-discrete AMM-PCCU scheme in \S\ref{SubSec:AMM-PCCU}.

\subsubsection{CU scheme for fully-conservative system on fixed quadrilateral meshes}\label{SubSec:CU}
To begin with, we consider the fully-conservative hyperbolic system by setting $B^x(\U)=B^y(\U)=0$ in the governing equations \eqref{EQ:Govern-Eq}. We assume that the solution, realized in terms of its cell averages
\begin{equation*}
\overline{\U}_{j,k} = \frac{1}{\dvert{C_{j,k}}}\iint_{C_{j,k}}\U(x,y,t)\;\md x\md y,
\end{equation*}
is available at certain time level $t^n$. 

On fixed quadrilateral meshes, for which $\w_{\jph,\kph}\equiv \bm{0}$, integrating \eqref{EQ:Govern-Eq} over $C_{j,k}$ and applying the divergence theorem gives
\begin{equation*}
\frac{\md}{\md t}\overline{\U}_{j,k} = -\frac{1}{\dvert{C_{j,k}}}\int_{\partial C_{j,k}} \bH(\U)\cdot\n\,\md \Gamma.
\end{equation*}
Approximating the boundary integrals by $N_G$-point Gauss quadrature and
using the Riemann-solver-free CU flux
\cite{Kurganov2001Semi,Kurganov2021Adaptive}, we obtain
\begin{equation}\label{EQ:UM-FVM-FC}
\frac{\md}{\md t}\overline{\U}_{j,k} = -\frac{1}{\dvert{C_{j,k}}}\sum_{s=1}^4 L_{j,k,s}\sum_{r=1}^{N_G}\eta_r \bH_{j,k,s,r}^\ast,
\end{equation}
where $\eta_r$, $r=1, 2, \dots, N_G$, are quadrature weights, whose sum equals one.
The CU numerical flux $\bH_{j,k,s,r}^{\ast}$ is evaluated by
\begin{equation*}
\bH_{j,k,s,r}^\ast = \dfrac{a_{j,k,s,r}^+ \bH_{j,k,s,r}^- - a_{j,k,s,r}^- \bH_{j,k,s,r}^+}{a_{j,k,s,r}^+ - a_{j,k,s,r}^-} + \dfrac{a_{j,k,s,r}^+ a_{j,k,s,r}^-}{a_{j,k,s,r}^+ - a_{j,k,s,r}^-}(\U_{j,k,s,r}^+ - \U_{j,k,s,r}^-),
\end{equation*}
where, $\bH_{j,k,s,r}^\pm = \bH(\U_{j,k,s,r}^\pm)\cdot\n_{j,k,s}$.
The quantities $a_{j,k,s,r}^\pm$ denote the one-sided local speeds of propagation in the normal direction and are estimated by
\begin{equation}\label{EQ:a}
a_{j,k,s,r}^- = \min\left\lbrace
\lambda_1(\J_{j,k,s,r}^-), \,
\lambda_1(\J_{j,k,s,r}^+), \,
-\varepsilon^{\mathrm{CU}}\right\rbrace, \qquad
a_{j,k,s,r}^+ = \max\left\lbrace
\lambda_N(\J_{j,k,s,r}^-), \,
\lambda_N(\J_{j,k,s,r}^+), \,
\varepsilon^{\mathrm{CU}}\right\rbrace,
\end{equation}
where $\lambda_1\leq\lambda_2\leq\dots\leq
\lambda_N$ are the eigenvalues of the normal Jacobian matrix
\begin{equation*}
\J_{j,k,s,r}^\pm = \cos\theta_{j,k,s}\frac{\partial\F}{\partial\U}(\U_{j,k,s,r}^\pm) + \sin\theta_{j,k,s}\frac{\partial\G}{\partial\U}(\U_{j,k,s,r}^\pm).
\end{equation*}
A small regularization parameter $\varepsilon^{\mathrm{CU}}=10^{-12}$ is introduced to avoid numerical singularities arising from vanishing denominators. At each quadrature point, the interior state $\U_{j,k,s,r}^{-}$ is approximated by
\begin{equation*}
\U_{j,k,s,r}^{-} = \p_{j,k}(\z_{j,k,s,r}),
\end{equation*}
where $\p_{j,k}$ is the high-order reconstruction polynomial on $C_{j,k}$ satisfying the prescribed order of accuracy, and $\z_{j,k,s,r}$ is the corresponding quadrature point. The exterior state $\U_{j,k,s,r}^{+}$ is reconstructed analogously from the neighboring cell, which shares the edge $s$ of $C_{j,k}$. Throughout this work, we employ the third-order $k$-exact-based WENO reconstruction proposed in \cite{HU2016235}, which is adapted to quadrilateral meshes. Besides, the affine-invariant non-linear weights proposed in \cite{WANG2022630} are incorporated. A brief description is provided in Appendix \ref{Append:AI-WENO}.

\subsubsection{Extension of the CU scheme to moving meshes: the AMM-CU scheme}\label{SubSec:AMM-CU}
On adaptive moving meshes, the mesh motion must be incorporated into the numerical discretization. Applying the Reynolds transport theorem to the moving control volume $C_{j,k}(t)$ yields
\begin{equation*}
\frac{\md}{\md t} \Big[\dvert{C_{j,k}(t)}\overline{\U}_{j,k}\Big] = \iint_{C_{j,k}(t)} \left[\frac{\partial \U}{\partial t} + \nabla\cdot(\w\U)\right]\,\md x\md y = -\int_{\partial C_{j,k}(t)} (\bH-\w\U)\cdot\n\,\md \Gamma,
\end{equation*}
where $\w\U = [\w U_1, \w U_2,\dots, \w U_m]^\top$. Taking into account the relative magnitudes of the normal mesh velocity $\omega_{j,k,s,r}=\w_{j,k,s,r}\cdot\n_{j,k,s}$ and the one-sided local speeds of propagation $a_{j,k,s,r}^\pm$, the central-upwind scheme on adaptive moving meshes (AMM-CU) can be written as
\begin{equation*}
\frac{\md}{\md t} \Big[\dvert{C_{j,k}(t)}\overline{\U}_{j,k}\Big] = -\sum_{s=1}^4 L_{j,k,s}\sum_{r=1}^{N_G}\eta_r \Big[\bH_{j,k,s,r} - \omega_{j,k,s,r} \U_{j,k,s,r} \Big],
\end{equation*}
where $\bH_{j,k,s,r}$ and $\U_{j,k,s,r}$, denote the numerical flux and the interface state in the moving-mesh framework, respectively, and are given by
\begin{equation*}
\bH_{j,k,s,r} =\begin{cases}
\bH_{j,k,s,r}^-, & \omega_{j,k,s,r} \leq a_{j,k,s,r}^-,\vspace{+3pt}\\
\bH_{j,k,s,r}^\ast, & a_{j,k,s,r}^- <\omega_{j,k,s,r} <a_{j,k,s,r}^+, \vspace{+3pt}\\
\bH_{j,k,s,r}^+, & \omega_{j,k,s,r} \geq a_{j,k,s,r}^+,
\end{cases}\qquad
\U_{j,k,s,r} = \begin{cases}
\U_{j,k,s,r}^-, & \omega_{j,k,s,r} \leq a_{j,k,s,r}^-,\vspace{+3pt}\\
\U_{j,k,s,r}^\ast, & a_{j,k,s,r}^- <\omega_{j,k,s,r} <a_{j,k,s,r}^+, \vspace{+3pt}\\
\U_{j,k,s,r}^+, & \omega_{j,k,s,r} \geq a_{j,k,s,r}^+,
\end{cases}
\end{equation*}
where the intermediate state $\U_{j,k,s,r}^\ast$ is estimated by 
\begin{equation}\label{EQ:Uast-FC}
\U_{j,k,s,r}^\ast = \dfrac{a_{j,k,s,r}^+ \U_{j,k,s,r}^+ - a_{j,k,s,r}^- \U_{j,k,s,r}^- + \bH_{j,k,s,r}^- - \bH_{j,k,s,r}^+}{a_{j,k,s,r}^+ - a_{j,k,s,r}^-}.
\end{equation} 

\begin{remark}
The semi-discrete AMM-CU scheme reduces to the semi-discrete CU scheme when the mesh velocity vanishes, namely $\w_{\jph,\kph}\equiv \bm{0}$.
\end{remark}

\subsubsection{PCCU scheme for systems with non-conservative products on fixed quadrilateral meshes}\label{SubSec:PCCU}
In this section, we extend the CU scheme to the non-conservative hyperbolic system \eqref{EQ:Govern-Eq} to develop our path-conservative central-upwind scheme on fixed quadrilateral meshes, which we refer to as the PCCU scheme. The resulting PCCU scheme consistently discretizes both the non-conservative products within each control volume and the flux-localization-based numerical fluxes across cell interfaces.

First of all, we derive an equivalent fluctuation form of the CU scheme for the fully-conservative system, which provides the basis for incorporating the non-conservative products.
Following \cite{Diaz2019Path}, the semi-discrete CU scheme \eqref{EQ:UM-FVM-FC} can be reformulated as
\begin{equation}\label{EQ:PCCU-FC}
\begin{aligned}
\frac{\md}{\md t} \Big[\dvert{C_{j,k}}\overline{\U}_{j,k}\Big] &= -\sum_{s=1}^4 L_{j,k,s}\sum_{r=1}^{N_G}\eta_r \left[\bH_{j,k,s,r}^\ast -\bH_{j,k,s,r}^- + \bH_{j,k,s,r}^- \right]\\
&=-\sum_{s=1}^4 L_{j,k,s}\sum_{r=1}^{N_G}\eta_r \D_{j,k,s,r}^- - \sum_{s=1}^4 L_{j,k,s}\sum_{r=1}^{N_G}\eta_r\bH_{j,k,s,r}^-. 
\end{aligned}
\end{equation}
The fluctuation in the first term on the right-hand side 
of \eqref{EQ:PCCU-FC} is defined by $\D_{j,k,s,r}^- : = \bH_{j,k,s,r}^\ast -\bH_{j,k,s,r}^-$, which can be simplified as
\begin{equation*}
\D_{j,k,s,r}^- = 
-\dfrac{a_{j,k,s,r}^-}{a_{j,k,s,r}^+ - a_{j,k,s,r}^-}\left(\bH_{j,k,s,r}^+ -\bH_{j,k,s,r}^- \right)
+ \dfrac{a_{j,k,s,r}^+ a_{j,k,s,r}^-}{a_{j,k,s,r}^+ - a_{j,k,s,r}^-}(\U_{j,k,s,r}^+ - \U_{j,k,s,r}^-).
\end{equation*}

Next, we introduce a sufficiently smooth family of paths $\bPsi_{j,k,s,r}(\tau):=\bPsi(\tau;\U_{j,k,s,r}^-,\U_{j,k,s,r}^+)$ connecting the interior state $\U_{j,k,s,r}^-$ and the exterior state $\U_{j,k,s,r}^+$, which is formally defined by
\begin{equation*}
\bPsi: [0,1]\times\mathbb{R}^n\times\mathbb{R}^n \to \mathbb{R}^n, \quad
\bPsi(0;\U_{j,k,s,r}^-,\U_{j,k,s,r}^+) = \U_{j,k,s,r}^-, \quad
\bPsi(1;\U_{j,k,s,r}^-,\U_{j,k,s,r}^+) = \U_{j,k,s,r}^+.
\end{equation*}
We further require the family of paths to satisfy the consistency condition $\bPsi(\tau;\U,\U)\equiv\U$ for all $\tau\in[0,1]$ and all states $\U$.
With a prescribed family of paths, the fluctuation term $\D_{j,k,s,r}^-$ can be further expressed as
\begin{equation}\label{EQ:PCCU-D-FC}
\D_{j,k,s,r}^- 
= -\dfrac{a_{j,k,s,r}^-}{a_{j,k,s,r}^+ - a_{j,k,s,r}^-} \A_{\bPsi,j,k,s,r} + \dfrac{a_{j,k,s,r}^+ a_{j,k,s,r}^-}{a_{j,k,s,r}^+ - a_{j,k,s,r}^-}(\U_{j,k,s,r}^+ - \U_{j,k,s,r}^-),
\end{equation}
where the path term $\A_{\bPsi,j,k,s,r}$ reads as
\begin{equation}\label{EQ:A-Psi-FC}
\A_{\bPsi,j,k,s,r} = \int_0^1 \Big[ A^x\big(\bPsi_{j,k,s,r}(\tau)\big) \cos\theta_{j,k,s} + 
A^y\big(\bPsi_{j,k,s,r}(\tau)\big) \sin\theta_{j,k,s} \Big]\frac{\md \bPsi_{j,k,s,r}(\tau)}{\md \tau}\;\md \tau.
\end{equation}
Here, $A^x(\U)= \frac{\partial\F(\U)}{\partial\U}$ and $A^y(\U)= \frac{\partial\G(\U)}{\partial\U}$ represent the Jacobian matrices of the fluxes in the $x$ and $y$ directions, respectively.
Furthermore, the second term on the right-hand side of \eqref{EQ:PCCU-FC} can be equivalently transformed into an integral form over the cell $C_{j,k}$:
\begin{equation}\label{EQ:PCCU-H-FC}
\sum_{s=1}^4 L_{j,k,s}\sum_{r=1}^{N_G}\eta_r\bH_{j,k,s,r}^- = \iint_{C_{j,k}} \left(
A^x(\p_{j,k}) \frac{\partial \p_{j,k}}{\partial x} + 
A^y(\p_{j,k}) \frac{\partial \p_{j,k}}{\partial y}\right)\;\md x\md y.
\end{equation}

Up to now, we have obtained an equivalent formulation of the semi-discrete CU scheme in terms of the Jacobian matrices $A^x$ and $A^y$ for the following quasi-conservative form of \eqref{EQ:Govern-Eq}:
\begin{equation*}
\U_t + \nabla\cdot \bH(\U) = \U_t + A^x(\U)\U_x + A^y(\U)\U_y = \bm{0}.
\end{equation*}

We now return to the hyperbolic system \eqref{EQ:Govern-Eq} with non-conservative products. For sufficiently smooth solutions, the governing equations can written as
\begin{equation*}
\U_t + \mathcal{A}^x(\U)\U_x + \mathcal{A}^y(\U)\U_y = \bm{0}, 
\end{equation*}
where $\mathcal{A}^x:=A^x-B^x$ and $\mathcal{A}^y:=A^y-B^y$.
The semi-discrete CU scheme \eqref{EQ:PCCU-FC}, together with reformulations \eqref{EQ:PCCU-D-FC} and \eqref{EQ:PCCU-H-FC}, can be naturally extended to this generalized system, yielding:
\begin{equation*}
\begin{aligned}
\frac{\md}{\md t} \Big[\dvert{C_{j,k}}\overline{\U}_{j,k}\Big] =& -\sum_{s=1}^4 L_{j,k,s}\sum_{r=1}^{N_G}\eta_r \left[-\dfrac{a_{j,k,s,r}^-}{a_{j,k,s,r}^+ - a_{j,k,s,r}^-} \bm{\mathcal{A}}_{\bPsi,j,k,s,r} + \dfrac{a_{j,k,s,r}^+ a_{j,k,s,r}^-}{a_{j,k,s,r}^+ - a_{j,k,s,r}^-}(\U_{j,k,s,r}^+ - \U_{j,k,s,r}^-)\right] \\
&- \iint_{C_{j,k}} \left(\mathcal{A}^x(\p_{j,k}) \frac{\partial \p_{j,k}}{\partial x} + \mathcal{A}^y(\p_{j,k}) \frac{\partial \p_{j,k}}{\partial y}\right)\;\md x\md y,
\end{aligned}
\end{equation*}
where $\bm{\mathcal{A}}_{\bPsi,j,k,s,r}$ is defined in the same manner as in \eqref{EQ:A-Psi-FC}, except that the Jacobian matrices $A^x$ and $A^y$ are replaced by $\mathcal{A}^x$ and $\mathcal{A}^y$, respectively. Besides, the one-sided local speeds of propagation $a_{j,k,s,r}^\pm$ are still estimated using \eqref{EQ:a}, but the eigenvalues are now
those of
\begin{equation}\label{EQ:Jacobian}
\J_{j,k,s,r}^\pm = \cos\theta_{j,k,s}\mathcal{A}^x(\U_{j,k,s,r}^\pm) + \sin\theta_{j,k,s}\mathcal{A}^y(\U_{j,k,s,r}^\pm).
\end{equation}

The above derivation serves to illustrate how the non-conservative products are incorporated into the path-conservative framework. In the actual implementation, however, the conservative part $\nabla\cdot\bH(\U)$ is still discretized in the standard way. The resulting PCCU scheme for \eqref{EQ:Govern-Eq} on fixed quadrilateral meshes takes the form
\begin{equation}\label{EQ:PCCU-UM-v1}
\frac{\md}{\md t} \Big[\dvert{C_{j,k}}\overline{\U}_{j,k}\Big] 
:= -\sum_{s=1}^4 L_{j,k,s}\sum_{r=1}^{N_G}\eta_r \bH_{j,k,s,r}^\ast  
+\B_{j,k} - \sum_{s=1}^4 L_{j,k,s}\sum_{r=1}^{N_G}\eta_r \frac{a_{j,k,s,r}^-}{a_{j,k,s,r}^+ - a_{j,k,s,r}^-}\B_{\bPsi,j,k,s,r},
\end{equation}
where the contributions associated with the non-conservative products, namely $\B_{j,k}$ and $\B_{\bPsi,j,k,s,r}$, are given respectively by
\begin{equation*}
\begin{aligned}
\B_{j,k} &= \iint_{C_{j,k}} \left(B^x(\p_{j,k}) \frac{\partial \p_{j,k}}{\partial x} + B^y(\p_{j,k}) \frac{\partial \p_{j,k}}{\partial y}\right)\;\md x\md y, \vspace{+5pt}\\
\B_{\bPsi,j,k,s,r} &= \int_0^1 \Big[ B^x\big(\bPsi_{j,k,s,r}(\tau)\big) \cos\theta_{j,k,s} + 
B^y\big(\bPsi_{j,k,s,r}(\tau)\big) \sin\theta_{j,k,s} \Big]\frac{\md \bPsi_{j,k,s,r}(\tau)}{\md \tau}\;\md \tau.
\end{aligned}
\end{equation*}

In practice, the cell integral $\B_{j,k}$ can be evaluated using any numerical integration satisfying the prescribed order of accuracy. The path term $\B_{\bPsi,j,k,s,r}$ depends on a prescribed family of paths $\bPsi_{j,k,s,r}(s)$, which should be selected according to both the structure of the numerical scheme and the physical properties of the governing equations. Once the family of paths is specified, $\B_{\bPsi,j,k,s,r}$ is evaluated using an appropriate quadrature rule.

It is worth noting that the discretization \eqref{EQ:PCCU-UM-v1} contains two distinct contributions across interface, namely the first and the third terms on the right-hand side. These two terms provide numerical approximations to the conservative flux $\bH$ and the non-conservative products $B^x(\U)\U_x+B^y(\U)\U_y$, respectively.

In what follows, we show that the PCCU scheme can be reformulated into an equivalent flux-localization-based form by incorporating the path term into the conservative flux in \eqref{EQ:PCCU-UM-v1}. To this end, we define $\R_{j,k,s,r}^- = \bm{0}$ and $\R_{j,k,s,r}^+ = \B_{\bPsi,j,k,s,r}$. The one-sided local fluxes are subsequently introduced as $\K_{j,k,s,r}^\pm = \bH_{j,k,s,r}^\pm - \R_{j,k,s,r}^\pm$. Based on these definitions, the localized flux across the cell interface can be formulated as
\begin{equation}\label{EQ:AMM-FVM-QC}
\begin{aligned}
\K_{j,k,s,r}^\ast &= \bH_{j,k,s,r}^\ast + \frac{a_{j,k,s,r}^-}{a_{j,k,s,r}^+ - a_{j,k,s,r}^-}\B_{\bPsi,j,k,s,r} \\
&= \dfrac{a_{j,k,s,r}^+ \K_{j,k,s,r}^- - a_{j,k,s,r}^- \K_{j,k,s,r}^+}{a_{j,k,s,r}^+ - a_{j,k,s,r}^-} + \dfrac{a_{j,k,s,r}^+ a_{j,k,s,r}^-}{a_{j,k,s,r}^+ - a_{j,k,s,r}^-}(\U_{j,k,s,r}^+ - \U_{j,k,s,r}^-),
\end{aligned}
\end{equation}
which leads to the following semi-discrete flux-localization-based PCCU scheme on fixed quadrilateral meshes:
\begin{equation*}
\frac{\md}{\md t} \Big[\dvert{C_{j,k}}\overline{\U}_{j,k}\Big] 
= -\sum_{s=1}^4 L_{j,k,s}\sum_{r=1}^{N_G}\eta_r \K_{j,k,s,r}^\ast + \B_{j,k}.
\end{equation*}

\subsubsection{Extension of PCCU scheme to moving meshes: the AMM-PCCU scheme}\label{SubSec:AMM-PCCU}
The PCCU scheme on fixed meshes admits a natural extension to adaptive moving meshes. Following the construction of the AMM-CU scheme in \S\ref{SubSec:AMM-CU}, the corresponding AMM-PCCU scheme can be obtained as follows
\begin{equation}\label{EQ:AMM-PCCU-mF}
\frac{\md}{\md t} \Big[\dvert{C_{j,k}(t)}\overline{\U}_{j,k}\Big] 
= \mathcal{L}(\U, t) 
= -\sum_{s=1}^4 L_{j,k,s}\sum_{r=1}^{N_G}\eta_r \mF(\w_{j,k,s,r},\n_{j,k,s},\U_{j,k,s,r}^-, \U_{j,k,s,r}^+) + \sum_{s=1}^4\B_{j,k,s},
\end{equation}
where the flux operator $\mF$ is defined by
\begin{equation}\label{EQ:mF}
\mF(\w_{j,k,s,r},\n_{j,k,s},\U_{j,k,s,r}^-, \U_{j,k,s,r}^+) :=\K_{j,k,s,r}- \omega_{j,k,s,r} \U_{j,k,s,r},
\end{equation}
with $\omega_{j,k,s,r} = \w_{j,k,s,r}\cdot\n_{j,k,s}$ and
\begin{equation}\label{EQ:AMM-FVM-QC}
\K_{j,k,s,r} = \begin{cases}
\K_{j,k,s,r}^-, 
&\omega_{j,k,s,r} \leq a_{j,k,s,r}^-,\vspace{+3pt}\\
\K_{j,k,s,r}^\ast,
& a_{j,k,s,r}^- <\omega_{j,k,s,r} <a_{j,k,s,r}^+, \vspace{+3pt}\\
\K_{j,k,s,r}^+, 
&\omega_{j,k,s,r} \geq a_{j,k,s,r}^+,
\end{cases} \quad
\U_{j,k,s,r} = \begin{cases}
\U_{j,k,s,r}^-, & \omega_{j,k,s,r} \leq a_{j,k,s,r}^-,\vspace{+3pt}\\
\U_{j,k,s,r}^\ast, & a_{j,k,s,r}^- <\omega_{j,k,s,r} <a_{j,k,s,r}^+, \vspace{+3pt}\\
\U_{j,k,s,r}^+, & \omega_{j,k,s,r} \geq a_{j,k,s,r}^+,
\end{cases}
\end{equation}
where $a_{j,k,s,r}^\pm$ are estimated by \eqref{EQ:a} and \eqref{EQ:Jacobian}.
In contrast to \eqref{EQ:Uast-FC}, the intermediate state $\U_{j,k,s,r}^\ast$ is evaluated using the newly constructed localized fluxes:  
\begin{equation}\label{EQ:Uast-QC}
\U_{j,k,s,r}^\ast = \dfrac{a_{j,k,s,r}^+ \U_{j,k,s,r}^+ - a_{j,k,s,r}^- \U_{j,k,s,r}^- + \K_{j,k,s,r}^- - \K_{j,k,s,r}^+}{a_{j,k,s,r}^+ - a_{j,k,s,r}^-}.
\end{equation}
In addition, to facilitate the design of bound-preserving (BP) AMM-PCCU scheme in subsequent sections, the cell integral $\B_{j,k}$ has been decomposed into four sub-cell contributions via $\B_{j,k} = \sum_{s=1}^4 \B_{j,k,s}$. Each sub-cell term is defined by
\begin{equation*}
\B_{j,k,s} = \iint_{C_{j,k,s}} \left(B^x(\p_{j,k}) \frac{\partial \p_{j,k}}{\partial x} + B^y(\p_{j,k}) \frac{\partial \p_{j,k}}{\partial y}\right)\;\md x\md y,
\end{equation*}
where $C_{j,k,s}$ denotes the triangular sub-cell obtained by connecting the cell centroid of $C_{j,k}$ with the two endpoints of its $s$-th edge.

\begin{remark}
The semi-discrete AMM-PCCU scheme reduces to the semi-discrete PCCU scheme when the mesh velocity vanishes, namely $\w_{\jph,\kph}\equiv \bm{0}$.
\end{remark}

\subsection{Temporal discretization}\label{Sec:SSP-RK3}
To complete the full space-time discretization, the semi-discrete AMM-PCCU scheme \eqref{EQ:AMM-PCCU-mF} is further integrated in time using the third-order strong-stability-preserving Runge--Kutta (SSP-RK3) method \cite{GOTTLIEB1998Total, Shu2001Strong}. The resulting fully-discrete scheme is given by 
\begin{equation}\label{EQ:AMM-FVM-U}
\left\lbrace
\begin{aligned}
\overline{\U}_{j,k}^{(1)} &= 
\chfrac{\dvert{C_{j,k}^n}}{\dvert{C_{j,k}^{(1)}}}\overline{\U}_{j,k}^n + \chfrac{\dt^n}{\dvert{C_{j,k}^{(1)}}} \mathcal{L}\left(\overline{\U}_{j,k}^n, t^n\right), \vspace{+3pt}\\
\overline{\U}_{j,k}^{(2)} &= \chfrac{3}{4}\frac{\dvert{C_{j,k}^n}}{\dvert{C_{j,k}^{(2)}}}\overline{\U}_{j,k}^n + \frac{1}{4}\left[
\chfrac{\dvert{C_{j,k}^{(1)}}}{\dvert{C_{j,k}^{(2)}}}\overline{\U}_{j,k}^{(1)} +
\chfrac{\dt^n}{\dvert{C_{j,k}^{(2)}}} \mathcal{L}\left(\overline{\U}_{j,k}^{(1)}, t^{n+1}\right)\right],\vspace{+3pt}\\
\overline{\U}_{j,k}^{n+1} &= \frac{1}{3}\chfrac{\dvert{C_{j,k}^n}}{\dvert{C_{j,k}^{n+1}}}\overline{\U}_{j,k}^n + \frac{2}{3}\left[
\chfrac{\dvert{C_{j,k}^{(2)}}}{\dvert{C_{j,k}^{n+1}}}\overline{\U}_{j,k}^{(1)} +
\chfrac{\dt^n}{\dvert{C_{j,k}^{n+1}}} \mathcal{L}\left(\overline{\U}_{j,k}^{(2)},t^{n+\half}\right)\right],
\end{aligned}\right.
\end{equation}
where the time-step size is determined according to the conventional CFL condition,
\begin{equation}\label{EQ:Conventional-dt}
\dt^n \max_{j,k} \left\{ \frac{\displaystyle\max_s\dvert{a^-_{j,k,s}} }{\mathrm{dist}(\z_{j,k}, \partial C_{j,k})} \right\} \leq \CFL,
\end{equation}
where $a_{j,k,s}^-$ is computed by
\begin{equation*}
\begin{array}{c}
a_{j,k,s}^- = \min\left\lbrace
\lambda_1(\J_{j,k,s}^-), \,
\lambda_1(\J_{j,k,s}^+), \,
-\varepsilon^{\mathrm{CU}}\right\rbrace, \vspace{+3pt}\\
\J_{j,k,s}^- = \cos\theta_{j,k,s}\mathcal{A}^x(\overline{\U}_{j,k}) + \sin\theta_{j,k,s}\mathcal{A}^y(\overline{\U}_{j,k}), \quad
\J_{j,k,s}^+ = \cos\theta_{j,k,s}\mathcal{A}^x(\overline{\U}_{\widehat{j},\widehat{k}}) + \sin\theta_{j,k,s}\mathcal{A}^y(\overline{\U}_{\widehat{j},\widehat{k}}),
\end{array}
\end{equation*}
where $\overline{\U}_{\widehat{j},\widehat{k}}$ is the cell average over $C_{\widehat{j},\widehat{k}}$, which shares the same edge $s$ with $C_{j,k}$.
In addition, the $\CFL$ number is taken as $1$ throughout this work, unless otherwise specified.

During each time step, the areas of the moving control volumes, $\dvert{C_{j,k}}$, evolve dynamically and must therefore be updated at every intermediate SSP-RK3 stage. Meanwhile, the fully-discrete scheme is required to satisfy the discrete geometric conservation law (D-GCL), which guarantees the exact preservation of uniform flow on adaptive moving meshes.
To derive the corresponding area evolution equations, we substitute a constant state, $\overline{\U}_{j,k}^n = \U_0$, into \eqref{EQ:AMM-FVM-U}. Eliminating the constant state $\U_0$ yields the following consistent SSP-RK3 formulation for the intermediate cell areas \cite{Fu2019Arbitrary}:
\begin{equation}\label{EQ:AMM-FVM-C}
\left\lbrace
\begin{aligned}
\dvert{C_{j,k}^{(1)}} &= 
\dvert{C_{j,k}^n} + \dt^n \sum_{s=1}^{4} L_{j,k,s}^n \sum_{r=1}^{N_G}\eta_r
\omega_{j,k,s,r}^n, \vspace{+3pt}\\
\dvert{C_{j,k}^{(2)}} &= \frac{3}{4}\dvert{C_{j,k}^n} + \frac{1}{4}\left[
\dvert{C_{j,k}^{(1)}} + 
\dt^n\sum_{s=1}^{4} L_{j,k,s}^{(1)} \sum_{r=1}^{N_G}\eta_r
\omega_{j,k,s,r}^{(1)}\right],\vspace{+3pt}\\
\dvert{C_{j,k}^{n+1}} &= \frac{1}{3}\dvert{C_{j,k}^n} + \frac{2}{3}\left[\dvert{C_{j,k}^{(2)}} + \dt^n \sum_{s=1}^{4} L_{j,k,s}^{(2)} \sum_{r=1}^{N_G}\eta_r
\omega_{j,k,s,r}^{(2)}\right].
\end{aligned}
\right.
\end{equation}
This updating strategy strictly satisfies the D-GCL.

\begin{remark}
The D-GCL plays a crucial role in the BP framework developed in \S\ref{Sec:BP-AMM-PCCU}. In particular, the area evolution formula \eqref{EQ:AMM-FVM-C} allows the fully-discrete scheme \eqref{EQ:AMM-FVM-U} to be reformulated as a convex combination of several sub-cell schemes, thereby providing the foundation for the subsequent BP analysis and limiter construction. 
\end{remark}

\begin{remark}
Although the mesh velocity $\w_{j,k,s,r}$ is held fixed over $[t^n,t^{n+1}]$, the outward unit normal
$\n_{j,k,s}$ generally varies as the computational mesh evolves.
Consequently, the normal mesh velocity
$\omega_{j,k,s,r}=\w_{j,k,s,r}\cdot\n_{j,k,s}$ is
generally time-dependent.
In \eqref{EQ:AMM-FVM-C}, we therefore write
$\omega_{j,k,s,r}^{(\ell-1)}
=\w_{j,k,s,r}\cdot\n_{j,k,s}^{(\ell-1)}$,
$\ell=1,2,3$, to indicate its dependence on the
SSP-RK3 stage, where
$\omega_{j,k,s,r}^{(0)}=\omega_{j,k,s,r}^{n}$ and $\n_{j,k,s}^{(0)}=\n_{j,k,s}^{n}$.
\end{remark}

\subsection{Mesh adaptivity}\label{Sec:AMM}
In this section, we briefly describe the adaptive mesh redistribution algorithm \cite{Tang2003Adaptive,ZHANG2025113801}, which we use to determine the mesh velocities.

Let $(\xi,\eta)$ denote the logical coordinates in the computational domain $\Omega_c = [0,1]^2$. A one-to-one mapping from the computational domain to
the physical domain is defined by
\begin{equation*}
\z = (x,y) = (x(\xi,\eta), y(\xi,\eta)).
\end{equation*}
The mapping is determined by solving the following moving-mesh equation:
\begin{equation}\label{EQ:MM-Eq}
(\sigma\z_\xi)_\xi + (\sigma\z_\eta)_\eta = \bm{0},
\end{equation}
where $\sigma$ is a prescribed monitor function that controls the spatial distribution of mesh points.

To construct the monitor function, we follow the approach proposed in \cite{Tang2003Adaptive,ZHANG2025113801}. We first define
\begin{equation}\label{EQ:Monitor_Func}
\varsigma^0 = \sqrt{1
+ \sum_{\ell=1}^{N_q}\alpha_\ell\left(
\frac{\dvert{\nabla\Phi_\ell}}{\max\{\dvert{\nabla\Phi_\ell}\} }
\right)^2},
\end{equation}
where $\Phi_\ell$ denote physical quantities used to characterize local variations in the numerical solution, $N_q$ is the number of such quantities, and the positive coefficients $\alpha_\ell$ control the sensitivity of the mesh redistribution to the gradients of the corresponding quantities. The choices of $\Phi_\ell$, $N_q$, and $\alpha_\ell$ are problem-dependent and will be specified in \S\ref{Sec:Num}.

To prevent excessive mesh concentration and improve mesh regularity, the function $\varsigma^0$ is then smoothed by
\begin{equation*}
\begin{aligned}
\varsigma_{j,k}^{\nu+1} =& \frac{1}{4}\varsigma_{j,k}^{\nu} + \frac{1}{8}\left(\varsigma_{j-1,k}^{\nu} + \varsigma_{j+1,k}^{\nu} + \varsigma_{j,k-1}^{\nu} + \varsigma_{j,k+1}^{\nu}\right) \\
&+ \frac{1}{16}\left(\varsigma_{j-1,k-1}^{\nu} + \varsigma_{j-1,k+1}^{\nu} + \varsigma_{j+1,k-1}^{\nu} + \varsigma_{j+1,k+1}^{\nu}\right), \quad \nu = 0,1,\dots,m-1.
\end{aligned}
\end{equation*} 
After $m$ smoothing steps, the monitor function is defined by $\sigma_{j,k}=\varsigma_{j,k}^m$.

With the monitor function $\sigma_{j,k}$ determined, we discretize the moving-mesh equation \eqref{EQ:MM-Eq} using a conservative central-difference
approximation and solve the resulting linear system iteratively using the Jacobi iterations. Specifically, the mesh points are updated according to
\begin{equation*}
\begin{aligned}
&\frac{\sigma_{j+1,k+\frac{1}{2}}\left(\z_{j+\frac{3}{2},k+\frac{1}{2}}^{[\nu]} - \z_{j+\frac{1}{2},k+\frac{1}{2}}^{[\nu+1]}\right) - \sigma_{j,k+\frac{1}{2}}\left(\z_{j+\frac{1}{2},k+\frac{1}{2}}^{[\nu+1]} - \z_{j-\frac{1}{2},k+\frac{1}{2}}^{[\nu]}\right)}{\Delta\xi^2} \\
+&\frac{\sigma_{j+\frac{1}{2},k+1}\left(\z_{j+\frac{1}{2},k+\frac{3}{2}}^{[\nu]} - \z_{j+\frac{1}{2},k+\frac{1}{2}}^{[\nu+1]}\right) - \sigma_{j+\frac{1}{2},k}\left(\z_{j+\frac{1}{2},k+\frac{1}{2}}^{[\nu+1]} - \z_{j+\frac{1}{2},k-\frac{1}{2}}^{[\nu]}\right)}{\Delta\eta^2}
= \bm{0},\qquad \nu = 0,1,\dots, l-1,
\end{aligned}
\end{equation*}
where $\sigma_{j,\kph} = \frac{1}{2}\left(\sigma_{j,k} + \sigma_{j,k+1}\right)$, $\sigma_{\jph,k} = \frac{1}{2}\left(\sigma_{j,k} + \sigma_{j+1,k}\right)$, and $\z_{\jph,\kph}^{[0]} = \z_{\jph,\kph}^n$.

To control mesh deformation, we constrain the vertex displacements obtained from the Jacobi iterations. Inspired by \cite{LI2022115311}, we define the reference position of the mesh point at $t^{n+1}$, denoted as $\z_{j+\frac{1}{2},k+\frac{1}{2}}^{n+1,\mathrm{ref}}$, by 
\begin{equation*}
\z_{j+\frac{1}{2},k+\frac{1}{2}}^{n+1,\mathrm{ref}} = \z_{j+\frac{1}{2},k+\frac{1}{2}}^{n} + (\Delta_{\jph,\kph}^x,~\Delta_{\jph,\kph}^y)^\top,
\end{equation*}
where 
\begin{equation*}
\begin{aligned}
\Delta_{\jph,\kph}^x &= \begin{cases}
\min\left\lbrace
x_{\jph,\kph}^{[l]} - x_{\jph,\kph}^n,~
\half\alpha (x_{j+\frac{3}{2},\kph}^n - x_{\jph,\kph}^n)\right\rbrace, &x_{\jph,\kph}^{[l]} \geq x_{\jph,\kph}^n, \vspace{+3pt}\\
\max\left\lbrace
x_{\jph,\kph}^{[l]} - x_{\jph,\kph}^n,~\half\alpha (x_{\jmh,\kph}^n - x_{\jph,\kph}^n)\right\rbrace, &x_{\jph,\kph}^{[l]} < x_{\jph,\kph}^n,
\end{cases} \vspace{+3pt}\\
\Delta_{\jph,\kph}^y &= \begin{cases}
\min\left\lbrace
y_{\jph,\kph}^{[l]} - y_{\jph,\kph}^n,~
\half\alpha (y_{\jph,k+\frac{3}{2}}^n - y_{\jph,\kph}^n)\right\rbrace, &y_{\jph,\kph}^{[l]} \geq y_{\jph,\kph}^n, \vspace{+3pt}\\
\max\left\lbrace
y_{\jph,\kph}^{[l]} - y_{\jph,\kph}^n,~
\half\alpha (y_{\jph,\kmh}^n - y_{\jph,\kph}^n)\right\rbrace, &y_{\jph,\kph}^{[l]} < y_{\jph,\kph}^n,
\end{cases}
\end{aligned}
\end{equation*}
where the parameter $\alpha$ is taken as $0.9$ in this paper.

Once the mesh redistribution procedure is completed, the mesh velocity is finally defined as
\begin{equation*}
\w_{\jph,\kph} = \frac{\z_{\jph,\kph}^{n+1,\mathrm{ref}}-\z_{\jph,\kph}^{n}}{\dt},
\end{equation*}
where $\dt$ is precomputed from \eqref{EQ:Conventional-dt}. The resulting mesh velocity will be kept fixed over the entire time interval $[t^n,t^{n+1}]$.

\begin{remark}
In all numerical examples, we perform $3$--$8$ smoothing steps and $5$--$10$ Jacobi iterations per mesh distribution.
\end{remark}

\subsection{Bound-preserving correction framework}\label{Sec:BP-Correct}

In the previous sections, we have established a fully-discrete high-order AMM-PCCU scheme for the hyperbolic systems with non-conservative products. Due to discretization errors, however, the scheme does not necessarily preserve the physics-constraint admissible set $\mG$, which is assumed to be convex in this paper. The resulting loss of the bound-preserving (BP) property may deteriorate numerical stability and even lead to computational failure in practical simulations. To address this issue, we develop a BP correction procedure based on the flux-limiting strategy studied in \cite{Gu2026Bound, Gu2026Adaptive}. The procedure uses the D-GCL to decompose each SSP-RK3 stage into a convex combination of sub-cell schemes, which are then modified through convex limiting. 

The remainder of this section is organized as follows. We first present several auxiliary results in \S\ref{Sec:aux-result}. We then introduce the high-order sub-cell schemes and derive a decomposition of the AMM-PCCU scheme in \S\ref{Sec:subcell-H}. The BP correction procedure based on convex limiting is developed in \S\ref{Sec:subcell-L}. Finally, we establish preliminary results for the BP AMM-PCCU scheme in \S\ref{Sec:Pri-result}. 

\subsubsection{Auxiliary results}\label{Sec:aux-result}
We first establish several auxiliary results that provide the foundation for the subsequent design and analysis.

\begin{lemma}\label{Lem:Consistency}
The localized numerical flux operator $\mF$ is consistent, namely 
\begin{equation}\label{EQ:Consistency-mF}
\mF(\w, \n, \U, \U) = \bH(\U)\cdot\n - (\w\cdot\n)\U
\end{equation}
holds for arbitrary mesh velocity $\w$, normal vector $\n$, and vector $\U$.
\end{lemma}

\begin{proof}
Assume that $\U^- =\U^+=\U$ in \eqref{EQ:mF}. The path term $\B_{\Psi,j,k,s,r}$ always vanishes, as $\bPsi_{j,k,s,r}'(\tau) = \bm{0}$. This immediately yields $\K_{j,k,s,r}^\pm = \bH_{j,k,s,r}^\pm$. Substituting these expressions into \eqref{EQ:mF}, one obtains \eqref{EQ:Consistency-mF}. This completes the proof of Lemma \ref{Lem:Consistency}.
\end{proof}

\begin{lemma}\cite[Lemma 4]{Gu2026Bound}\label{Lem:Sum-Ln}
Let $L_{j,k,s}$ and $\n_{j,k,s}$ denote the length and outward unit normal of the $s$-th edge of $C_{j,k}$, respectively.
Then, for any quadrilateral cell,
\begin{equation*}
\sum_{s = 1}^{4} L_{j,k,s} \n_{j,k,s} = \bm{0}.
\end{equation*}
\end{lemma}

\begin{lemma}\cite[Lemma 5]{Gu2026Bound}\label{Lem:Sum-eta-w}
Let $\w_{j,k,s,r}$ denote the mesh velocity at the Gauss quadrature point $\z_{j,k,s,r}$ on the $s$-th edge of $C_{j,k}$, and let $\eta_r$ be the corresponding quadrature weight.
Then the following equality holds:
\begin{equation*}
\sum_{r=1}^{N_G} \eta_r \w_{j,k,s,r} = \w_{j,k,s}, 
\end{equation*}
where $\w_{j,k,s}$ is the mesh velocity of the mid-point of the $s$-th edge of $C_{j,k}$.
\end{lemma}

\begin{corollary}\label{Cor:Sum-1st-Flux}
For any two fixed states $\U_1$ and $\U_2$ for which
the numerical flux is well-defined, the following identity holds:
\begin{equation*}
\sum_{r=1}^{N_G}\eta_r\mF(\w_{j,k,s,r}, \n_{j,k,s},\U_1, \U_2) = \mF(\w_{j,k,s}, \n_{j,k,s},\U_1, \U_2).
\end{equation*}
\end{corollary}
\begin{proof}
Since $\U_1$ and $\U_2$ are independent of the quadrature index $r$, the quantities $\K_{j,k,s,r}$ and $\U_{j,k,s,r}$ defined in \eqref{EQ:AMM-FVM-QC} are independent of the index $r$. We therefore omit the quadrature index and denote them by $\K_{j,k,s}$ and $\U_{j,k,s}$, respectively. Applying Lemma \ref{Lem:Sum-eta-w} immediately yields
\begin{equation*}
\begin{aligned}
\sum_{r=1}^{N_G}\eta_r\mF(\w_{j,k,s,r}, \n_{j,k,s},\U_1, \U_2) &= \sum_{r=1}^{N_G}\eta_r\left[\K_{j,k,s} - \left(\w_{j,k,s,r}\cdot\n_{j,k,s}\right)\U_{j,k,s}\right] \\
&= \K_{j,k,s} - \left[\left(\sum_{r=1}^{N_G}\eta_r\w_{j,k,s,r}\right)\cdot\n_{j,k,s}\right]\U_{j,k,s} =  \mF(\w_{j,k,s}, \n_{j,k,s},\U_1, \U_2).
\end{aligned}
\end{equation*}
This finishes the proof of Corollary \ref{Cor:Sum-1st-Flux}.
\end{proof}

\subsubsection{High-order sub-cell schemes and decomposition of the AMM-PCCU scheme}\label{Sec:subcell-H}
We proceed to derive a decomposition of the AMM-PCCU scheme.  
Using Lemma \ref{Lem:Consistency}, Lemma \ref{Lem:Sum-Ln}, and the property of the numerical integration that $\sum_{r=1}^{N_G}\eta_r=1$,
the following expression vanishes:
\begin{equation*}
\bH(\overline{\U}_{j,k})\cdot \left(\sum_{s = 1}^{4} L_{j,k,s} \n_{j,k,s}\right)
=\sum_{s = 1}^{4} L_{j,k,s}\sum_{r=1}^{N_G}\eta_r\mF(\bm{0}, \n_{j,k,s},\overline{\U}_{j,k}, \overline{\U}_{j,k})
=\bm{0}.
\end{equation*}
Adding this expression to the right-hand side of \eqref{EQ:AMM-PCCU-mF} gives the equivalent formulation
\begin{equation*}
\begin{aligned}
\frac{\md}{\md t} \Big[\dvert{C_{j,k}(t)}\overline{\U}_{j,k}\Big] 
=& ~\sum_{s = 1}^{4} \bigg[ \B_{j,k,s} - L_{j,k,s} \sum_{r=1}^{N_G}\eta_r\Big( \mF(\w_{j,k,s,r}, \n_{j,k,s},\U_{j,k,s,r}^-, \U_{j,k,s,r}^+) - \mF(\bm{0}, \n_{j,k,s},\overline{\U}_{j,k}, \overline{\U}_{j,k})
\Big)\bigg] \vspace{+3pt}\\
=& ~\sum_{s = 1}^{4} \bigg[ \B_{j,k,s} - L_{j,k,s} \sum_{r=1}^{N_G}\eta_r\Big( \mF(\w_{j,k,s,r}, \n_{j,k,s},\U_{j,k,s,r}^-, \U_{j,k,s,r}^+) - \mF(\w_{j,k,s,r}, \n_{j,k,s},\overline{\U}_{j,k}, \overline{\U}_{j,k}) \vspace{+3pt}\\
&-\omega_{j,k,s,r}\overline{\U}_{j,k}
\Big)\bigg].
\end{aligned}
\end{equation*}

Based on this reformulation, we consider the $\ell$-th stage 
($\ell=1$, $2$, $3$) of the SSP-RK3 time discretization, which can be expressed in a unified form as
\begin{equation}\label{EQ:SSP-RK3-U}
\begin{small}
\begin{aligned}
\overline{\U}_{j,k}^{(\ell)} =& ~\beta_\ell\frac{\dvert{C_{j,k}^n}}{\dvert{C_{j,k}^{(\ell)}}}\overline{\U}_{j,k}^n + (1-\beta_\ell)\left\lbrace
\chfrac{\dvert{C_{j,k}^{(\ell-1)}}}{\dvert{C_{j,k}^{(\ell)}}}\overline{\U}_{j,k}^{(\ell-1)} + 
\chfrac{\dt^n}{\dvert{C_{j,k}^{(\ell)}}} \sum_{s = 1}^{4} \bigg[ \B_{j,k,s}^{(\ell-1)} \right.\vspace{+3pt}\\
&-\left.
 L_{j,k,s}^{(\ell-1)} \sum_{r=1}^{N_G}\eta_r\bigg( \mF(\w_{j,k,s,r}, \n_{j,k,s}^{(\ell-1)},\U_{j,k,s,r}^{(\ell-1),-}, \U_{j,k,s,r}^{(\ell-1),+}) - \mF(\w_{j,k,s,r}, \n_{j,k,s}^{(\ell-1)},\overline{\U}_{j,k}^{(\ell-1)}, \overline{\U}_{j,k}^{(\ell-1)})-\omega_{j,k,s,r}^{(\ell-1)}\overline{\U}_{j,k}^{(\ell-1)}
\bigg)\bigg]\right\rbrace,
\end{aligned}
\end{small}
\end{equation}
where $\overline{\U}_{j,k}^{(0)}=\overline{\U}_{j,k}^n$, $\overline{\U}_{j,k}^{(3)}=\overline{\U}_{j,k}^{n+1}$, and $\beta_1 = 0$, $\beta_2 = \nicefrac{3}{4}$, $\beta_3 = \nicefrac{1}{3}$. 
Meanwhile, the evolution of the corresponding intermediate cell area can be written as
\begin{equation}\label{EQ:SSP-RK3-C}
\begin{aligned}
\dvert{C_{j,k}^{(\ell)}} &= \beta_\ell\dvert{C_{j,k}^n} + (1-\beta_\ell)\left[\dvert{C_{j,k}^{(\ell-1)}} + \dt^n \sum_{s=1}^{4} L_{j,k,s}^{(\ell-1)} \sum_{r=1}^{N_G}\eta_r\omega_{j,k,s,r}^{(\ell-1)}\right] \\
&= \beta_\ell\dvert{C_{j,k}^n} + (1-\beta_\ell)\left[\dvert{C_{j,k}^{(\ell-1)}} + \dt^n \sum_{s=1}^{4} L_{j,k,s}^{(\ell-1)} \omega_{j,k,s}^{(\ell-1)}\right],
\end{aligned}
\end{equation}
where Lemma \ref{Lem:Sum-eta-w} has been employed in the second equality. 

Combining \eqref{EQ:SSP-RK3-U} with \eqref{EQ:SSP-RK3-C}, we decompose the $\ell$-th stage update \eqref{EQ:SSP-RK3-U} as
\begin{equation}\label{EQ:RK-Convex-Split}
\overline{\U}_{j,k}^{(\ell)} 
= \beta_\ell\frac{\dvert{C_{j,k}^n}}{\dvert{C_{j,k}^{(\ell)}}}\overline{\U}_{j,k}^n + (1-\beta_\ell)\chfrac{\widetilde{C}_{j,k}^{(\ell-1)}}{\dvert{C_{j,k}^{(\ell)}}}\sum_{s = 1}^{4}\frac{L_{j,k,s}^{(\ell-1)}}{\sum_{q=1}^4 L_{j,k,q}^{(\ell-1)}}\U_{j,k,s}^{(\ell-1),\mathrm{H}},
\end{equation}
where $\widetilde{C}_{j,k}^{(\ell-1)}$ is defined, with Lemma \ref{Lem:Sum-eta-w}, by
\begin{equation*}
\widetilde{C}_{j,k}^{(\ell-1)} 
= \dvert{C_{j,k}^{(\ell-1)}} + \dt^n \dsum_{s=1}^{4} L_{j,k,s}^{(\ell-1)} \dsum_{r=1}^{N_G}\eta_r
\omega_{j,k,s,r}^{(\ell-1)}
= \dvert{C_{j,k}^{(\ell-1)}} + \dt^n \dsum_{s=1}^{4} L_{j,k,s}^{(\ell-1)}\omega_{j,k,s}^{(\ell-1)},
\end{equation*}
and 
\begin{equation*}
\begin{aligned}
\U_{j,k,s}^{(\ell-1),\mathrm{H}} =& ~\overline{\U}_{j,k}^{(\ell-1)} + 
\chfrac{\lambda_{j,k}^{(\ell-1)}}{L_{j,k,s}^{(\ell-1)}}  \left[ \B_{j,k,s}^{(\ell-1)} \right. 
\\
&- \left. L_{j,k,s}^{(\ell-1)} \sum_{r=1}^{N_G}\eta_r\left( \mF(\w_{j,k,s,r}, \n_{j,k,s}^{(\ell-1)},\U_{j,k,s,r}^{(\ell-1),-}, \U_{j,k,s,r}^{(\ell-1),+}) - \mF(\w_{j,k,s,r}, \n_{j,k,s}^{(\ell-1)},\overline{\U}_{j,k}^{(\ell-1)}, \overline{\U}_{j,k}^{(\ell-1)})
\right)\right],
\end{aligned}
\end{equation*}
with 
\begin{equation*}
\lambda_{j,k}^{(\ell-1)} = \frac{\dt^n \sum_{s=1}^4 L_{j,k,s}^{(\ell-1)}}{\widetilde{C}_{j,k}^{(\ell-1)}}.
\end{equation*}
Using Corollary \ref{Cor:Sum-1st-Flux}, we further
simplify $\U_{j,k,s}^{(\ell-1),\mathrm{H}}$ as
\begin{equation}\label{EQ:U-H}
\begin{aligned}
\U_{j,k,s}^{(\ell-1),\mathrm{H}} =& \overline{\U}_{j,k}^{(\ell-1)} + 
\frac{\lambda_{j,k}^{(\ell-1)}}{L_{j,k,s}^{(\ell-1)}}  \left[ \B_{j,k,s}^{(\ell-1)} \right. \\
&- \left. L_{j,k,s}^{(\ell-1)} \left( \sum_{r=1}^{N_G}\eta_r\mF(\w_{j,k,s,r}, \n_{j,k,s}^{(\ell-1)},\U_{j,k,s,r}^{(\ell-1),-}, \U_{j,k,s,r}^{(\ell-1),+}) - \mF(\w_{j,k,s}, \n_{j,k,s}^{(\ell-1)},\overline{\U}_{j,k}^{(\ell-1)}, \overline{\U}_{j,k}^{(\ell-1)})
\right)\right],
\end{aligned}
\end{equation}
where $\w_{j,k,s}$ denotes the mesh velocity at the midpoint of the $s$-th edge of $C_{j,k}$. 

The term $\U_{j,k,s}^{(\ell-1),\mathrm{H}}$  represents a high-order scheme associated with the sub-cell $C_{j,k,s}$, hereafter referred to as a high-order sub-cell scheme.
In \eqref{EQ:RK-Convex-Split}, we have decomposed $\overline{\U}_{j,k}^{(\ell)}$ into a linear combination of the cell average $\overline{\U}_{j,k}^{n}$ and the sub-cell schemes $\U_{j,k,s}^{(\ell-1),\mathrm{H}}$, $s=1,2,3,4$. According to \eqref{EQ:SSP-RK3-C}, the coefficients in this linear combination sum to one. 

\subsubsection{First-order sub-cell scheme and BP correction procedure by convex limiting}\label{Sec:subcell-L}
The sub-cell scheme \eqref{EQ:U-H} obtained from high-order reconstruction does not necessarily preserve the BP property, since the reconstruction procedure and selection of time-step size may generate states outside the admissible set. Therefore, an additional limiting procedure is required to enforce the BP property. To this end, we first introduce the first-order counterpart of the high-order sub-cell scheme $\U_{j,k,s}^{(\ell-1),\mathrm{H}}$, denoted by $\U_{j,k,s}^{(\ell-1),\mathrm{L}}$.
When the solution $\U(x)$ is represented by its cell averages, the cell integral of the non-conservative products vanishes, namely $\B_{j,k,s}^{(\ell-1)}=\bm{0}$. Therefore, the first-order sub-cell scheme is given by
\begin{equation*}
\U_{j,k,s}^{(\ell-1),\mathrm{L}} = \overline{\U}_{j,k}^{(\ell-1)} - 
\lambda_{j,k}^{(\ell-1)} \left( \sum_{r=1}^{N_G}\eta_r\mF(\w_{j,k,s,r}, \n_{j,k,s}^{(\ell-1)},\overline{\U}_{j,k}^{(\ell-1)}, \overline{\U}_{\widehat{j},\widehat{k}}^{(\ell-1)}) - \mF(\w_{j,k,s}, \n_{j,k,s}^{(\ell-1)},\overline{\U}_{j,k}^{(\ell-1)}, \overline{\U}_{j,k}^{(\ell-1)})
\right),
\end{equation*}
where $\overline{\U}_{\widehat{j},\widehat{k}}^{(\ell-1)}$ denotes the cell average over the neighboring cell sharing the $s$-th edge of $C_{j,k}$.
According to Corollary \ref{Cor:Sum-1st-Flux}, we can further simplify the above first-order sub-cell scheme as 
\begin{equation}\label{EQ:U-L}
\U_{j,k,s}^{(\ell-1),\mathrm{L}} = \overline{\U}_{j,k}^{(\ell-1)} - 
\lambda_{j,k}^{(\ell-1)} \left( \mF(\w_{j,k,s}, \n_{j,k,s}^{(\ell-1)},\overline{\U}_{j,k}^{(\ell-1)}, \overline{\U}_{\widehat{j},\widehat{k}}^{(\ell-1)}) - \mF(\w_{j,k,s}, \n_{j,k,s}^{(\ell-1)},\overline{\U}_{j,k}^{(\ell-1)}, \overline{\U}_{j,k}^{(\ell-1)})
\right).
\end{equation}

We assume that $\U_{j,k,s}^{(\ell-1),\mathrm{L}}\in\mG$ can be analyzed under certain BP conditions. 
It allows us to modify the high-order sub-cell scheme $\U_{j,k,s}^{(\ell-1),\mathrm{H}}$ as follows. At each cell interface, we find $\theta_{j,k,s}^{(\ell-1)}\in[0,1]$ as large as possible, such that
\begin{equation}\label{EQ:U-H-mod}
\U_{j,k,s}^{(\ell-1),\mathrm{H},\mathrm{mod}} = \theta_{j,k,s}^{(\ell-1)}\U_{j,k,s}^{(\ell-1),\mathrm{H}} + (1-\theta_{j,k,s}^{(\ell-1)})\U_{j,k,s}^{(\ell-1),\mathrm{L}}\in\mG.
\end{equation} 
It can be seen that if $\U_{j,k,s}^{(\ell-1),\mathrm{H}}\in\mG$, then $\theta_{j,k,s}^{(\ell-1)} = 1$, otherwise $\theta_{j,k,s}^{(\ell-1)} < 1$.
We notice that the BP constraints for $\U_{j,k,s}^{(\ell-1),\mathrm{L}}\in\mG$ as well as the computation of the limiter $\theta_{j,k,s}^{(\ell-1)}$ depend on problems at hand. Taking the five-equation model of compressible two-medium flows as an example, we will systematically derive the corresponding BP conditions and specify the BP procedure in \S\ref{Sec:BP-AMM-PCCU-5EQ}.

If some components of \eqref{EQ:Govern-Eq} are in fully-conservative form, a common limiter must be used on both sides of each interface to preserve conservation of those components. For notational convenience, we use the subscript $s$ to identify the shared interface in the expressions associated with both neighboring cells. We define $\theta_s^{(\ell-1)} = \min\{\theta_{j,k,s},\theta_{\widehat{j},\widehat{k},s}\}$, and modify sub-cell schemes by
\begin{equation*}
\begin{aligned}
\U_{j,k,s}^{(\ell-1),\mathrm{H},\mathrm{mod}} &= \theta_s^{(\ell-1)}\U_{j,k,s}^{(\ell-1),\mathrm{H}} + (1-\theta_s^{(\ell-1)})\U_{j,k,s}^{(\ell-1),\mathrm{L}}\in\mG,\\
\U_{\widehat{j},\widehat{k},s}^{(\ell-1),\mathrm{H},\mathrm{mod}} &= \theta_s^{(\ell-1)}\U_{\widehat{j},\widehat{k},s}^{(\ell-1),\mathrm{H}} + (1-\theta_s^{(\ell-1)})\U_{\widehat{j},\widehat{k},s}^{(\ell-1),\mathrm{L}}\in\mG.
\end{aligned}
\end{equation*} 

After completing the above correction procedure, the modified BP sub-cell
scheme
$\U_{j,k,s}^{(\ell-1),\mathrm{H},\mathrm{mod}}$
is employed in place of the original high-order sub-cell scheme
$\U_{j,k,s}^{(\ell-1),\mathrm{H}}$
in \eqref{EQ:RK-Convex-Split}.
Similarly, the neighboring high-order sub-cell scheme
$\U_{\widehat{j},\widehat{k},s}^{(\ell-1),\mathrm{H}}$
is replaced by its BP counterpart
$\U_{\widehat{j},\widehat{k},s}^{(\ell-1),\mathrm{H},\mathrm{mod}}$.

In the following, we derive an equivalent BP  discretization using high-order and first-order sub-cell schemes. The modified sub-cell scheme $\U_{j,k,s}^{(\ell-1),\mathrm{H},\mathrm{mod}}$ can be reformulated as
\begin{equation*}
\begin{aligned}
\U_{j,k,s}^{(\ell-1),\mathrm{H},\mathrm{mod}} &= \theta_s^{(\ell-1)}\U_{j,k,s}^{(\ell-1),\mathrm{H}} + (1-\theta_s^{(\ell-1)})\U_{j,k,s}^{(\ell-1),\mathrm{L}} \\
&= \overline{\U}_{j,k}^{(\ell-1)} + 
\frac{\lambda_{j,k}^{(\ell-1)}}{L_{j,k,s}^{(\ell-1)}}
\left[ \B_{j,k,s}^{(\ell-1),\mathrm{mod}} 
- L_{j,k,s}^{(\ell-1)} \left(\mF_{j,k,s}^{\mathrm{mod}} - \mF(\w_{j,k,s}, \n_{j,k,s}^{(\ell-1)},\overline{\U}_{j,k}^{(\ell-1)}, \overline{\U}_{j,k}^{(\ell-1)})
\right)\right],
\end{aligned}
\end{equation*}
where 
\begin{equation*}
\begin{aligned}
\B_{j,k,s}^{(\ell-1),\mathrm{mod}} &= \theta_s^{(\ell-1)}\B_{j,k,s}^{(\ell-1)},\\
\mF_{j,k,s}^{\mathrm{mod}} &= \theta_s^{(\ell-1)}\sum_{r=1}^{N_G}\eta_r\mF(\w_{j,k,s,r}, \n_{j,k,s}^{(\ell-1)},\U_{j,k,s,r}^{(\ell-1),-}, \U_{j,k,s,r}^{(\ell-1),+}) + (1-\theta_s^{(\ell-1)})\mF(\w_{j,k,s}, \n_{j,k,s}^{(\ell-1)},\overline{\U}_{j,k}^{(\ell-1)}, \overline{\U}_{\widehat{j},\widehat{k}}^{(\ell-1)}).
\end{aligned}
\end{equation*}
The above formulations indicate that the BP convex limiting procedure modifies both the sub-cell integral of the non-conservative products and the localized flux across the cell interface. In particular, the localized flux is corrected by blending its high-order and first-order approximations.

\subsubsection{Preliminary results for the BP AMM-PCCU scheme}\label{Sec:Pri-result}
In the following Theorem \ref{TH:U-ell-BP}, we prove that $\overline{\U}_{j,k}^{(\ell)}\in\mG$ under a convex decomposition condition.
\begin{theorem}\label{TH:U-ell-BP}
Assume that the admissible set $\mG$ is convex and that $\dvert{C_{j,k}^n}>0$, $\overline{\U}_{j,k}^{n}\in\mG$ and $\U_{j,k,s}^{(\ell-1),\mathrm{L}}\in\mG$ for all $j$, $k$, and $s$. Then $\overline{\U}_{j,k}^{(\ell)}\in\mG$, provided that $\U_{j,k,s}^{(\ell-1),\mathrm{H}}$ are modified according to \eqref{EQ:U-H-mod} and the following condition for the convex decomposition holds:
\begin{equation}\label{EQ:PP-hat-C}
\widetilde{C}_{j,k}^{(\ell-1)} = \dvert{C_{j,k}^{(\ell-1)}} + \dt^n \dsum_{s=1}^{4} L_{j,k,s}^{(\ell-1)} \dsum_{r=1}^{N_G}\eta_r
\omega_{j,k,s,r}^{(\ell-1)} = \dvert{C_{j,k}^{(\ell-1)}} + \dt^n \dsum_{s=1}^{4} L_{j,k,s}^{(\ell-1)} \omega_{j,k,s}^{(\ell-1)}> 0.
\end{equation}
\end{theorem}
\begin{proof}
The BP correction \eqref{EQ:U-H-mod} ensures that
$\U_{j,k,s}^{(\ell-1),\mathrm{H},\mathrm{mod}}\in\mG$ for all $s=1,2,3,4$. Since $\dvert{C_{j,k}^n}>0$ and $\widetilde{C}_{j,k}^{(\ell-1)}>0$,
the intermediate area update \eqref{EQ:SSP-RK3-C} gives $\dvert{C_{j,k}^{(\ell)}}>0$. Consequently, the coefficients in \eqref{EQ:RK-Convex-Split} are nonnegative and, by \eqref{EQ:SSP-RK3-C}, sum to one. Thus, $\overline{\U}_{j,k}^{(\ell)}$ becomes a convex combination of $\overline{\U}_{j,k}^{n}$ and $\U_{j,k,s}^{(\ell-1),\mathrm{H},\mathrm{mod}}$, $s=1,2,3,4$. Since all these states belong to the convex set $\mG$, it immediately follows that $\overline{\U}_{j,k}^{(\ell)}\in\mG$. This completes the proof of Theorem \ref{TH:U-ell-BP}.
\end{proof}

\begin{remark}
Under the convex decomposition condition \eqref{EQ:PP-hat-C}, applying this BP framework to a particular system only requires establishing the BP property of the first-order sub-cell schemes $\U_{j,k,s}^{(\ell-1),\mathrm{L}}$ and determining the sub-cell BP limiters $\theta_{j,k,s}^{(\ell-1)}$ from the constraints defining $\mG$. The high-order sub-cell schemes need not be admissible before convex limiting.
\end{remark}

We close this section by proving that the D-GCL is preserved by the BP correction procedure.
\begin{theorem}\label{TH:D-GCL}
The proposed BP correction procedure preserves the discrete geometric conservation law.
\end{theorem}
\begin{proof}
Suppose that $\overline{\U}_{j,k}^{n}=\overline{\U}_{j,k}^{(\ell-1)}=\overline{\U}$ for all $j$ and $k$, where $\overline{\U}$ is a constant admissible state. Since the WENO reconstruction preserves constants, we have $\U_{j,k,s,r}^\pm \equiv \overline{\U}$ for all $j$, $k$, $s$, and $r$. As a result, the sub-cell integrals and path integrals
vanish, i.e.,
$\B_{j,k,s}\equiv\bm{0}$ and $\B_{\bPsi,j,k,s,r}\equiv\bm{0}$.
According to Corollary \ref{Cor:Sum-1st-Flux}, the modified localized flux reduces to
\begin{equation*}
\mF_{j,k,s}^{\mathrm{mod}} = \mF(\w_{j,k,s}, \n_{j,k,s}^{(\ell-1)},\overline{\U}, \overline{\U}).
\end{equation*}
Consequently, the $\ell$-th stage of the SSP-RK3 method becomes
\begin{equation*}
\begin{aligned}
\overline{\U}_{j,k}^{(\ell)} &= \beta_\ell\frac{\dvert{C_{j,k}^n}}{\dvert{C_{j,k}^{(\ell)}}}\overline{\U} + (1-\beta_\ell)\left[
\chfrac{\dvert{C_{j,k}^{(\ell-1)}}}{\dvert{C_{j,k}^{(\ell)}}}\overline{\U} -
\chfrac{\dt^n}{\dvert{C_{j,k}^{(\ell)}}} \sum_{s=1}^4 L_{j,k,s}\mF(\w_{j,k,s}, \n_{j,k,s}^{(\ell-1)},\overline{\U}, \overline{\U})\right] \\
&= \beta_\ell\frac{\dvert{C_{j,k}^n}}{\dvert{C_{j,k}^{(\ell)}}}\overline{\U} + (1-\beta_\ell)\left[
\chfrac{\dvert{C_{j,k}^{(\ell-1)}}}{\dvert{C_{j,k}^{(\ell)}}}\overline{\U} +
\chfrac{\dt^n}{\dvert{C_{j,k}^{(\ell)}}} \sum_{s=1}^4 L_{j,k,s}\omega_{j,k,s}^{(\ell-1)}\overline{\U}\right],
\end{aligned}
\end{equation*}
where the second equality follows from Lemma \ref{Lem:Consistency} and Lemma \ref{Lem:Sum-Ln}.
Employing the second formulation in \eqref{EQ:SSP-RK3-C}, we immediately obtain
\begin{equation*}
\overline{\U}_{j,k}^{(\ell)} = \overline{\U}.
\end{equation*}
This completes the proof of Theorem \ref{TH:D-GCL}.
\end{proof}

\section{Application of the BP AMM-PCCU scheme to two-medium flowsaa}\label{Sec:App-5EQ}
In this section, we consider an application of the BP AMM-PCCU scheme developed in \S\ref{Sec:BP-AMM-PCCU} to the five-equation model of compressible two-medium flows \cite{ALLAIRE2002577}. The governing equations are
\begin{equation}\label{EQ:Origin-FEQ}
\U_t + \nabla\cdot\widetilde{\bH} = \widetilde{B}^x(\U)\U_x + \widetilde{B}^y(\U)\U_y,
\end{equation}
where $\U = \begin{bmatrix}
z_1\rho_1,
~z_2\rho_2,
~\rho u,
~\rho v,
~E,
~z_1
\end{bmatrix}^\top$ and
\begin{equation*}
\widetilde{\bH} = (\widetilde{\F}, \widetilde{\G})
= \begin{bmatrix}
z_1\rho_1 u &z_1\rho_1 v\\
z_2\rho_2 u &z_2\rho_2 v\\
\rho u^2 + p &\rho uv\\
\rho uv &\rho v^2 + p\\
(E+p)u &(E+p)v\\
0 &0
\end{bmatrix}, \quad
\widetilde{B}^x(\U) = \begin{bmatrix}
0 &0 &0 &0 &0 &0 \\
0 &0 &0 &0 &0 &0 \\
0 &0 &0 &0 &0 &0 \\
0 &0 &0 &0 &0 &0 \\
0 &0 &0 &0 &0 &0 \\
0 &0 &0 &0 &0 &-u
\end{bmatrix}, \quad
\widetilde{B}^y(\U) = \begin{bmatrix}
0 &0 &0 &0 &0 &0 \\
0 &0 &0 &0 &0 &0 \\
0 &0 &0 &0 &0 &0 \\
0 &0 &0 &0 &0 &0 \\
0 &0 &0 &0 &0 &0 \\
0 &0 &0 &0 &0 &-v
\end{bmatrix}.
%
\end{equation*}
Here, $\rho=z_1\rho_1+z_2\rho_2$ denotes the mixture density, with $z_k\rho_k$ ($k=1,2$) representing the partial density of medium $k$. The variables $u$ and $v$ denote the velocity components in the $x$- and $y$-directions, respectively, and $p$ denotes the mixture pressure. The volume fraction of medium $k$ is denoted by $z_k$,
satisfying $z_1+z_2=1$. Furthermore, the total energy is given by $E = \rho e + \half\rho(u^2+v^2)$, where $\rho e = z_1\rho_1 e_1 + z_2\rho_2 e_2$ is the internal energy of mixture. 

Throughout this work, the system is closed by the ideal gas and stiffened gas equations of state (EOS), which are suitable for a broad class of gas-gas and gas-liquid problems, respectively. For each medium, the EOS can be expressed in the unified form
\begin{equation}\label{EQ:EOS-k}
p_k = (\gamma_k-1)\rho_k e_k - \gamma_k\pi_{\infty,k}, \quad
k=1,2,
\end{equation}
where $\gamma_k$ and $\pi_{\infty,k}$ denote the specific heat ratio and reference pressure of the $k$-th medium, respectively. They satisfy 
\begin{enumerate}[(1)]
\item $\gamma_k > 1$ for both gas and liquid. For gas-liquid configurations, we assume that $\gamma_l>\gamma_g>1$, where subscripts $l$ and $g$ refer to the liquid and gas, respectively.

\item $\pi_{\infty,k}>0$ for liquids, otherwise $\pi_{\infty,k}=0$ for gases. 
\end{enumerate}
Under the isobaric assumption $p_1=p_2=p$, the mixture EOS takes the form
\begin{equation}\label{EQ:EOS-Mix}
p = (\gamma-1)\rho e - \gamma\pi_\infty,
\end{equation}
where the specific heat ratio $\gamma$ and reference pressure $\pi_\infty$ in mixture are determined by
\begin{equation*}
\frac{1}{\gamma-1} = \frac{z_1}{\gamma_1-1} + \frac{z_2}{\gamma_2-1}, \qquad
\frac{\gamma\pi_\infty}{\gamma-1} = \frac{z_1\gamma_1\pi_{\infty,1}}{\gamma_1-1} + \frac{z_2\gamma_2\pi_{\infty,2}}{\gamma_2-1}.
\end{equation*}

When designing numerical schemes for the five-equation model, two fundamental properties must be taken into account.
The first one is the equilibrium-preserving property (E-property), which requires the numerical scheme to preserve initially uniform velocity and pressure at the discrete level. To characterize this property, we introduce the set of E-property
\begin{equation*}
\mathcal{E}
=
\left\{
\U \mid
u[\U]=u_0,\;
v[\U]=v_0,\;
p[\U]=p_0
\right\},
\end{equation*}
where $u_0$, $v_0$, and $p_0$ are initially constant velocity components and pressure.
The second one is the bound- and positivity-preserving property, which ensures that the numerical solution remains physically admissible. The mixture sound speed is given by
\begin{equation}\label{EQ:Sound-Speed}
c=\sqrt{\frac{\gamma(p+\pi_\infty)}{\rho}}=\sqrt{\frac{\gamma(\gamma-1)(\rho e-\pi_\infty)}{\rho}},
\end{equation}
To guarantee that the sound speed is real-valued and the relevant physical constraints are satisfied, we introduce the following BP admissible set:
\begin{equation*}
\mG = \{\U\mid (z_1\rho_1)[\U]>0, ~(z_2\rho_2)[\U] > 0, ~(\rho e -\pi_\infty)[\U] > 0, ~0\leq z_1[\U] \leq 1\}.
\end{equation*}
This set is convex provided that
$(\gamma_1-\gamma_2)(\pi_{\infty,1}-\pi_{\infty,2})
\geq 0$,
a condition satisfied by gas-gas configurations and gas-liquid configurations considered in this paper.  

\begin{remark}
The model is conventionally referred to as the ``five-equation model" because it comprises five equations in one dimension. In two dimensions, however, the system consists of six equations. The first five  are in fully-conservative form, while the last equation contains non-conservative products. Throughout the remainder of this paper, we still refer to this model conventionally as the five-equation model.
\end{remark}

The remainder of this section is organized as follows. We first introduce the AMM-PCCU scheme for the five-equation model in \S\ref{Sec:AMM-PCCU-5EQ}. We then establish the BP conditions and describe the corresponding correction procedure in \S\ref{Sec:BP-AMM-PCCU-5EQ}. Finally, we prove that the resulting BP AMM-PCCU scheme preserves the E-property in \S\ref{Sec:E-property}.

\subsection{AMM-PCCU discretization}\label{Sec:AMM-PCCU-5EQ}
In this section, we first give a reformulation of the five-equation model in \S\ref{Sec:Reform-5EQ}. Then, rotational invariance and rotated localized flux is introduced in \S\ref{Sec:RI}. Finally, evaluations of the sub-cell integral $\B_{j,k,s}$ and the path terms $\B_{\bPsi,j,k,s,r}$ are specified in \S\ref{Sec:sub-cell-path}.

\subsubsection{Reformulation of the five-equation model}\label{Sec:Reform-5EQ}
A direct application of the proposed BP AMM-PCCU framework to the five-equation model \eqref{EQ:Origin-FEQ}, however, does not necessarily preserve the E-property. To address this issue, we develop a new discretization strategy that preserves the E-property by reformulating \eqref{EQ:Origin-FEQ} to the general form
\begin{equation*}
\U_t + \nabla\cdot \bH(\U) = B^x(\U)\U_x + B^y(\U)\U_y,
\end{equation*}
with 
\begin{equation*}
\bH(\U) = (\F(\U),~\G(\U)) = \begin{bmatrix}
z_1\rho_1 u &z_1\rho_1 v\\
z_2\rho_2 u &z_2\rho_2 v\\
\rho u^2 + p &\rho uv\\
\rho uv &\rho v^2 + p\\
(E+p)u &(E+p)v\\
zu &zv
\end{bmatrix} = \widetilde{\bH} + \dwidetilde{\bH}, \quad
B^x(\U) = \frac{\partial\dwidetilde{\F}}{\partial\U}
+\widetilde{B}^x(\U), \quad
B^y(\U) = \frac{\partial\dwidetilde{\G}}{\partial\U}
+\widetilde{B}^y(\U),
\end{equation*}
where
\begin{equation*}
\dwidetilde{\bH} = (\dwidetilde{\F}, \dwidetilde{\G}), \quad
\dwidetilde{\F} = \begin{bmatrix}
0, &0, &0, &0, &0, &z_1 u
\end{bmatrix}^\top, \quad
\dwidetilde{\G} = \begin{bmatrix}
0, &0, &0, &0, &0, &z_1 v
\end{bmatrix}^\top.
\end{equation*}
In this formulation, the first five components of $B^x(\U)\U_x+B^y(\U)\U_y$ vanish, so that the first five equations are in fully-conservative form. 
The sixth component satisfies
\begin{equation*}
-\frac{z_1 u}{\rho} [(z_1\rho_1)_x + (z_2\rho_2)_x] + \frac{z_1}{\rho}(\rho u)_x -\frac{z_1 v}{\rho} [(z_1\rho_1)_y + (z_2\rho_2)_y] + \frac{z_1}{\rho}(\rho v)_y= z_1(u_x+v_y).
\end{equation*}
Thus, the equation for the volume fraction contains non-conservative products and can be written as
\begin{equation}\label{EQ:5EQ:vol-frac}
(z_1)_t + (z_1 u)_x + (z_1 v)_y = z_1(u_x + v_y).
\end{equation}

\begin{remark}
In the numerical discretization, there is no need to evaluate matrices $B^x$ and $B^y$. Instead, we make use of their special structure to evaluate the non-conservative products through the velocity components and volume fraction, as indicated by \eqref{EQ:5EQ:vol-frac}. This reduction will be introduced later in details.
\end{remark}

\subsubsection{Rotational invariance and rotated localized flux}\label{Sec:RI}
We first establish the rotational invariance of the reformulated system. This property allows us to express the numerical fluxes in local normal coordinates and guides the construction of paths of the variables involved in \eqref{EQ:5EQ:vol-frac}.
\begin{lemma}\label{Lem:RI}
Let $\T=\T(\theta)$ be a rotational matrix and $\T^{-1} = \T^{-1}(\theta)$ be its inverse for an arbitrary rotation angle $\theta\in[0,2\pi)$, that is 
\begin{equation*}
\T = \begin{bmatrix}
1 &0 &0 &0 &0 &0\\
0 &1 &0 &0 &0 &0\\
0 &0 &\cos\theta &\sin\theta &0 &0\\
0 &0 &-\sin\theta &\cos\theta &0 &0\\
0 &0 &0 &0 &1 &0\\
0 &0 &0 &0 &0 &1
\end{bmatrix}, \qquad
\T^{-1} = \begin{bmatrix}
1 &0 &0 &0 &0 &0\\
0 &1 &0 &0 &0 &0\\
0 &0 &\cos\theta &-\sin\theta &0 &0\\
0 &0 &\sin\theta &\cos\theta &0 &0\\
0 &0 &0 &0 &1 &0\\
0 &0 &0 &0 &0 &1
\end{bmatrix}.
\end{equation*}
Then for the unit vector $\n=(\cos\theta, \sin\theta)^\top$ and any state $\U$, the following rotational invariance identities hold:
\begin{equation}\label{EQ:RI-1}
\bH(\U)\cdot\n = \cos\theta\F(\U) + \sin\theta\G(\U) = \T^{-1}\F(\T\U),
\end{equation} 
\begin{equation}\label{EQ:RI-2}
\widetilde{\bH}(\U)\cdot\n = \cos\theta\widetilde{\F}(\U) + \sin\theta\widetilde{\G}(\U) = \T^{-1}\widetilde{\F}(\T\U),
\end{equation}
and
\begin{equation}\label{EQ:RI-3}
\cos\theta \widetilde{B}^x(\U) + \sin\theta \widetilde{B}^y(\U) = \widetilde{B}^x(\T\U) =\T^{-1}\widetilde{B}^x(\T\U),
\end{equation}

\end{lemma}

\begin{proof}
We first prove \eqref{EQ:RI-1}.
The rotated state $\widehat{\U}=\T\U$ is defined by
\begin{equation*}
\widehat{\U}=\T\U = \begin{bmatrix}
z_1\rho_1, &z_2\rho_2, &\rho \widehat{u}, &\rho \widehat{v}, &E, &z_1
\end{bmatrix}^\top,
\end{equation*}
where the rotated velocity components are
\begin{equation*}
\widehat{u}= u\cos\theta + v\sin\theta, \quad
\widehat{v}= v\cos\theta - u\sin\theta.
\end{equation*}
Since $\widehat{u}^2+\widehat{v}^2=u^2+v^2$, the rotational matrix only transforms the velocity components into the normal and tangential directions, while leaving the remaining components unchanged.

Evaluating $\F$ at $\widehat{\U}$ and applying
the inverse rotation gives
\begin{equation*}
\T^{-1}\F(\T\U) = \begin{bmatrix}
z_1\rho_1\widehat{u},
&z_2\rho_2\widehat{u},
&(\rho\widehat{u}^2 + p)\cos\theta -\rho\widehat{u}\widehat{v}\sin\theta,
&(\rho\widehat{u}^2 + p)\sin\theta +\rho\widehat{u}\widehat{v}\cos\theta,
&(E+p)\widehat{u},
&z_1 \widehat{u}
\end{bmatrix}^\top.
\end{equation*}
On the other hand, the physical flux in the normal
direction, namely $\bH(\U)\cdot\n$, takes the form
\begin{equation*}
\bH(\U)\cdot\n = \cos\theta\F(\U) + \sin\theta\G(\U) = \begin{bmatrix}
z_1\rho_1\widehat{u},
& z_2\rho_2\widehat{u},
& \rho u \widehat{u} + p\cos\theta,
& \rho v \widehat{u} + p\sin\theta,
& (E+p)\widehat{u},
& z_1 \widehat{u}
\end{bmatrix}^\top.
\end{equation*}
Finally, using the inverse transforms
$u=\widehat{u}\cos\theta-\widehat{v}\sin\theta$ and $v=\widehat{u}\sin\theta+\widehat{v}\cos\theta$, we obtain \eqref{EQ:RI-1}.

The identities in \eqref{EQ:RI-2} follow by
analogous calculations. Therefore, we omit its proof for the sake of brevity.

It remains to establish \eqref{EQ:RI-3}.
A direct calculation gives
\begin{equation*}
\cos\theta \widetilde{B}^x(\U) + \sin\theta \widetilde{B}^y(\U) = \operatorname{diag}(0,0,0,0,0,-u\cos\theta-v\sin\theta) = \operatorname{diag}(0,0,0,0,0,-\widehat{u}) = \widetilde{B}^x(\T\U).
\end{equation*}
Moreover, since only the sixth component of
$\widetilde{B}^x(\T\U)$ can be nonzero, and it will not be affected by the inverse rotation. The identities in \eqref{EQ:RI-3} therefore follow.

This completes the proof of Lemma \ref{Lem:RI}.
\end{proof}

Next, we use the rotational invariance to express the numerical flux in terms of a one-dimensional flux in the rotated coordinate system.
For each cell interface, let
$\T_{j,k,s}=\T(\theta_{j,k,s})$
denote the rotational matrix associated with the outward unit normal
$\n_{j,k,s}=[\cos\theta_{j,k,s},\sin\theta_{j,k,s}]^\top$.
We define the following rotated quantities
\begin{equation*}
\widehat{\U}_{j,k,s,r}^\pm
=
\T_{j,k,s}\U_{j,k,s,r}^\pm,
\quad
\widehat{\F}_{j,k,s,r}^\pm
=
\F(\widehat{\U}_{j,k,s,r}^\pm),\quad
\widehat{\B}_{\bPsi,j,k,s,r} 
=\T_{j,k,s}\B_{\bPsi,j,k,s,r}, \quad
\omega_{j,k,s,r}
=
\w_{j,k,s,r}\cdot\n_{j,k,s}.
\end{equation*}

We introduce the flux localization procedure in the rotated coordinate system. Define
\begin{equation*}
\widehat{\R}_{j,k,s,r}^-=\bm{0},
\qquad
\widehat{\R}_{j,k,s,r}^+
=
\widehat{\B}_{\bPsi,j,k,s,r}.
\end{equation*}
The rotated localized fluxes are given by
\begin{equation*}
\widehat{\K}_{j,k,s,r}^\pm = \widehat{\F}_{j,k,s,r}^\pm - \widehat{\R}_{j,k,s,r}^\pm.
\end{equation*}
It allows us to define the rotated numerical flux operator
$\widehat{\mF}$ by
\begin{equation}\label{EQ:mF-hat}
\widehat{\mF}(\omega_{j,k,s,r},\widehat{\U}_{j,k,s,r}^-, \widehat{\U}_{j,k,s,r}^+) = \begin{cases}
\widehat{\K}_{j,k,s,r}^- -\omega_{j,k,s,r}\widehat{\U}_{j,k,s,r}^-, & \omega_{j,k,s,r} \leq \widehat{a}_{j,k,s,r}^-,\vspace{+3pt}\\
\widehat{\K}_{j,k,s,r}^\ast - \omega_{j,k,s,r}\widehat{\U}_{j,k,s,r}^\ast, & \widehat{a}_{j,k,s,r}^- <\omega_{j,k,s,r} <\widehat{a}_{j,k,s,r}^+, \vspace{+3pt}\\
\widehat{\K}_{j,k,s,r}^+ -\omega_{j,k,s,r}\widehat{\U}_{j,k,s,r}^+, & \omega_{j,k,s,r} \geq \widehat{a}_{j,k,s,r}^+,
\end{cases}
\end{equation}
where 
\begin{equation}\label{EQ:Kast-Uast}
\begin{aligned}
\widehat{\K}_{j,k,s,r}^\ast &= \dfrac{\widehat{a}_{j,k,s,r}^+ \widehat{\K}_{j,k,s,r}^- - \widehat{a}_{j,k,s,r}^- \widehat{\K}_{j,k,s,r}^+}{\widehat{a}_{j,k,s,r}^+ - \widehat{a}_{j,k,s,r}^-} + \dfrac{\widehat{a}_{j,k,s,r}^+ \widehat{a}_{j,k,s,r}^-}{\widehat{a}_{j,k,s,r}^+ - \widehat{a}_{j,k,s,r}^-}(\widehat{\U}_{j,k,s,r}^+ - \widehat{\U}_{j,k,s,r}^-), \vspace{+3pt}\\
\widehat{\U}_{j,k,s,r}^\ast &= \dfrac{\widehat{a}_{j,k,s,r}^+ \widehat{\U}_{j,k,s,r}^+ - \widehat{a}_{j,k,s,r}^- \widehat{\U}_{j,k,s,r}^- + \widehat{\K}_{j,k,s,r}^- - \widehat{\K}_{j,k,s,r}^+}{\widehat{a}_{j,k,s,r}^+ - \widehat{a}_{j,k,s,r}^-}.
\end{aligned}
\end{equation}
The one-sided local speeds of propagation in the rotated coordinate system are estimated as
\begin{equation}\label{EQ:a-hat} 
\widehat{a}_{j,k,s,r}^- = \min\left\lbrace
\widehat{\lambda}_1(\widehat{\U}_{j,k,s,r}^-), \, \widehat{\lambda}_1(\widehat{\U}_{j,k,s,r}^+), \,
-\varepsilon^{\mathrm{CU}}\right\rbrace, \qquad
\widehat{a}_{j,k,s,r}^+ = \max\left\lbrace\widehat{
\lambda}_N(\widehat{\U}_{j,k,s,r}^-), \,
\widehat{\lambda}_N(\widehat{\U}_{j,k,s,r}^+), \,\varepsilon^{\mathrm{CU}}\right\rbrace.
\end{equation}
Here,
$\widehat{\lambda}_1\leq\widehat{\lambda}_2
\leq\dots\leq\widehat{\lambda}_N$
denote the eigenvalues of the Jacobian $\frac{\partial \F}{\partial \U} - B^x(\U)$ at the rotated state. The corresponding eigenstructure
for the five-equation model is given in
Appendix \ref{Append:Eigen-System}.
By Lemma \ref{Lem:RI} and the definitions in \eqref{EQ:a} and \eqref{EQ:a-hat}, the original and rotated one-sided
local speeds of propagation coincide, and they are explicitly expressed by
\begin{equation}\label{EQ:a-hat-pm}
\begin{aligned}
a_{j,k,s,r}^- &=
\widehat{a}_{j,k,s,r}^- = \min\left\lbrace
\widehat{u}_{j,k,s,r}^- - c_{j,k,s,r}^-, \, \widehat{u}_{j,k,s,r}^+ - c_{j,k,s,r}^+, \,
-\varepsilon^{\mathrm{CU}}\right\rbrace, \\
a_{j,k,s,r}^+ &=
\widehat{a}_{j,k,s,r}^+ = \max\left\lbrace
\widehat{u}_{j,k,s,r}^- + c_{j,k,s,r}^-, \, \widehat{u}_{j,k,s,r}^+ + c_{j,k,s,r}^+, \,,\varepsilon^{\mathrm{CU}}\right\rbrace.
\end{aligned}
\end{equation}

The following theorem establishes the relation between the original numerical flux $\mF(\w_{j,k,s,r},\n_{j,k,s},\U_{j,k,s,r}^-, \U_{j,k,s,r}^+)$ and its rotated counterpart $\widehat{\mF}(\omega_{j,k,s,r},\widehat{\U}_{j,k,s,r}^-, \widehat{\U}_{j,k,s,r}^+)$.
\begin{theorem}\label{TH:RI_Flux}
Let $\mF$ and $\widehat{\mF}$ be defined in \eqref{EQ:mF} and \eqref{EQ:mF-hat}, respectively. Then
\begin{equation*}
\mF(\w_{j,k,s,r},\n_{j,k,s},\U_{j,k,s,r}^-, \U_{j,k,s,r}^+) = \T_{j,k,s}^{-1}\widehat{\mF}(\omega_{j,k,s,r},\widehat{\U}_{j,k,s,r}^-, \widehat{\U}_{j,k,s,r}^+).
\end{equation*}
\end{theorem}

\begin{proof}
We consider three cases according to the position of the normal mesh velocity relative to the one-sided local speeds of propagation.

\textbf{Case I}: $\omega_{j,k,s,r} \leq \widehat{a}_{j,k,s,r}^-$. By rotational invariance and the definitions of the numerical fluxes, we have
\begin{equation*}
\begin{aligned}
\mF(\w_{j,k,s,r},\n_{j,k,s},\U_{j,k,s,r}^-, \U_{j,k,s,r}^+) &= \K_{j,k,s,r}^- - \omega_{j,k,s,r} \U_{j,k,s,r}^- = \bH(\U_{j,k,s,r}^-)\cdot\n_{j,k,s,r} - \omega_{j,k,s,r} \U_{j,k,s,r}^- \vspace{+3pt}\\
&= \T_{j,k,s}^{-1}\F(\T_{j,k,s}\U_{j,k,s,r}^-) - \omega_{j,k,s,r} \T_{j,k,s}^{-1}\T_{j,k,s}\U_{j,k,s,r}^- \vspace{+3pt}\\
&= \T_{j,k,s}^{-1}\Big(\F(\widehat{\U}_{j,k,s,r}^-)- \omega_{j,k,s,r} \widehat{\U}_{j,k,s,r}^-\Big)
=\T_{j,k,s}^{-1}\widehat{\mF}(\omega_{j,k,s,r},\widehat{\U}_{j,k,s,r}^-, \widehat{\U}_{j,k,s,r}^+),
\end{aligned}
\end{equation*}
which proves the identity in Case I.

\textbf{Case II}: $\widehat{a}_{j,k,s,r}^- < \omega_{j,k,s,r} < \widehat{a}_{j,k,s,r}^+$.
By the definition of $\widehat{\B}_{\bPsi,j,k,s,r}$, we have
\begin{equation*}
\R_{j,k,s,r}^+ = \B_{\bPsi,j,k,s,r} = \T_{j,k,s}^{-1}\widehat{\B}_{\bPsi,j,k,s,r}. 
\end{equation*}
This transformation, together with rotational invariance,
yields the following identities for the local fluxes: 
\begin{equation*}
\begin{aligned}
\K_{j,k,s,r}^+ &= \bH_{j,k,s,r}^+ - \R_{j,k,s,r}^+ = \T_{j,k,s}^{-1}\left( \F(\widehat{\U}_{j,k,s,r}^+) - \widehat{\B}_{\bPsi,j,k,s,r}\right) 
= \T_{j,k,s}^{-1}\widehat{\K}_{j,k,s,r}^+, \\
\K_{j,k,s,r}^- &= \T_{j,k,s}^{-1}\F(\widehat{\U}_{j,k,s,r}^-)=\T_{j,k,s}^{-1}\widehat{\K}_{j,k,s,r}^-.
\end{aligned}
\end{equation*}

We derive that
\begin{equation*}
\begin{aligned}
\mF(\w_{j,k,s,r},\n_{j,k,s},\U_{j,k,s,r}^-, \U_{j,k,s,r}^+) =& ~\K_{j,k,s,r}^\ast - \omega_{j,k,s,r}\U_{j,k,s,r}^\ast \vspace{+3pt}\\
=& ~\dfrac{a_{j,k,s,r}^+ \K_{j,k,s,r}^- - a_{j,k,s,r}^- \K_{j,k,s,r}^+}{a_{j,k,s,r}^+ - a_{j,k,s,r}^-} + \dfrac{a_{j,k,s,r}^+ a_{j,k,s,r}^-}{a_{j,k,s,r}^+ - a_{j,k,s,r}^-}(\U_{j,k,s,r}^+ - \U_{j,k,s,r}^-) \vspace{+3pt}\\
&-\omega_{j,k,s,r}\dfrac{a_{j,k,s,r}^+ \U_{j,k,s,r}^+ - a_{j,k,s,r}^- \U_{j,k,s,r}^- + \K_{j,k,s,r}^- - \K_{j,k,s,r}^+}{a_{j,k,s,r}^+ - a_{j,k,s,r}^-} \vspace{+3pt}\\
=& ~\T_{j,k,s}^{-1}\dfrac{\widehat{a}_{j,k,s,r}^+ \widehat{\K}_{j,k,s,r}^- - \widehat{a}_{j,k,s,r}^- \widehat{\K}_{j,k,s,r}^+}{\widehat{a}_{j,k,s,r}^+ - \widehat{a}_{j,k,s,r}^-} + \T_{j,k,s}^{-1}\dfrac{\widehat{a}_{j,k,s,r}^+ \widehat{a}_{j,k,s,r}^-}{\widehat{a}_{j,k,s,r}^+ - \widehat{a}_{j,k,s,r}^-}(\widehat{\U}_{j,k,s,r}^+ - \widehat{\U}_{j,k,s,r}^-) \vspace{+3pt}\\
&-\omega_{j,k,s,r}\T_{j,k,s}^{-1}\dfrac{\widehat{a}_{j,k,s,r}^+ \widehat{\U}_{j,k,s,r}^+ - \widehat{a}_{j,k,s,r}^- \widehat{\U}_{j,k,s,r}^- + \widehat{\K}_{j,k,s,r}^- - \widehat{\K}_{j,k,s,r}^+}{\widehat{a}_{j,k,s,r}^+ - \widehat{a}_{j,k,s,r}^-} \vspace{+3pt}\\
=& ~\T_{j,k,s}^{-1}\widehat{\mF}(\omega_{j,k,s,r},\widehat{\U}_{j,k,s,r}^-, \widehat{\U}_{j,k,s,r}^+).
\end{aligned}
\end{equation*}
This establishes the identity in Case II.

\textbf{Case III}: $\omega_{j,k,s,r} \geq \widehat{a}_{j,k,s,r}^+$. Using the same transformation identities, we find that
\begin{equation*}
\begin{aligned}
\mF(\w_{j,k,s,r},\n_{j,k,s},\U_{j,k,s,r}^-, \U_{j,k,s,r}^+) &= \K_{j,k,s,r}^+ - \omega_{j,k,s,r} \U_{j,k,s,r}^+ = \T_{j,k,s}^{-1}\left(\widehat{\K}_{j,k,s,r}^+ - \omega_{j,k,s,r} \widehat{\U}_{j,k,s,r}^+ \right) \\
&=\T_{j,k,s}^{-1}\widehat{\mF}(\omega_{j,k,s,r},\widehat{\U}_{j,k,s,r}^-, \widehat{\U}_{j,k,s,r}^+).
\end{aligned}
\end{equation*}
Thus, the identity also holds in Case III

Combining three cases above, we have completed the proof of theorem \ref{TH:RI_Flux}.
\end{proof}

Theorem \ref{TH:RI_Flux} immediately yields an equivalent formulation of the semi-discrete AMM-PCCU scheme in terms of the rotated numerical flux, which we describe in the corollary below.
\begin{corollary}\label{Cor:AMM-PCCU-mFhat}
The semi-discrete AMM-PCCU scheme \eqref{EQ:AMM-PCCU-mF} can be equivalently  written as
\begin{equation*}
\frac{\md}{\md t} \Big[\dvert{C_{j,k}(t)}\overline{\U}_{j,k}\Big] 
= -\sum_{s=1}^4 L_{j,k,s}\sum_{r=1}^{N_G}\eta_r \T_{j,k,s}^{-1}\widehat{\mF}(\omega_{j,k,s,r},\widehat{\U}_{j,k,s,r}^-, \widehat{\U}_{j,k,s,r}^+) + \sum_{s=1}^4\B_{j,k,s}.
\end{equation*}
\end{corollary}

\subsubsection{Evaluation of sub-cell integrals and path terms}
\label{Sec:sub-cell-path}

We now apply the AMM-PCCU scheme developed in \S\ref{Sec:Semi-AMM-PCCU} to the five-equation model. Specifically, we describe the evaluation of the sub-cell integral $\B_{j,k,s}$ and the path term $\B_{\bPsi,j,k,s,r}$. 
We notice that the involved quantities depend on the SSP-RK3 stage $\ell$, but we temporarily omit this dependence for the sake of brevity.

To evaluate the sub-cell integral $\B_{j,k,s}$ and the path term $\B_{\bPsi,j,k,s,r}$, high-order WENO reconstruction is needed. We specify the WENO reconstruction procedure with characteristic projections.
For each sub-cell $C_{j,k,s}$, we compute the left and right eigen-matrices $\bm{L}$ and $\bm{R}$ using the cell average $\overline{\U}_{j,k}$ and the normal vector $\n_{j,k,s}$; see Appendix \ref{Append:Eigen-System}. These matrices are held fixed during reconstruction. We first project the cell averages on the reconstruction stencil into characteristic space using $\bm{L}$. The $k$-exact-based WENO reconstruction is then applied to each characteristic variable to obtain a reconstruction polynomial; see Appendix \ref{Append:AI-WENO}. 
The reconstructed polynomials are used to evaluate values at quadrature points inside the sub-cell $C_{j,k,s}$ and on the $s$-edge of $C_{j,k,s}$. Meanwhile, the first partial derivatives at the quadrature points inside the sub-cell $C_{j,k,s}$ are evaluated by the first partial derivatives of these reconstructed polynomials.
Finally, the values and first partial derivatives are transformed back to the physical space using $\bm{R}$. 

We evaluate the sub-cell integral $\B_{j,k,s}$. According to \eqref{EQ:5EQ:vol-frac}, the sub-cell integral $\B_{j,k,s}$ takes the form
\begin{equation*}
\B_{j,k,s} = \begin{bmatrix}
0, &0, &0, &0, &0, &\displaystyle\iint_{C_{j,k,s}} z_1(u_x+v_y)\;\md x\md y
\end{bmatrix}^\top.
\end{equation*}
Since its first five components vanish, only the sixth component needs to be evaluated. After WENO reconstruction, the required velocity derivatives are computed from the reconstructed conservative variables and their first partial derivatives. Thus, the sub-cell integral $\B_{j,k,s}$ can be approximated by a quadrature rule with sufficient algebraic accuracy to retain the prescribed order of the scheme.

We now evaluate the path term $\B_{\bPsi,j,k,s,r}$. 
According to Lemma \ref{Lem:RI}, we can reformulate $\B_{\bPsi,j,k,s,r}$ as
\begin{equation}\label{EQ:B_Psi_Reform}
\begin{aligned}
\B_{\bPsi,j,k,s,r} =& ~\int_0^1 \Big[ B^x\big(\bPsi_{j,k,s,r}(\tau)\big) \cos\theta_{j,k,s} + 
B^y\big(\bPsi_{j,k,s,r}(\tau)\big) \sin\theta_{j,k,s} \Big]\frac{\md \bPsi_{j,k,s,r}(\tau)}{\md \tau}\;\md \tau\\
=& ~\int_0^1 \left[ \frac{\md\dwidetilde{\F}\big(\bPsi_{j,k,s,r}(\tau)\big)}{\md \tau}\cos\theta_{j,k,s} 
+ \frac{\md \dwidetilde{\G}\big(\bPsi_{j,k,s,r}(\tau)\big)}{\md \tau}\sin\theta_{j,k,s} \right]\;\md \tau \\
&+ \int_0^1 \left[ 
\widetilde{B}^x\big(\bPsi_{j,k,s,r}(\tau)\big)\cos\theta_{j,k,s} + \widetilde{B}^y\big(\bPsi_{j,k,s,r}(\tau)\big)\sin\theta_{j,k,s}
\right]\frac{\md \bPsi_{j,k,s,r}(\tau)}{\md \tau}\,\md \tau\\
=& ~\T_{j,k,s}^{-1}\left[\dwidetilde{\F}(\widehat{\U}_{j,k,s,r}^+) - \dwidetilde{\F}(\widehat{\U}_{j,k,s,r}^-)
+
\dint_0^1\widetilde{B}^x\big(\widehat{\bPsi}_{j,k,s,r}(\tau)\big) \frac{\md \widehat{\bPsi}_{j,k,s,r}(\tau)}{\md \tau}\;\md \tau\right],
\end{aligned}
\end{equation}
where $\widehat{\bPsi}_{j,k,s,r}$ denotes the path connecting
$\widehat{\U}_{j,k,s,r}^-$ and
$\widehat{\U}_{j,k,s,r}^+$, defined by
\begin{equation*}
\widehat{\bPsi}_{j,k,s,r}(\tau)
=
\T_{j,k,s}\bPsi_{j,k,s,r}(\tau),
\qquad \tau\in[0,1].
\end{equation*}
This reformulation immediately gives explicit expression for $\widehat{\B}_{\bPsi,j,k,s,r}$:
\begin{equation}\label{EQ:Path-ND}
\widehat{\B}_{\bPsi,j,k,s,r} 
=\T_{j,k,s}\B_{\bPsi,j,k,s,r}
=\dwidetilde{\F}(\widehat{\U}_{j,k,s,r}^+) - \dwidetilde{\F}(\widehat{\U}_{j,k,s,r}^-)
+
\dint_0^1\widetilde{B}^x\big(\widehat{\bPsi}_{j,k,s,r}(\tau)\big) \frac{\md \widehat{\bPsi}_{j,k,s,r}(\tau)}{\md \tau}\;\md \tau.
\end{equation}
As indicated in \eqref{EQ:B_Psi_Reform} and \eqref{EQ:Path-ND}, evaluating $\B_{\bPsi,j,k,s,r}$ requires prescribing the family of paths only for the normal velocity $\widehat{u}$ and the volume fraction $z_1$, since
\begin{equation*}
\dint_0^1\widetilde{B}^x\big(\widehat{\bPsi}_{j,k,s,r}(\tau)\big) \frac{\md \widehat{\bPsi}_{j,k,s,r}(\tau)}{\md \tau}\;\md \tau  = \begin{bmatrix}
0, &0, &0, &0, &0, & -\dint_0^1 \widehat{u}_{j,k,s,r}(\tau)(z_1)_{j,k,s,r}'(\tau)\;\md \tau
\end{bmatrix}^\top.
\end{equation*} 
Thus, it remains to evaluate the path integral
\begin{equation*}
\dint_0^1 \widehat{u}_{j,k,s,r}(\tau)(z_1)_{j,k,s,r}'(\tau)\;\md \tau.
\end{equation*}
The paths should not only reasonably approximate the non-conservative products, but also facilitate the derivation of mild BP CFL conditions.

For the volume fraction $z_1$, we use the linear path
\begin{equation*}
(z_1)_{j,k,s,r}(\tau) = (z_1)_{j,k,s,r}^- + \tau\left[(z_1)_{j,k,s,r}^+ - (z_1)_{j,k,s,r}^-\right].
\end{equation*}
Its derivative,
\begin{equation*}
(z_1)_{j,k,s,r}'(\tau) = (z_1)_{j,k,s,r}^+ - (z_1)_{j,k,s,r}^-,
\end{equation*}
is constant along the path, so that this path accurately captures the variation of $z_1$ across the cell interface. As a result, the corresponding path integral depends only on the average of the normal velocity. 

The construction of the path for $\widehat{u}$, however, is considerably more subtle. A straightforward linear interpolation of the normal velocity $\widehat{u}$ would generally introduce an inconsistency between the velocity appearing explicitly in the last equation of volume fraction and the velocity implicitly embedded in the CU discretizations of the leading five conservative equations. Such an inconsistency deteriorates the coupling between the conservative and non-conservative parts of the numerical scheme, leading to more restrictive BP conditions; see \cite{Fu2025Bound}.
To preserve this intrinsic coupling, we follow \cite{Fu2025Bound} to construct the velocity path implicitly using the state $\widehat{\U}_{j,k,s,r}^\ast$, which is defined in \eqref{EQ:Kast-Uast}, by requiring that
\begin{equation*}
\int_0^1 \widehat{u}_{j,k,s,r}(\tau) \;\md \tau = \widehat{u}_{j,k,s,r}^\ast = \frac{\widehat{\rho u}_{j,k,s,r}^\ast}{\widehat{\rho}_{j,k,s,r}^\ast},
\end{equation*}
where $\widehat{\rho}_{j,k,s,r}^\ast$ and $\widehat{\rho u}_{j,k,s,r}^\ast$ can be extracted from $\widehat{\U}_{j,k,s,r}^\ast$. In this way, the velocity used in the discretization of the non-conservative equation is made fully consistent with that hidden in the CU fluxes for the leading five fully-conservative equations. With this construction, we obtain
\begin{equation*}
\dint_0^1 \widehat{u}_{j,k,s,r}(\tau)(z_1)_{j,k,s,r}'(\tau)\;\md \tau
= \widehat{u}_{j,k,s,r}^\ast \left((z_1)_{j,k,s,r}^+ - (z_1)_{j,k,s,r}^-\right).
\end{equation*}
Eventually, the path term $\B_{\bPsi,j,k,s,r}$ is approximated by
\begin{equation*}
\begin{aligned}
\B_{\bPsi,j,k,s,r} &= \T_{j,k,s}^{-1}\left[\dwidetilde{\F}(\widehat{\U}_{j,k,s,r}^+) - \dwidetilde{\F}(\widehat{\U}_{j,k,s,r}^-)
+
\dint_0^1\widetilde{B}^x\big(\widehat{\bPsi}_{j,k,s,r}(\tau)\big) \frac{\md \widehat{\bPsi}_{j,k,s,r}(\tau)}{\md \tau}\;\md \tau\right]\\
& = \begin{bmatrix}
0, &0, &0, &0, &0, & (z_1\widehat{u})_{j,k,s,r}^+ - (z_1\widehat{u})_{j,k,s,r}^- -\widehat{u}_{j,k,s,r}^\ast \left((z_1)_{j,k,s,r}^+ - (z_1)_{j,k,s,r}^-\right)
\end{bmatrix}^\top.
\end{aligned}
\end{equation*} 
 
\subsection{BP conditions and correction procedure}\label{Sec:BP-AMM-PCCU-5EQ}

We now apply the BP correction procedure developed in \S\ref{Sec:BP-Correct} to the five-equation model. We first derive sufficient conditions for the first-order sub-cell schemes to satisfy
$\U_{j,k,s}^{(\ell-1),\mathrm{L}}\in\mG$ in \S\ref{Sec:BP-1st-sub-cell}.
These conditions provide the basis for the subsequent convex limiting procedure in \S\ref{Sec:MCL}.
\subsubsection{BP conditions for the first-order sub-cell schemes}\label{Sec:BP-1st-sub-cell}
\begin{lemma}\label{Lem:Uast-BP}
Let the quantities $\widehat{\K}_{j,k,s}^{(\ell-1),\ast}$, $\widehat{\U}_{j,k,s}^{(\ell-1),\ast}$, and
$\widehat{a}_{j,k,s}^{(\ell-1),\pm}$ denote the first-order counterparts of $\widehat{\K}_{j,k,s,r}^{(\ell-1),\ast}$, $\widehat{\U}_{j,k,s,r}^{(\ell-1),\ast}$, and $\widehat{a}_{j,k,s,r}^{(\ell-1),\pm}$, respectively. They are defined the same way as in \eqref{EQ:Kast-Uast} and \eqref{EQ:a-hat-pm}, with the reconstructed states
replaced by the corresponding cell averages
\begin{equation*}
\widehat{\U}_{j,k,s,r}^{(\ell-1),-} = \widehat{\U}_{j,k,s}^{(\ell-1)} = \T_{j,k,s}\overline{\U}_{j,k,s}^{(\ell-1)}, \quad
\widehat{\U}_{j,k,s,r}^{(\ell-1),+} = \widehat{\U}_{\widehat{j},\widehat{k},s}^{(\ell-1)} = \T_{j,k,s}^{(\ell-1)}\overline{\U}_{\widehat{j},\widehat{k},s}^{(\ell-1)}.
\end{equation*}
Assume that $\overline{\U}_{j,k}^{(\ell-1)}\in\mG$ for all $j$ and $k$. If the one-sided local speeds of propagation $\widehat{a}_{j,k,s}^{(\ell-1),\pm}$ satisfy
\begin{equation}\label{EQ:am-uast-ap}
\widehat{a}_{j,k,s}^{(\ell-1),-} \leq \widehat{u}_{j,k,s}^{(\ell-1),\ast} = \frac{\widehat{\rho u}_{j,k,s}^{(\ell-1),\ast}}{\widehat{\rho}_{j,k,s}^{(\ell-1),\ast}} \leq \widehat{a}_{j,k,s}^{(\ell-1),+},
\end{equation}
then $\widehat{\U}_{j,k,s}^{(\ell-1),\ast}\in\mG$.
\end{lemma}

\begin{proof}
Assume that $\overline{\U}_{j,k}^{(\ell-1)}\in\mG$ for all $j$ and $k$. Since the rotational transformation preserves the admissible set, we have $\widehat{\U}_{j,k,s}^{(\ell-1)}\in\mG$ and $\widehat{\U}_{\widehat{j},\widehat{k},s}^{(\ell-1)}\in\mG$. Following the flux localization procedure, we obtain $\widehat{\U}_{j,k,s}^{(\ell-1),\ast}$ by \eqref{EQ:Kast-Uast}. In particular, the intermediate volume fraction, with the prescribed family of paths, reads as
\begin{equation*}
(\widehat{z}_1)_{j,k,s}^{(\ell-1),\ast} = 
\dfrac{\widehat{u}_{j,k,s}^{(\ell-1),\ast}-\widehat{a}_{j,k,s}^{(\ell-1),-}}{\widehat{a}_{j,k,s}^{(\ell-1),+}-\widehat{a}_{j,k,s}^{(\ell-1),-}}(\widehat{z}_1)_{j,k,s}^{(\ell-1)}
+\dfrac{\widehat{a}_{j,k,s}^{(\ell-1),+}-\widehat{u}_{j,k,s}^{(\ell-1),\ast}}{\widehat{a}_{j,k,s}^{(\ell-1),+}-\widehat{a}_{j,k,s}^{(\ell-1),-}}(\widehat{z}_1)_{\widehat{j},\widehat{k},s}^{(\ell-1)}.
\end{equation*}
The state $\widehat{\U}_{j,k,s}^{(\ell-1),\ast}$ has the same form as that in \cite[Eq. (4.15)]{Fu2025Bound}. According to \cite[Theorem 4.1]{Fu2025Bound}, we have that $\widehat{\U}_{j,k,s}^{(\ell-1),\ast}\in\mG$. 
\end{proof}

Lemma \ref{Lem:Uast-BP} requires the condition \eqref{EQ:am-uast-ap}, but it may not be automatically satisfied when the wave speeds
$\widehat{a}_{j,k,s}^{(\ell-1),\pm}$ are evaluated by \eqref{EQ:a-hat-pm}.
Following \cite[Lemma 3.1]{Fu2025Bound}, we  introduce the modified estimates of one-sided local speeds of propagation:
\begin{equation}\label{EQ:a-hat-BP}
\begin{aligned}
\widehat{a}_{j,k,s}^{(\ell-1),-} &= \min \left\lbrace \widehat{u}_{j,k,s}^{(\ell-1)} - \widetilde{c}_{j,k}^{(\ell-1)},~
\widehat{u}_{\widehat{j},\widehat{k},s}^{(\ell-1)} - \widetilde{c}_{\widehat{j},\widehat{k}}^{(\ell-1)},~ 
-\varepsilon^{\mathrm{CU}} \right\rbrace, \vspace{+3pt}\\
\widehat{a}_{j,k,s}^{(\ell-1),+} &= \max \left\lbrace 
\widehat{u}_{j,k,s}^{(\ell-1)} 
+ \widetilde{c}_{j,k}^{(\ell-1)},~
\widehat{u}_{\widehat{j},\widehat{k},s}^{(\ell-1)} + \widetilde{c}_{\widehat{j},\widehat{k}}^{(\ell-1)},~
\varepsilon^{\mathrm{CU}} \right\rbrace,
\end{aligned}
\end{equation} 
where 
\begin{equation}\label{EQ:Mod-Sound}
\widetilde{c}_{j,k}^{(\ell-1)} := \sqrt{\left(c_{j,k}^{(\ell-1)}\right)^2 + \kappa\left(p_{j,k}^{(\ell-1)}\right) \frac{(\pi_{\infty})_{j,k}^{(\ell-1)}}{\rho_{j,k}^{(\ell-1)}}},
\qquad
\kappa(p) :=
\begin{cases}
0, & p \geq 0, \\
1, & p < 0.
\end{cases}
\end{equation}
The sound speed $\widetilde{c}_{\widehat{j},\widehat{k}}^{(\ell-1)}$ is defined similarly. With  modifications in \eqref{EQ:a-hat-BP}, the inequalities \eqref{EQ:am-uast-ap} automatically hold; see \cite[Lemma 3.1]{Fu2025Bound} for the detailed proof.

\begin{theorem}\label{Th:CFL-Cond-l}
Let $\U_{j,k,s}^{(\ell-1),\mathrm{L}}$ be defined by \eqref{EQ:U-L}, where the one-sided local speeds of propagation $\widehat{a}_{j,k,s}^{(\ell-1),\pm}$ are evaluated using \eqref{EQ:a-hat-BP}. Assume that $\overline{\U}_{j,k}^{(\ell-1)}\in\mG$ for all $j$ and $k$, then $\U_{j,k,s}^{(\ell-1),\mathrm{L}}\in\mG$, provided that \eqref{EQ:PP-hat-C} is satisfied, and
\begin{equation}\label{EQ:CFL-Cond}
\lambda_{j,k}^{(\ell-1)} \left( \omega_{j,k,s}^{(\ell-1)}-\widehat{a}_{j,k,s}^{(\ell-1),-} \right) = \chfrac{\dt^n \sum_{s=1}^4 L_{j,k,s}^{(\ell-1)}}{\widetilde{C}_{j,k}^{(\ell-1)}}\left( \omega_{j,k,s}^{(\ell-1)}-\widehat{a}_{j,k,s}^{(\ell-1),-} \right) \leq 1.
\end{equation}
\end{theorem}

\begin{proof}
By Theorem \ref{TH:RI_Flux}, \eqref{EQ:U-L} can be rewritten as
\begin{equation*}
\U_{j,k,s}^{(\ell-1),\mathrm{L}} = (\T_{j,k,s}^{(\ell-1)})^{-1}\left[\widehat{\U}_{j,k,s}^{(\ell-1)} - 
\lambda_{j,k}^{(\ell-1)} \left( \widehat{\mF}(\omega_{j,k,s}^{(\ell-1)},\widehat{\U}_{j,k,s}^{(\ell-1)}, \widehat{\U}_{\widehat{j},\widehat{k},s}^{(\ell-1)}) - \widehat{\mF}(\omega_{j,k,s}^{(\ell-1)},\widehat{\U}_{j,k,s}^{(\ell-1)}, \widehat{\U}_{j,k,s}^{(\ell-1)})
\right)\right],
\end{equation*} 
where $\omega_{j,k,s}^{(\ell-1)}=\w_{j,k,s}\cdot\n_{j,k,s}^{(\ell-1)}$, $\widehat{\U}_{j,k,s}^{(\ell-1)} = \T_{j,k,s}^{(\ell-1)}\overline{\U}_{j,k}^{(\ell-1)}$, and $\widehat{\U}_{\widehat{j},\widehat{k},s}^{(\ell-1)} = \T_{j,k,s}^{(\ell-1)}\overline{\U}_{\widehat{j},\widehat{k}}^{(\ell-1)}$. Since rotational transformation preserves the BP property, it suffices to prove that $\widehat{\U}_{j,k,s}^{(\ell-1),\mathrm{L}}\in\mG$, provided that $\widehat{\U}_{j,k,s}^{(\ell-1)}\in\mG$ for all $j$ and $k$, where 
\begin{equation}\label{EQ:Rotate-U-L}
\widehat{\U}_{j,k,s}^{(\ell-1),\mathrm{L}} = \T_{j,k,s}^{(\ell-1)}\U_{j,k,s}^{(\ell-1),\mathrm{L}} = \widehat{\U}_{j,k,s}^{(\ell-1)} - 
\lambda_{j,k}^{(\ell-1)} \left( \widehat{\mF}(\omega_{j,k,s}^{(\ell-1)},\widehat{\U}_{j,k,s}^{(\ell-1)}, \widehat{\U}_{\widehat{j},\widehat{k},s}^{(\ell-1)}) - \widehat{\mF}(\omega_{j,k,s}^{(\ell-1)},\widehat{\U}_{j,k,s}^{(\ell-1)}, \widehat{\U}_{j,k,s}^{(\ell-1)})
\right).
\end{equation}
The analysis is carried out according to three cases.

\textbf{Case I}: $\omega_{j,k,s}^{(\ell-1)} \leq \widehat{a}_{j,k,s}^{(\ell-1),-}$. In this case, the relation $\widehat{\U}_{j,k,s}^{(\ell-1),\mathrm{L}} = \widehat{\U}_{j,k,s}^{(\ell-1)}$ holds directly. Consequently, $\widehat{\U}_{j,k,s}^{(\ell-1),\mathrm{L}}\in\mG$ is trivially satisfied.

\textbf{Case II}: $\widehat{a}_{j,k,s}^{(\ell-1),-} < \omega_{j,k,s}^{(\ell-1)} < \widehat{a}_{j,k,s}^{(\ell-1),+}$. According to \eqref{EQ:Rotate-U-L}, $\widehat{\U}_{j,k,s}^{(\ell-1),\mathrm{L}}$ can be written as
\begin{equation*}
\widehat{\U}_{j,k,s}^{(\ell-1),\mathrm{L}} = \left[ 1-\lambda_{j,k}^{(\ell-1)}\left( \omega_{j,k,s}^{(\ell-1)}-\widehat{a}_{j,k,s}^{(\ell-1),-} \right) \right]\widehat{\U}_{j,k,s}^{(\ell-1)} + \lambda_{j,k}^{(\ell-1)}\left( \omega_{j,k,s}^{(\ell-1)}-\widehat{a}_{j,k,s}^{(\ell-1),-} \right)\widehat{\U}_{j,k,s}^{(\ell-1),\ast}.
\end{equation*}
Since $\widehat{\U}_{j,k,s}^{(\ell-1)}\in\mG$ and $\widehat{a}_{j,k,s}^{(\ell-1),\pm}$ are evaluated by \eqref{EQ:a-hat-BP}, we obtain $\widehat{\U}_{j,k,s}^{(\ell-1),\ast}\in\mG$
according to Lemma \ref{Lem:Uast-BP}. In addition, under the conditions \eqref{EQ:PP-hat-C} and \eqref{EQ:CFL-Cond}, the coefficient satisfies
\begin{equation*}
0 < \lambda_{j,k}^{(\ell-1)} \left( \omega_{j,k,s}^{(\ell-1)}-\widehat{a}_{j,k,s}^{(\ell-1),-} \right) \leq 1,
\end{equation*}
which implies that $\widehat{\U}_{j,k,s}^{(\ell-1),\mathrm{L}}$ is a convex combination of $\widehat{\U}_{j,k,s}^{(\ell-1)}$ and $\widehat{\U}_{j,k,s}^{(\ell-1),\ast}$. Therefore, $\widehat{\U}_{j,k,s}^{(\ell-1),\mathrm{L}}\in\mG$. 

\textbf{Case III}: $\omega_{j,k,s}^{(\ell-1)} \geq \widehat{a}_{j,k,s}^{(\ell-1),+}$. According to \eqref{EQ:Rotate-U-L}, we split $\widehat{\U}_{j,k,s}^{(\ell-1),\mathrm{L}}$ into
\begin{equation*}
\begin{aligned}
\widehat{\U}_{j,k,s}^{(\ell-1),\mathrm{L}} =& ~\left[ 1-\lambda_{j,k}^{(\ell-1)}\left( \omega_{j,k,s}^{(\ell-1)}-\widehat{a}_{j,k,s}^{(\ell-1),-} \right) \right]\widehat{\U}_{j,k,s}^{(\ell-1)} + \lambda_{j,k}^{(\ell-1)}\left( \widehat{a}_{j,k,s}^{(\ell-1),+} -\widehat{a}_{j,k,s}^{(\ell-1),-} \right)\widehat{\U}_{j,k,s}^{(\ell-1),\ast} \vspace{+3pt}\\
&+ \lambda_{j,k,s}^{(\ell-1)}\left(\omega_{j,k,s}^{(\ell-1)} -  \widehat{a}_{j,k,s}^{(\ell-1),+} \right)\widehat{\U}_{\widehat{j},\widehat{k},s}^{(\ell-1)}.
\end{aligned}
\end{equation*}
Following the same argument as in Case II, we conclude that $\widehat{\U}_{j,k,s}^{(\ell-1),\mathrm{L}}\in\mG$, provided condition \eqref{EQ:CFL-Cond} is satisfied. 

Combining three cases above, we complete the proof of Theorem \ref{Th:CFL-Cond-l}.
\end{proof}

\begin{remark}
It should be noted that the modified estimates of the one-sided local speeds of propagation in
\eqref{EQ:a-hat-BP} are used only in the first-order sub-cell scheme $\U_{j,k,s}^{(\ell-1),\mathrm{L}}$ to ensure its BP property. For the high-order sub-cell scheme $\U_{j,k,s}^{(\ell-1),\mathrm{H}}$,
the original estimates in \eqref{EQ:a-hat-pm} are still employed.
\end{remark}

\subsubsection{BP correction procedure by convex limiting}\label{Sec:MCL}
Having established the BP property of the first-order sub-cell schemes, we now specify the BP convex limiting procedure, which consists of two successive steps.

In the first step, we blend $\U_{j,k,s}^{(\ell-1),\mathrm{H}}$ with its first-order counterpart $\U_{j,k,s}^{(\ell-1),\mathrm{L}}$ to produce an intermediate sub-cell scheme $\U_{j,k,s}^{(\ell-1),\mathrm{Lin}}$, satisfying
\begin{equation}\label{EQ:Lin-BP-Var}
(z_1\rho_1)[\U_{j,k,s}^{(\ell-1),\mathrm{Lin}}] > 0, \quad
(z_2\rho_2)[\U_{j,k,s}^{(\ell-1),\mathrm{Lin}}] > 0, \quad
0\leq (z_1)[\U_{j,k,s}^{(\ell-1),\mathrm{Lin}}] \leq 1,
\end{equation}
which corresponds to adjustments of linear constraints. To determine the BP limiters, we introduce the limiter function $\Theta(\varphi, \U^{\mathrm{H}}, \U^{\mathrm{L}})$ as follows:
\begin{equation*}
\Theta(\varphi, \U^{\mathrm{H}}, \U^{\mathrm{L}}) = \begin{cases}
1, & \varphi[\U^{\mathrm{H}}] > 0,\\
\dfrac{\varphi[\U^{\mathrm{L}}] - \varepsilon_\mathrm{BP}}{\varphi[\U^{\mathrm{L}}] - \varphi[\U^{\mathrm{H}}]},
 & \varphi[\U^{\mathrm{H}}] < 0, \text{ and } \varphi[\U^{\mathrm{L}}] \geq \varepsilon_\mathrm{BP}, \\
0, &\text{otherwise},
\end{cases}
\end{equation*}
where $\varepsilon_\mathrm{BP}$ is a small positive number to avoid potential round-off errors, and $\varphi$ denotes any variable whose bounds are to be preserved. In this paper, we set $\varepsilon_\mathrm{BP} = 10^{-13}$.
Using the above limiter function, we compute
\begin{equation*}
\theta_{j,k,s}^{(\ell-1),z_i\rho_i} = \Theta(z_i\rho_i, \U_{j,k,s}^{(\ell-1),\mathrm{H}}, \U_{j,k,s}^{(\ell-1),\mathrm{L}}), \quad
\theta_{j,k,s}^{(\ell-1),z_i} = \Theta(z_i, \U_{j,k,s}^{(\ell-1),\mathrm{H}}, \U_{j,k,s}^{(\ell-1),\mathrm{L}}), \quad i=1,2,
\end{equation*}
for all $j$, $k$, and $s$, and define
\begin{equation*}
\theta_s^{(\ell-1),\mathrm{Lin}} = \min_{i=1,2}\left\lbrace 
\theta_{j,k,s}^{(\ell-1),z_i\rho_i}, \,
\theta_{j,k,s}^{(\ell-1),z_i}, \,
\theta_{\widehat{j},\widehat{k},s}^{(\ell-1),z_i\rho_i}, \,
\theta_{\widehat{j},\widehat{k},s}^{(\ell-1),z_i}\right\rbrace.
\end{equation*}
The high-order sub-cell schemes are subsequently modified to obtain intermediate sub-cell schemes
\begin{equation*}
\begin{aligned}
\U_{j,k,s}^{(\ell-1),\mathrm{Lin}} &= \theta_s^{(\ell-1),\mathrm{Lin}}\U_{j,k,s}^{(\ell-1),\mathrm{H}} + (1-\theta_s^{(\ell-1),\mathrm{Lin}})\U_{j,k,s}^{(\ell-1),\mathrm{L}}, \vspace{+3pt}\\
\U_{\widehat{j},\widehat{k},s}^{(\ell-1),\mathrm{Lin}} &= \theta_s^{(\ell-1),\mathrm{Lin}}\U_{\widehat{j},\widehat{k},s}^{(\ell-1),\mathrm{H}} + (1-\theta_s^{(\ell-1),\mathrm{Lin}})\U_{\widehat{j},\widehat{k},s}^{(\ell-1),\mathrm{L}}.
\end{aligned}
\end{equation*}
As a result, both $\U_{j,k,s}^{(\ell-1),\mathrm{Lin}}$ and $\U_{\widehat{j},\widehat{k},s}^{(\ell-1),\mathrm{Lin}}$ satisfy the linear constraints in \eqref{EQ:Lin-BP-Var}.
It is important to note that the same limiting parameter
$\theta_s^{(\ell-1),\mathrm{Lin}}$
is employed to modify
$\U_{j,k,s}^{(\ell-1),\mathrm{H}}$
and
$\U_{\widehat{j},\widehat{k},s}^{(\ell-1),\mathrm{H}}$, which preserves conservation of the conservative variables $z_1\rho_1$, $z_2\rho_2$, $\rho u$, $\rho v$, and $E$.

To further enforce the nonlinear admissibility condition, we perform a second convex limiting step. Specifically, the intermediate sub-cell scheme
$\U_{j,k,s}^{(\ell-1),\mathrm{Lin}}$
is blended with the first-order sub-cell scheme $\U_{j,k,s}^{(\ell-1),\mathrm{L}}$ to obtain the eventual modified sub-cell scheme $\U_{j,k,s}^{(\ell-1),\mathrm{H},\mathrm{mod}}$, which satisfies $\U_{j,k,s}^{(\ell-1),\mathrm{H},\mathrm{mod}}\in\mG$. To carry out the second step, we compute
\begin{equation*}
\theta_{j,k,s}^{(\ell-1),\rho e-\pi_\infty} = \Theta(\rho e-\pi_\infty, \U_{j,k,s}^{(\ell-1),\mathrm{Lin}}, \U_{j,k,s}^{(\ell-1),\mathrm{L}}),
\end{equation*}
for all $j$, $k$, and $s$, and define
\begin{equation*}
\theta_s^{(\ell-1),\mathrm{NLin}} = \min\left\lbrace 
\theta_{j,k,s}^{(\ell-1),\rho e-\pi_\infty}, \,
\theta_{\widehat{j},\widehat{k},s}^{(\ell-1),\rho e-\pi_\infty} \right\rbrace.
\end{equation*}
The final modified sub-cell schemes are
\begin{equation*}
\begin{aligned}
\U_{j,k,s}^{(\ell-1),\mathrm{H},\mathrm{mod}} &= \theta_s^{(\ell-1),\mathrm{NLin}}\U_{j,k,s}^{(\ell-1),\mathrm{Lin}} + (1-\theta_s^{(\ell-1),\mathrm{NLin}})\U_{j,k,s}^{(\ell-1),\mathrm{L}}, \vspace{+3pt}\\
\U_{\widehat{j},\widehat{k},s}^{(\ell-1),\mathrm{H},\mathrm{mod}} &= \theta_s^{(\ell-1),\mathrm{NLin}}\U_{\widehat{j},\widehat{k},s}^{(\ell-1),\mathrm{Lin}} + (1-\theta_s^{(\ell-1),\mathrm{NLin}})\U_{\widehat{j},\widehat{k},s}^{(\ell-1),\mathrm{L}}.
\end{aligned}
\end{equation*}
The common parameter
$\theta_s^{(\ell-1),\mathrm{NLin}}$
again preserves conservation of the conservative variables $z_1\rho_1$, $z_2\rho_2$, $\rho u$, $\rho v$, and $E$. 
Denote $\theta_s^{(\ell-1)}=\theta_s^{(\ell-1),\mathrm{Lin}}\theta_s^{(\ell-1),\mathrm{NLin}}$. The above modified states can be written equivalently as
\begin{equation}\label{EQ:theta-s}
\begin{aligned}
\U_{j,k,s}^{(\ell-1),\mathrm{H},\mathrm{mod}} &= \theta_s^{(\ell-1)}\U_{j,k,s}^{(\ell-1),\mathrm{H}} + (1-\theta_s^{(\ell-1)})\U_{j,k,s}^{(\ell-1),\mathrm{L}}, \vspace{+3pt}\\
\U_{\widehat{j},\widehat{k},s}^{(\ell-1),\mathrm{H},\mathrm{mod}} &= \theta_s^{(\ell-1)}\U_{\widehat{j},\widehat{k},s}^{(\ell-1),\mathrm{H}} + (1-\theta_s^{(\ell-1)})\U_{\widehat{j},\widehat{k},s}^{(\ell-1),\mathrm{L}}.
\end{aligned}
\end{equation}

Combining three stages of SSP-RK3 method, we conclude the following sufficient BP conditions in Theorem \ref{Th:CFL-Cond}.
\begin{theorem}\label{Th:CFL-Cond}
Suppose that $\overline{\U}_{j,k}^{n}\in\mG$ for all $j$ and $k$, and the high-order sub-cell schemes are modified by \eqref{EQ:theta-s}. If the conditions \eqref{EQ:PP-hat-C} and \eqref{EQ:CFL-Cond} are satisfied for all $j$, $k$, $s$, and $\ell$, then $\overline{\U}_{j,k}^{n+1}\in\mG$ for all $j$ and $k$.
\end{theorem}
\begin{proof}
We proceed by mathematical induction over the SSP-RK3 stages. Suppose that the cell averages at stage $\ell-1$ belong to $\mG$. Under conditions \eqref{EQ:PP-hat-C} and \eqref{EQ:CFL-Cond},
Theorem \ref{Th:CFL-Cond-l} ensures that the first-order sub-cell schemes belong to $\mG$. The BP convex limiting procedure subsequently produces admissible modified sub-cell schemes. Under condition \eqref{EQ:PP-hat-C}, Theorem \ref{TH:U-ell-BP} then gives $\overline{\U}_{j,k}^{(\ell)}\in\mG$. Starting from $\overline{\U}_{j,k}^{(0)} =\overline{\U}_{j,k}^{n}\in\mG$, we obtain the result at all three stages. In particular,
$\overline{\U}_{j,k}^{n+1} =\overline{\U}_{j,k}^{(3)}\in\mG$. This completes the proof of Theorem \ref{Th:CFL-Cond}.
\end{proof}

\subsection{E-property of the BP AMM-PCCU scheme}\label{Sec:E-property}
In this section, we establish the E-property of the proposed scheme, namely the preservation of uniform pressure and velocity. This property is essential for preventing spurious pressure and velocity oscillations near material interfaces. The analysis begins with the reconstruction step. Following \cite{Cheng2022A}, we show in Lemma \ref{Lem:WENO-E-Property} that the WENO reconstruction based on characteristic projections preserves the E-property on irregular quadrilateral meshes. When the WENO reconstruction is affine invariant, we also obtain that the reconstructed derivatives $u_x$ and $v_y$ vanish at equilibrium. We then establish a combination property of equilibrium states in Lemma \ref{Lem:Convex-E-Property}. Finally, Theorem \ref{Th:BP-AMM-PCCU-E-Property} shows that the E-property is retained by the BP correction procedure within the SSP-RK3 method.

\begin{lemma}\label{Lem:WENO-E-Property}
Assume that $\overline{\U}_{j,k}\in\mathcal{E}$ for all $j$ and $k$. Then the WENO reconstruction based on
characteristic projections preserves the E-property. In addition, if the reconstruction is affine-invariant, the reconstructed derivatives satisfy $u_x=v_y=0$.
\end{lemma}
\begin{proof}
Throughout this proof, the notation $\widetilde{\phi}$ denotes the quantity $\phi$ extracted from the constant matrices $\bL$ and $\bR$. Explicit expressions for these matrices are given in Appendix \ref{Append:Eigen-System}. When $\overline{\U}_{j,k}\in\mathcal{E}$, we have $\widetilde u=u_0$, $\widetilde v=v_0$, and $\widetilde p=p_0$.

The reconstruction consists of a characteristic projection, a component-by-component WENO reconstruction in characteristic space, and an inverse characteristic projection. 
First, the conservative cell averages are projected into characteristic space:
\begin{equation*}\label{EQ:Characteristic-Variables}
\V:=\bL\overline{\U} = \begin{bmatrix}
q_1,\, q_2,\, q_3,\, q_4,\, 	q_5,\, q_6
\end{bmatrix}^\top
= \begin{bmatrix}
\dfrac{\widetilde{\rho}_2\widetilde{e}_2}{2\widetilde{c}^2\widetilde{\Gamma}},\quad
z_1\rho_1 - \dfrac{\widetilde{y}_1\widetilde{\rho}_2\widetilde{e}_2}{\widetilde{c}^2\widetilde{\Gamma}},\quad
z_2\rho_2 - \dfrac{\widetilde{y}_2\widetilde{\rho}_2\widetilde{e}_2}{\widetilde{c}^2\widetilde{\Gamma}},\quad
z_1,\quad
0,\quad
\dfrac{\widetilde{\rho}_2\widetilde{e}_2}{2\widetilde{c}^2\widetilde{\Gamma}}
\end{bmatrix}^\top.
\end{equation*}
Applying the WENO reconstruction operator
$\mathcal{W}$ to each characteristic variable yields
\begin{equation*}
\mathcal{W}[\V] = \begin{bmatrix}
q_1,&\mathcal{W}[q_2],&\mathcal{W}[q_3],&\mathcal{W}[q_4],&0,&q_1
\end{bmatrix}^\top,
\end{equation*}
where we have used the constant-preserving property that $\mathcal{W}[\phi]=\phi$ for constant $\phi$.
The reconstructed conservative variables are then recovered through the inverse characteristic projection: 
\begin{equation*}
\bR\mathcal{W}[\V] = \begin{bmatrix}
2\widetilde{y}_1 q_1 + \mathcal{W}[q_2] \\
2\widetilde{y}_2 q_1 + \mathcal{W}[q_3] \\
u_0(2q_1 + \mathcal{W}[q_2] + \mathcal{W}[q_3]) \\
v_0(2q_1 + \mathcal{W}[q_2] + \mathcal{W}[q_3]) \\
2\widetilde{H}q_1 + \frac{u_0^2+v_0^2}{2}(\mathcal{W}[q_2] + \mathcal{W}[q_3]) - (\widetilde{\rho}_2\widetilde{e}_2-\widetilde{\rho}_1\widetilde{e}_1)\mathcal{W}[q_4] \\
\mathcal{W}[q_4]
\end{bmatrix}.
\end{equation*}

We first verify that the reconstruction preserves the uniform velocity components. A direct calculation gives
\begin{equation*}
\begin{aligned}
u[\bR\mathcal{W}[\bL\overline{\U}]] 
&= \frac{(\rho u)[\bR\mathcal{W}[\bL\overline{\U}]]}{\rho[\bR\mathcal{W}[\bL\overline{\U}]]} 
= \frac{u_0(2q_1 + \mathcal{W}[q_2] + \mathcal{W}[q_3])}{2\widetilde{y}_1 q_1 + \mathcal{W}[q_2] + 2\widetilde{y}_2 q_1 + \mathcal{W}[q_3]} 
= \frac{u_0(2q_1 + \mathcal{W}[q_2] + \mathcal{W}[q_3])}{2 q_1 + \mathcal{W}[q_2] +  \mathcal{W}[q_3]} = u_0,\\
v[\bR\mathcal{W}[\bL\overline{\U}]] 
&= \frac{(\rho v)[\bR\mathcal{W}[\bL\overline{\U}]]}{\rho[\bR\mathcal{W}[\bL\overline{\U}]]} 
= \frac{v_0(2q_1 + \mathcal{W}[q_2] + \mathcal{W}[q_3])}{2\widetilde{y}_1 q_1 + \mathcal{W}[q_2] + 2\widetilde{y}_2 q_1 + \mathcal{W}[q_3]} 
= \frac{v_0(2q_1 + \mathcal{W}[q_2] + \mathcal{W}[q_3])}{2 q_1 + \mathcal{W}[q_2] + \mathcal{W}[q_3]} = v_0.
\end{aligned}
\end{equation*}
To verify pressure preservation, we use the equation of state \eqref{EQ:EOS-k} to obtain
\begin{equation*}
\begin{aligned}
(\rho e)[\bR\mathcal{W}[\bL\overline{\U}]] &= E[\bR\mathcal{W}[\bL\overline{\U}]]-\frac{(\rho u)^2[\bR\mathcal{W}[\bL\overline{\U}]]+(\rho v)^2[\bR\mathcal{W}[\bL\overline{\U}]]}{2\rho[\bR\mathcal{W}[\bL\U]]} \\
&= 2\widetilde{H}q_1 + \frac{u_0^2+v_0^2}{2}(\mathcal{W}[q_2] + \mathcal{W}[q_3]) - (\widetilde{\rho}_2\widetilde{e}_2-\widetilde{\rho}_1\widetilde{e}_1)\mathcal{W}[q_4] - \half(2q_1 + \mathcal{W}[q_2] + \mathcal{W}[q_3])(u_0^2+v_0^2) \\
&= \mathcal{W}[q_4]\widetilde{\rho}_1\widetilde{e}_1 + (1-\mathcal{W}[q_4])\widetilde{\rho}_2\widetilde{e}_2\\
&= p_0\left(\frac{\mathcal{W}[q_4]}{\gamma_1-1}+\frac{1-\mathcal{W}[q_4]}{\gamma_2-1}\right) + \left(\frac{\mathcal{W}[q_4]\gamma_1\pi_{\infty,1}}{\gamma_1-1}+\frac{(1-\mathcal{W}[q_4])\gamma_2\pi_{\infty,2}}{\gamma_2-1}\right),
\end{aligned}
\end{equation*}
Here, the third equality follows from $\widetilde H-(u_0^2+v_0^2)/2 =\widetilde{c}^2\widetilde{\Gamma}$
and the expression for $q_1$. Combining the resulting identity with the mixture equation of state \eqref{EQ:EOS-Mix} yields $p[\bm R\mathcal W[\bm L\overline{\U}]]=p_0$. Thus, the WENO reconstruction based on characteristic projections preserves the E-property.

It remains to verify that the reconstructed derivatives $u_x$ and $v_y$ vanish when the WENO reconstruction is affine-invariant. The first partial derivatives of the characteristic variables are given by
\begin{equation*}
\mathcal{W}[\V]_x = \begin{bmatrix}
0,&\mathcal{W}[q_2]_x,&\mathcal{W}[q_3]_x,&\mathcal{W}[q_4]_x,&0,&0
\end{bmatrix}^\top, \quad
\mathcal{W}[\V]_y = \begin{bmatrix}
0,&\mathcal{W}[q_2]_y,&\mathcal{W}[q_3]_y,&\mathcal{W}[q_4]_y,&0,&0
\end{bmatrix}^\top.
\end{equation*}
When the WENO reconstruction is affine-invariant, we have 
\begin{equation*}
\mathcal{W}[q_2]_x = \left(\mathcal{W}[z_1\rho_1] - \dfrac{\widetilde{y}_1\widetilde{\rho}_2\widetilde{e}_2}{\widetilde{c}^2\widetilde{\Gamma}}\right)_x = \mathcal{W}[z_1\rho_1]_x, \qquad
\mathcal{W}[q_3]_x = \left(\mathcal{W}[z_2\rho_2] - \dfrac{\widetilde{y}_2\widetilde{\rho}_2\widetilde{e}_2}{\widetilde{c}^2\widetilde{\Gamma}}\right)_x = \mathcal{W}[z_2\rho_2]_x.
\end{equation*}
Similarly, we have 
\begin{equation*}
\mathcal{W}[q_2]_y = \mathcal{W}[z_1\rho_1]_y, \qquad
\mathcal{W}[q_3]_y = \mathcal{W}[z_2\rho_2]_y.
\end{equation*}
Transforming these derivatives back to physical space yields
\begin{equation*}
\begin{aligned}
\U_x &= \bR\mathcal{W}[\V]_x = \begin{bmatrix}
\mathcal{W}[z_1\rho_1]_x\\
\mathcal{W}[z_2\rho_2]_x\\
u_0(\mathcal{W}[z_1\rho_1]_x + \mathcal{W}[z_2\rho_2]_x)\\
v_0(\mathcal{W}[z_1\rho_1]_x + \mathcal{W}[z_2\rho_2]_x)\\
\frac{u_0^2+v_0^2}{2}(\mathcal{W}[z_1\rho_1]_x + \mathcal{W}[z_2\rho_2]_x)-(\widetilde{\rho}_2\widetilde{e}_2-\widetilde{\rho}_1\widetilde{e}_1)\mathcal{W}[z_1]_x\\
\mathcal{W}[z_1]_x
\end{bmatrix}, \\
\U_y &= \bR\mathcal{W}[\V]_y = \begin{bmatrix}
\mathcal{W}[z_1\rho_1]_y\\
\mathcal{W}[z_2\rho_2]_y\\
u_0(\mathcal{W}[z_1\rho_1]_y + \mathcal{W}[z_2\rho_2]_y)\\
v_0(\mathcal{W}[z_1\rho_1]_y + \mathcal{W}[z_2\rho_2]_y)\\
\frac{u_0^2+v_0^2}{2}(\mathcal{W}[z_1\rho_1]_y + \mathcal{W}[z_2\rho_2]_y)-(\widetilde{\rho}_2\widetilde{e}_2-\widetilde{\rho}_1\widetilde{e}_1)\mathcal{W}[z_1]_y\\
\mathcal{W}[z_1]_y
\end{bmatrix}.
\end{aligned}
\end{equation*}
The corresponding velocity derivatives therefore satisfy
\begin{equation*}
u_x = \frac{(\rho u)[\U_x] - u_0\left\lbrace(z_1\rho_1)[\U_x]+(z_2\rho_2)[\U_x]\right\rbrace}{(z_1\rho_1)[\bR\mathcal{W}[\V]]+(z_2\rho_2)[\bR\mathcal{W}[\V]]} = 0, \qquad
v_y = \frac{(\rho v)[\U_y] - v_0\left\lbrace(z_1\rho_1)[\U_y]+(z_2\rho_2)[\U_y]\right\rbrace}{(z_1\rho_1)[\bR\mathcal{W}[\V]]+(z_2\rho_2)[\bR\mathcal{W}[\V]]} = 0.
\end{equation*}

This completes the proof of Lemma \ref{Lem:WENO-E-Property}.
\end{proof}

The next lemma identifies conditions under which a linear combination of equilibrium states remains in $\mathcal{E}$.
\begin{lemma}\label{Lem:Convex-E-Property}
Let $\U_\ell = [m_1^\ell, m_2^\ell, m^\ell u_0, m^\ell v_0, E^\ell, z_1^\ell]^\top\in\mathcal{E}$ be given, with $m^\ell=m_1^\ell + m_2^\ell$, $\ell = 1,2,\ldots,M$. 
For any linear combination with coefficients $\alpha_\ell$ satisfying
\begin{equation*}
\sum_{\ell=1}^M \alpha_\ell = 1, 
\end{equation*}
if
\begin{equation*}
\rho\left[\sum_{\ell=1}^M \alpha_\ell \U_\ell\right]\neq 0,\qquad
\gamma\left[\sum_{\ell=1}^M \alpha_\ell \U_\ell\right]\neq 1,
\end{equation*}
then we have
\begin{equation*}
\sum_{\ell=1}^M \alpha_\ell \U_\ell\in\mathcal{E}.
\end{equation*}
\end{lemma}

\begin{proof}
We only present the proof for $M=2$, as the case $M>2$ follows by mathematical induction.

Denote $\U = \alpha_1 \U_1 + \alpha_2\U_2$. Using the expressions of $\U_1$ and $\U_2$, and the assumption that $\rho[\U]\neq 0$, we immediately obtain that
\begin{equation*}
u[\U] = \frac{\rho u[\U]}{\rho[\U]} = \frac{\alpha_1\left(m_1^1+m_2^1\right)u_0 + \alpha_2\left(m_1^2+m_2^2\right)u_0}{\alpha_1 m_1^1 + \alpha_2 m_1^2 + \alpha_1 m_2^1 + \alpha_2 m_2^2} = u_0,
\end{equation*}
and 
\begin{equation*}
v[\U] = \frac{\rho v[\U]}{\rho[\U]} = \frac{\alpha_1\left(m_1^1+m_2^1\right)v_0 + \alpha_2\left(m_1^2+m_2^2\right)v_0}{\alpha_1 m_1^1 + \alpha_2 m_1^2 + \alpha_1 m_2^1 + \alpha_2 m_2^2} = v_0.
\end{equation*}

To derive $p[\U] = p_0$, we first use equation of state \eqref{EQ:EOS-k} of each medium to obtain 
\begin{equation*}
\begin{aligned}
\frac{p_0}{\gamma_1-1} 
= \frac{p[\U_1]}{\gamma[\U_1]-1} 
= E^1 - \half \big(m_1^1+m_2^1\big)\big(u_0^2+v_0^2\big)
- \left( \frac{z_1^1 \gamma_1 \pi_{\infty,1}}{\gamma_1-1} + \frac{z_2^1 \gamma_2 \pi_{\infty,2}}{\gamma_2-1} \right), \\
\frac{p_0}{\gamma_2-1} 
= \frac{p[\U_2]}{\gamma[\U_2]-1}
= E^2 - \frac12 \big(m_1^2+m_2^2\big)\big(u_0^2+v_0^2\big)
- \left( \frac{z_1^2 \gamma_1 \pi_{\infty,1}}{\gamma_1-1} + \frac{z_2^2 \gamma_2 \pi_{\infty,2}}{\gamma_2-1} \right).
\end{aligned}
\end{equation*}
The mixture equation of state \eqref{EQ:EOS-Mix} then gives
\begin{equation*}
\begin{aligned}
\frac{p[\U]}{\gamma[\U]-1}
&= \alpha_1 E^1 + \alpha_2 E^2
- \half \left[ \alpha_1(m_1^1 + m_2^1) + \alpha_2(m_1^2 + m_2^2) \right](u^2+v^2) \\
&\quad - \left[
\frac{(\alpha_1 z_1^1 + \alpha_2 z_1^2)\gamma_1 \pi_{\infty,1}}{\gamma_1-1}
+ \frac{(\alpha_1 z_2^1 + \alpha_2 z_2^2)\gamma_2 \pi_{\infty,2}}{\gamma_2-1}
\right] \\
&= \frac{\alpha_1 p[\U_1]}{\gamma[\U_1]-1} + \frac{\alpha_2 p[\U_2]}{\gamma[\U_2]-1} \\
&= \left[
\alpha_1\left( \frac{z_1^1}{\gamma_1-1} + \frac{z_2^1}{\gamma_2-1} \right)
+ \alpha_2\left( \frac{z_1^2}{\gamma_1-1} + \frac{z_2^2}{\gamma_2-1} \right)
\right] p_0 \\
&= \left[\frac{z_1[\U]}{\gamma_1-1} + \frac{z_2[\U]}{\gamma_2-1}\right] p_0 
= \frac{p_0}{\gamma[\U]-1},
\end{aligned}
\end{equation*}
which, together with assumption $\gamma[\U] \neq 1$, implies that $p[\U] = p_0$.

This completes the proof of Lemma \ref{Lem:Convex-E-Property}.
\end{proof}

In the last theorem, we show that the BP AMM-PCCU scheme satisfies the E-property. 
\begin{theorem}\label{Th:BP-AMM-PCCU-E-Property}
Assume that
$\overline{\U}_{j,k}^{n}\in\mG\cap\mathcal{E}$
for all $j$ and $k$, and that the
characteristic-projection-based WENO reconstruction
is affine-invariant.
Suppose that all quantities involved in the numerical discretization are defined in \S\ref{Sec:AMM-PCCU-5EQ} and that the BP correction
procedure is applied at every SSP-RK3 stage following \S\ref{Sec:BP-AMM-PCCU-5EQ}.
If the BP conditions \eqref{EQ:PP-hat-C} and
\eqref{EQ:CFL-Cond} hold at every stage, then
\begin{equation*}
\overline{\U}_{j,k}^{(\ell)}
\in\mG\cap\mathcal{E},
\qquad \ell=1,2,3,
\end{equation*}
for all $j$ and $k$.
\end{theorem}

\begin{proof}
We proceed by induction over the SSP-RK3 stages.
The initial stage satisfies
$\overline{\U}_{j,k}^{(0)}
=\overline{\U}_{j,k}^{n}\in\mG\cap\mathcal{E}$.
Assume that
$\overline{\U}_{j,k}^{(\ell-1)}
\in\mG\cap\mathcal{E}$
for all $j$ and $k$.
We show that
$\overline{\U}_{j,k}^{(\ell)}
\in\mG\cap\mathcal{E}$.

For brevity, we temporarily suppress the stage
superscript $(\ell-1)$.
For example,
$\U_{j,k,s}^{(\ell-1),\mathrm{H}}$ and
$\U_{j,k,s}^{(\ell-1),\mathrm{L}}$
are denoted by
$\U_{j,k,s}^{\mathrm{H}}$ and
$\U_{j,k,s}^{\mathrm{L}}$, respectively.

We first derive a linear-combination representation
of the high-order sub-cell scheme. By Lemma \ref{Lem:WENO-E-Property}, the characteristic-projection-based WENO reconstruction preserves the uniform pressure and velocity, namely
\begin{equation*}
u[\overline{\U}_{j,k}] = u_{j,k,s,r}^{\pm}=u_0,\qquad
v[\overline{\U}_{j,k}] = v_{j,k,s,r}^{\pm}=v_0,\qquad
p_{j,k,s,r}^{\pm}=p_0.
\end{equation*}
Consequently, for each fixed cell interface,
\begin{equation*}
\begin{aligned}
\widehat{u}_{j,k,s} = \widehat{u}_{j,k,s,r}^{\pm}
&=
u_0\cos\theta_{j,k,s}
+v_0\sin\theta_{j,k,s}
=(\widehat{u}_0)_{j,k,s},
\\
\widehat{v}_{j,k,s} = \widehat{v}_{j,k,s,r}^{\pm}
&=
v_0\cos\theta_{j,k,s}
-u_0\sin\theta_{j,k,s}
=(\widehat{v}_0)_{j,k,s}.
\end{aligned}
\end{equation*}
The rotated interface states
$\widehat{\U}_{j,k,s,r}^{\pm}$ and the rotated cell average $\widehat{\U}_{j,k,s}$ therefore belong to
\begin{equation*}
\widehat{\mathcal E}_{j,k,s} =
\left\{
\widehat{\U}\mid
u[\widehat{\U}]=(\widehat{u}_0)_{j,k,s},~
v[\widehat{\U}]=(\widehat{v}_0)_{j,k,s},~
p[\widehat{\U}]=(p_0)_{j,k,s}
\right\}.
\end{equation*}

In addition, since the WENO reconstruction is affine-invariant, it ensures that the
reconstructed derivatives satisfy $u_x=v_y=0$,
so that the sub-cell integral $\B_{j,k,s}$ vanishes.

Moreover, the normal velocity associated with the intermediate CU state satisfies
\begin{equation*}
\begin{aligned}
\widehat{u}_{j,k,s,r}^{\ast}
&=
\frac{
\widehat{a}_{j,k,s,r}^{+}
\widehat{\rho}_{j,k,s,r}^{+}\widehat{u}_{j,k,s,r}^{+}
-
\widehat{a}_{j,k,s,r}^{-}
\widehat{\rho}_{j,k,s,r}^{-}\widehat{u}_{j,k,s,r}^{-}
+
\left(
\widehat{\rho}_{j,k,s,r}^{-}(\widehat{u}_{j,k,s,r}^{-})^2 + \widehat{p}_{j,k,s,r}^{-}
\right)
-\left(
\widehat{\rho}_{j,k,s,r}^{+}(\widehat{u}_{j,k,s,r}^{+})^2 + \widehat{p}_{j,k,s,r}^{+}
\right)}
{\widehat{a}_{j,k,s,r}^{+}
\widehat{\rho}_{j,k,s,r}^{+}
-
\widehat{a}_{j,k,s,r}^{-}
\widehat{\rho}_{j,k,s,r}^{-}
+
\widehat{\rho}_{j,k,s,r}^{-}\widehat{u}_{j,k,s,r}^{-}
-\widehat{\rho}_{j,k,s,r}^{+}\widehat{u}_{j,k,s,r}^{+}
}\\
&=(\widehat{u}_0)_{j,k,s},
\end{aligned}
\end{equation*}
where
$\widehat{\rho}_{j,k,s,r}^{\pm}
=\rho[\widehat{\U}_{j,k,s,r}^{\pm}]$.
Thus, the sixth component of the path term $\B_{\bPsi,j,k,s,r}$ reduces to
\begin{equation*}
(z_1\widehat{u})_{j,k,s,r}^{+}
-(z_1\widehat{u})_{j,k,s,r}^{-}
-\widehat{u}_{j,k,s,r}^{\ast}
\left(
(z_1)_{j,k,s,r}^{+}
-(z_1)_{j,k,s,r}^{-}
\right)
=0.
\end{equation*}
Since its first five components also vanish, we have
$\B_{\bPsi,j,k,s,r}=\bm 0$.

Substituting these identities into the high-order
sub-cell scheme and using rotational invariance gives
\begin{equation*}
\U_{j,k,s}^{\mathrm H}
=
\T_{j,k,s}^{-1}
\left\lbrace
\widehat{\U}_{j,k,s}
-\lambda_{j,k}
\left[
\sum_{r=1}^{N_G}\eta_r
\widehat{\mF}
\left(
\omega_{j,k,s,r},
\widehat{\U}_{j,k,s,r}^{-},
\widehat{\U}_{j,k,s,r}^{+}
\right)
-
\widehat{\mF}
\left(
\omega_{j,k,s},
\widehat{\U}_{j,k,s},
\widehat{\U}_{j,k,s}
\right)
\right]
\right\rbrace.
\end{equation*}
Using
$\omega_{j,k,s}
=\sum_{r=1}^{N_G}\eta_r\omega_{j,k,s,r}$
and $\sum_{r=1}^{N_G}\eta_r=1$, we obtain
\begin{equation*}
\widehat{\U}_{j,k,s}^{\mathrm{H}}
:=
\T_{j,k,s}\U_{j,k,s}^{\mathrm{H}}
=
\sum_{r=1}^{N_G}\eta_r
\widehat{\U}_{j,k,s,r}^{\mathrm{H}},
\end{equation*}
where
\begin{equation*}
\widehat{\U}_{j,k,s,r}^{\mathrm{H}}
:=
\widehat{\U}_{j,k,s}
-\lambda_{j,k}
\left[
\left(
\widehat{\F}_{j,k,s,r}
-\omega_{j,k,s,r}\widehat{\U}_{j,k,s,r}
\right)
-
\left(
\F(\widehat{\U}_{j,k,s})
-\omega_{j,k,s,r}\widehat{\U}_{j,k,s}
\right)
\right].
\end{equation*}
Here, $\widehat{\F}_{j,k,s,r}$ and $\widehat{\U}_{j,k,s,r}$ are given by
\begin{equation*}
\widehat{\F}_{j,k,s,r} =\begin{cases}
\widehat{\F}_{j,k,s,r}^-, & \omega_{j,k,s,r} \leq \widehat{a}_{j,k,s,r}^-,\vspace{+3pt}\\
\widehat{\F}_{j,k,s,r}^\ast, & \widehat{a}_{j,k,s,r}^- <\omega_{j,k,s,r} <\widehat{a}_{j,k,s,r}^+, \vspace{+3pt}\\
\widehat{\F}_{j,k,s,r}^+, & \omega_{j,k,s,r} \geq \widehat{a}_{j,k,s,r}^+,
\end{cases}\qquad
\widehat{\U}_{j,k,s,r} = \begin{cases}
\widehat{\U}_{j,k,s,r}^-, & \omega_{j,k,s,r} \leq \widehat{a}_{j,k,s,r}^-,\vspace{+3pt}\\
\widehat{\U}_{j,k,s,r}^\ast, & \widehat{a}_{j,k,s,r}^- <\omega_{j,k,s,r} <\widehat{a}_{j,k,s,r}^+, \vspace{+3pt}\\
\widehat{\U}_{j,k,s,r}^+, & \omega_{j,k,s,r} \geq \widehat{a}_{j,k,s,r}^+.
\end{cases}
\end{equation*}
In these expressions,
$\widehat{\F}_{j,k,s,r}^{\pm}
=\F(\widehat{\U}_{j,k,s,r}^{\pm})$, and
\begin{equation}\label{EQ:1D-CU-E-Property}
\begin{aligned}
\widehat{\F}_{j,k,s,r}^{\ast}
&=
\frac{\widehat{a}_{j,k,s,r}^{+}\widehat{\F}_{j,k,s,r}^{-}
-
\widehat{a}_{j,k,s,r}^{-}\widehat{\F}_{j,k,s,r}^{+}
}{
\widehat{a}_{j,k,s,r}^{+}
-\widehat{a}_{j,k,s,r}^{-}
}
+
\frac{
\widehat{a}_{j,k,s,r}^{+}\widehat a_{j,k,s,r}^{-}
}{
\widehat{a}_{j,k,s,r}^{+}
-\widehat{a}_{j,k,s,r}^{-}
}
\left(
\widehat{\U}_{j,k,s,r}^{+}
-\widehat{\U}_{j,k,s,r}^{-}
\right),
\\
\widehat{\U}_{j,k,s,r}^{\ast}
&=
\frac{
\widehat{a}_{j,k,s,r}^{+}\widehat{\U}_{j,k,s,r}^{+}
-
\widehat{a}_{j,k,s,r}^{-}\widehat{\U}_{j,k,s,r}^{-}
+
\widehat{\F}_{j,k,s,r}^{-}
-
\widehat{\F}_{j,k,s,r}^{+}
}{
\widehat{a}_{j,k,s,r}^{+}
-\widehat{a}_{j,k,s,r}^{-}
}.
\end{aligned}
\end{equation}

At equilibrium, the physical fluxes satisfy
\begin{equation}\label{EQ:Flux-E-Property}
\begin{aligned}
\widehat{\F}_{j,k,s,r}^{\pm}
&=
(\widehat{u}_0)_{j,k,s}\widehat{\U}_{j,k,s,r}^{\pm}
+
(p_0)_{j,k,s}
\begin{bmatrix}
0, &0, &1, &0, &(\widehat{u}_0)_{j,k,s}, &0
\end{bmatrix}^{\top}, \\
\F(\widehat{\U}_{j,k,s})
&=
(\widehat{u}_0)_{j,k,s}\widehat{\U}_{j,k,s}
+
(p_0)_{j,k,s}
\begin{bmatrix}
0, &0, &1, &0, &(\widehat{u}_0)_{j,k,s}, &0
\end{bmatrix}^{\top}.
\end{aligned}
\end{equation}
These identities allow us to write
\begin{equation*}
\widehat{\U}_{j,k,s,r}^{\mathrm H}
=
\alpha_{j,k,s,r}^{1}\widehat{\U}_{j,k,s}
+
\alpha_{j,k,s,r}^{2}\widehat{\U}_{j,k,s,r}^{-}
+
\alpha_{j,k,s,r}^{3}\widehat{\U}_{j,k,s,r}^{+},
\end{equation*}
with the coefficients determined by the following
three cases.

\textbf{Case I}:
$\omega_{j,k,s,r}\leq\widehat{a}_{j,k,s,r}^{-}$.
The flux and state are selected from the interior side,
and \eqref{EQ:Flux-E-Property} gives
\begin{equation*}
\begin{aligned}
\alpha_{j,k,s,r}^{1}
&=1+\lambda_{j,k}
(\widehat{u}_0-\omega_{j,k,s,r}),\quad
\alpha_{j,k,s,r}^{2}
&=-\lambda_{j,k}
(\widehat{u}_0-\omega_{j,k,s,r}),\quad
\alpha_{j,k,s,r}^{3}
&=0.
\end{aligned}
\end{equation*}

\textbf{Case II}:
$\widehat{a}_{j,k,s,r}^{-}
<\omega_{j,k,s,r}
<\widehat{a}_{j,k,s,r}^{+}$.
Using \eqref{EQ:1D-CU-E-Property}
and \eqref{EQ:Flux-E-Property}, we obtain
\begin{equation*}
\begin{aligned}
\alpha_{j,k,s,r}^{1}
&=
1+\lambda_{j,k}
(\widehat{u}_0-\omega_{j,k,s,r}), \\
\alpha_{j,k,s,r}^{2}
&=
-\lambda_{j,k}
\frac{
(\widehat{a}_{j,k,s,r}^{+}-\omega_{j,k,s,r})
(\widehat{u}_0-\widehat a_{j,k,s,r}^{-})
}{
\widehat{a}_{j,k,s,r}^{+}
-\widehat{a}_{j,k,s,r}^{-}
}, \\
\alpha_{j,k,s,r}^{3}
&=
-\lambda_{j,k}
\frac{
(\widehat{a}_{j,k,s,r}^{+}-\widehat u_0)
(\widehat{a}_{j,k,s,r}^{-}-\omega_{j,k,s,r})
}{
\widehat{a}_{j,k,s,r}^{+}
-\widehat{a}_{j,k,s,r}^{-}
}.
\end{aligned}
\end{equation*}

\textbf{Case III}:
$\omega_{j,k,s,r}\geq\widehat{a}_{j,k,s,r}^{+}$.
The flux and state are selected from the exterior side,
yielding
\begin{equation*}
\begin{aligned}
\alpha_{j,k,s,r}^{1} &=
1+\lambda_{j,k}
(\widehat{u}_0-\omega_{j,k,s,r}), \quad
\alpha_{j,k,s,r}^{2} &=0, \quad
\alpha_{j,k,s,r}^{3} &=
-\lambda_{j,k}
(\widehat{u}_0-\omega_{j,k,s,r}).
\end{aligned}
\end{equation*}
In all three cases,
\begin{equation*}
\alpha_{j,k,s,r}^{1}
+\alpha_{j,k,s,r}^{2}
+\alpha_{j,k,s,r}^{3}
=1.
\end{equation*}
Consequently,
\begin{equation}\label{EQ:Subcell-H-E-Combination}
\widehat{\U}_{j,k,s}^{\mathrm H}
=
\sum_{r=1}^{N_G}\eta_r
\left(
\alpha_{j,k,s,r}^{1}\widehat{\U}_{j,k,s}
+
\alpha_{j,k,s,r}^{2}\widehat{\U}_{j,k,s,r}^{-}
+
\alpha_{j,k,s,r}^{3}\widehat{\U}_{j,k,s,r}^{+}
\right)
\end{equation}
is a linear combination of states $\widehat{\U}_{j,k,s}$ and $\widehat{\U}_{j,k,s,r}^\pm$ whose coefficients sum to one, as
\begin{equation*}
\sum_{r=1}^{N_G}\eta_r
\left(
\alpha_{j,k,s,r}^{1}
+\alpha_{j,k,s,r}^{2}
+\alpha_{j,k,s,r}^{3}
\right)
=
\sum_{r=1}^{N_G}\eta_r
=1.
\end{equation*}
The coefficients in this representation need not to
be nonnegative.

For the first-order sub-cell scheme, the
states $\U_{j,k,s,r}^{-}$ and $\U_{j,k,s,r}^{+}$
are replaced by the cell averages
$\overline{\U}_{j,k}$ and
$\overline{\U}_{\widehat{j},\widehat{k}}$,
respectively. Repeating the preceding calculation shows that $\widehat{\U}_{j,k,s}^{\mathrm{L}}
:=\T_{j,k,s}\U_{j,k,s}^{\mathrm{L}}$
also admits a linear-combination representation
in terms of states $\widehat{\U}_{j,k,s}$ and $\widehat{\U}_{\widehat{j},\widehat{k},s}$, with coefficients summing to one.

We next show that the BP correction preserves
the E-property.
Since rotation is linear, \eqref{EQ:theta-s} gives
\begin{equation*}
\widehat{\U}_{j,k,s}^{\mathrm H,\mathrm{mod}}
=
\theta_s\widehat{\U}_{j,k,s}^{\mathrm H}
+
(1-\theta_s)\widehat{\U}_{j,k,s}^{\mathrm L}.
\end{equation*}
Substituting \eqref{EQ:Subcell-H-E-Combination}
and its first-order counterpart, we have that
$\widehat{\U}_{j,k,s}^{\mathrm H,\mathrm{mod}}$
is a linear combination of $\widehat{\U}_{j,k,s}$,  $\widehat{\U}_{\widehat{j},\widehat{k},s}$, and $\widehat{\U}_{j,k,s,r}^\pm$, all of which belong to $\widehat{\mathcal E}_{j,k,s}$. Besides, the coefficients of this combination sum to one. 
Under conditions \eqref{EQ:PP-hat-C} and \eqref{EQ:CFL-Cond}, Theorem \ref{Th:CFL-Cond-l} guarantees that $\U_{j,k,s}^{\mathrm L}\in\mG$.
The BP correction therefore ensures
$\U_{j,k,s}^{\mathrm H,\mathrm{mod}}\in\mG$.
Since $\mG$ is invariant under rotation,
$\widehat{\U}_{j,k,s}^{\mathrm H,\mathrm{mod}}
\in\mG$, and hence
\begin{equation*}
\rho\left[
\widehat{\U}_{j,k,s}^{\mathrm H,\mathrm{mod}}
\right]>0,
\qquad
\gamma\left[
\widehat{\U}_{j,k,s}^{\mathrm H,\mathrm{mod}}
\right]>1.
\end{equation*}
Applying Lemma \ref{Lem:Convex-E-Property}
in the rotated coordinate system yields
$\widehat{\U}_{j,k,s}^{\mathrm H,\mathrm{mod}}
\in\widehat{\mathcal E}_{j,k,s}$.
The inverse rotation therefore gives
\begin{equation*}
\U_{j,k,s}^{\mathrm H,\mathrm{mod}}
\in\mG\cap\mathcal E.
\end{equation*}

Finally, restoring the SSP-RK3 stage indices $\ell$,
condition \eqref{EQ:PP-hat-C} ensures that the AMM-PCCU scheme \eqref{EQ:RK-Convex-Split} expresses
$\overline{\U}_{j,k}^{(\ell)}$
as a convex combination of
$\overline{\U}_{j,k}^{n}$ and
$\U_{j,k,s}^{(\ell-1),\mathrm H,\mathrm{mod}}$,
$s=1,2,3,4$.
All these states belong to $\mG\cap\mathcal{E}$.
The convexity of $\mG$ gives
$\overline{\U}_{j,k}^{(\ell)}\in\mG$, which implies
\begin{equation*}
\rho\left[\overline{\U}_{j,k}^{(\ell)}\right]>0,
\qquad
\gamma\left[\overline{\U}_{j,k}^{(\ell)}\right]>1.
\end{equation*}
Lemma \ref{Lem:Convex-E-Property} then yields
$\overline{\U}_{j,k}^{(\ell)}\in\mathcal E$.
Thus, $\overline{\U}_{j,k}^{(\ell)}
\in\mG\cap\mathcal{E}$, completing the induction.

This completes the proof of Theorem \ref{Th:BP-AMM-PCCU-E-Property}.
\end{proof}

\begin{remark}
If the high-order AMM-PCCU scheme belong to $\mG$, then it automatically satisfies the E-property.
\end{remark}

We conclude this section by summarizing the main features
of the proposed BP convex limiting procedure and discussing
several practical aspects of its implementation.
\begin{itemize}
\item At each SSP-RK3 stage, BP property is enforced by blending each high-order sub-cell scheme with its first-order BP counterpart through convex limiting.
The resulting time-step restrictions are mild for two reasons. First, the BP conditions depend only on the first-order sub-cell schemes, without requiring their high-order counterparts to be bound-preserving. Second, the prescribed family of paths allows these conditions to be established using only mild modifications of the sound speeds; see $\widetilde{c}_{j,k}^{(\ell-1)}$ in \eqref{EQ:Mod-Sound}. Without a compatible choice of paths, the estimates of sound speeds required to ensure the BP property may become excessively large \cite{Fu2025Bound}, resulting in a restrictive CFL condition.

\item The BP constraints \eqref{EQ:PP-hat-C} and
\eqref{EQ:CFL-Cond} depend on the intermediate solutions generated during the three-stage SSP-RK3 procedure. The admissible time-step size $\dt^n$ therefore cannot be determined directly in advance.
We first compute a trial time-step size using the conventional CFL condition \eqref{EQ:Conventional-dt} and check the BP conditions at each SSP-RK3 stage. If either condition is violated for any cell or stage, we restart the entire time step from $t^n$ with the time-step size reduced by a factor of two.
During each restart, the mesh velocity $\w_{\jph,\kph}$ is kept fixed, while the reference mesh points $\z_{\jph,\kph}^{n+1,\mathrm{ref}}$
and the intermediate mesh points in SSP-RK3 are recomputed using the reduced time step.
Since \eqref{EQ:PP-hat-C} and \eqref{EQ:CFL-Cond} provide mild restrictions on the time-step size,
the above adaptive time-marching strategy terminates after a finite number of restarts.

\item In the high-order sub-cell schemes, the sound speeds are still evaluated using the original expression \eqref{EQ:Sound-Speed}. The polynomial scaling BP limiter \cite{ZHANG20103091} is applied to the reconstructed polynomial only to ensure that the reconstructed states at the quadrature points on the cell interface belong to $\mG$, so that the high-order sound speeds are well-defined. This scaling procedure also preserves the E-property. However, admissibility of the reconstructed states on the cell interface does not guarantee the BP property of the resulting high-order sub-cell schemes when the time-step size is chosen based solely on the BP conditions of the first-order sub-cell schemes. The BP convex limiting procedure therefore remains essential at every SSP-RK3 stage.

\item The proposed BP framework can also accommodate other
numerical fluxes, such as the Lax--Friedrichs, HLL,
and HLLC fluxes, provided that the corresponding
first-order sub-cell schemes satisfy the required
BP conditions. 
In particular, the classical global Lax--Friedrichs flux does not require evaluations of sound speeds at the reconstructed states if its dissipation parameter is solely determined by cell averages.
In this case, the polynomial scaling BP limiter can be omitted, as the BP property will be guaranteed by the convex limiting procedure proposed in this paepr.
\end{itemize}
 
\section{Numerical examples}\label{Sec:Num}
In this section, we assess the accuracy, robustness, and efficiency of the proposed BP AMM-PCCU scheme through a series of numerical experiments. The results on moving meshes and uniform meshes are labeled ``MM" and ``UM", respectively. We first specify the computational settings and comparison criteria used throughout these experiments.
\begin{enumerate}[(1)]
\item A positive parameter $\varepsilon_z$ is introduced, such that the initial volume fraction is set to $1-\varepsilon_z$ in regions occupied by the first medium and to $\varepsilon_z$ elsewhere. Values of $\varepsilon_z$ between $10^{-6}$ and $10^{-2}$ are commonly used in the literature to improve the robustness of high-order schemes without BP modifications. 
The proposed BP method allows us to use much smaller values of $\varepsilon_z$ while maintaining the admissibility of the numerical solutions. Unless otherwise specified, we set $\varepsilon_z=10^{-12}$
and use the BP threshold $\varepsilon_{\mathrm{BP}}=10^{-13}$.

\item The efficiency of the BP AMM-PCCU scheme relative to the BP UM-PCCU scheme can be assessed in two ways. First, with the same number of cells, adaptive mesh redistribution concentrates mesh points near steep gradients and discontinuities, allowing the BP AMM-PCCU scheme to resolve these structures more sharply. Second, the BP AMM-PCCU scheme can achieve comparable solution resolution with fewer cells and less CPU time. The second criterion provides a more stringent assessment of computational efficiency. However, comparable resolution is difficult to quantify. We therefore adopt an alternative criterion in this paper. We compare the two schemes at comparable computational costs, generally with a lower cost for the BP AMM-PCCU scheme, and demonstrate that it achieves higher resolution with fewer cells than the BP UM-PCCU scheme. 

\item All computations are performed on a Lenovo desktop computer equipped with an Intel Core i9-13900KF processor (24 cores and 32 threads), using OpenMP parallelization.
\end{enumerate} 

\begin{example}\label{Ex:GCL}
Verification of the discrete geometric conservation law
\end{example}
In this test, we verify that the proposed AMM-PCCU scheme preserves the discrete geometric conservation law even when the BP correction is applied. The spatially uniform initial data are
\begin{equation*}
\rho_1 = \rho_2 = 1, \quad
u=v=p=10^{-2}, \quad
z_1 = 1-\varepsilon_z, \quad
\gamma_1 = 4.4, \quad
\pi_{\infty,1} = 10, \quad
\gamma_2= 1.4, \quad
\pi_{\infty,2}=0.
\end{equation*}
Periodic boundary conditions are imposed on all boundaries of the physical domain $\Omega=(0,1)^2$, which is initially partitioned into $N\times N$ uniform computational cells. The final time is $t=0.1$. 

\begin{figure}[ht!]
\centering
\includegraphics[width=0.3\textwidth]{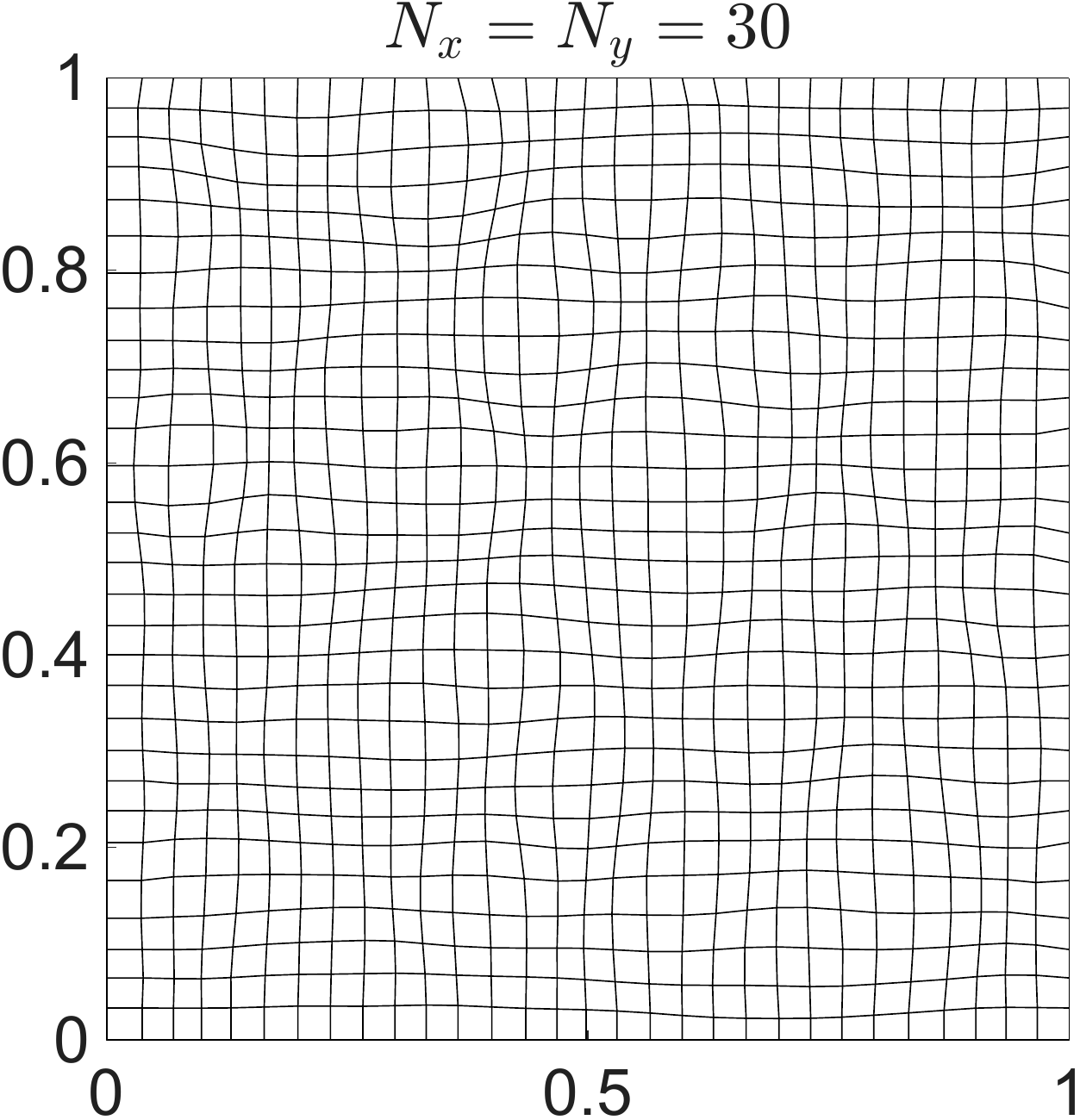}
\qquad\qquad
\includegraphics[width=0.3\textwidth]{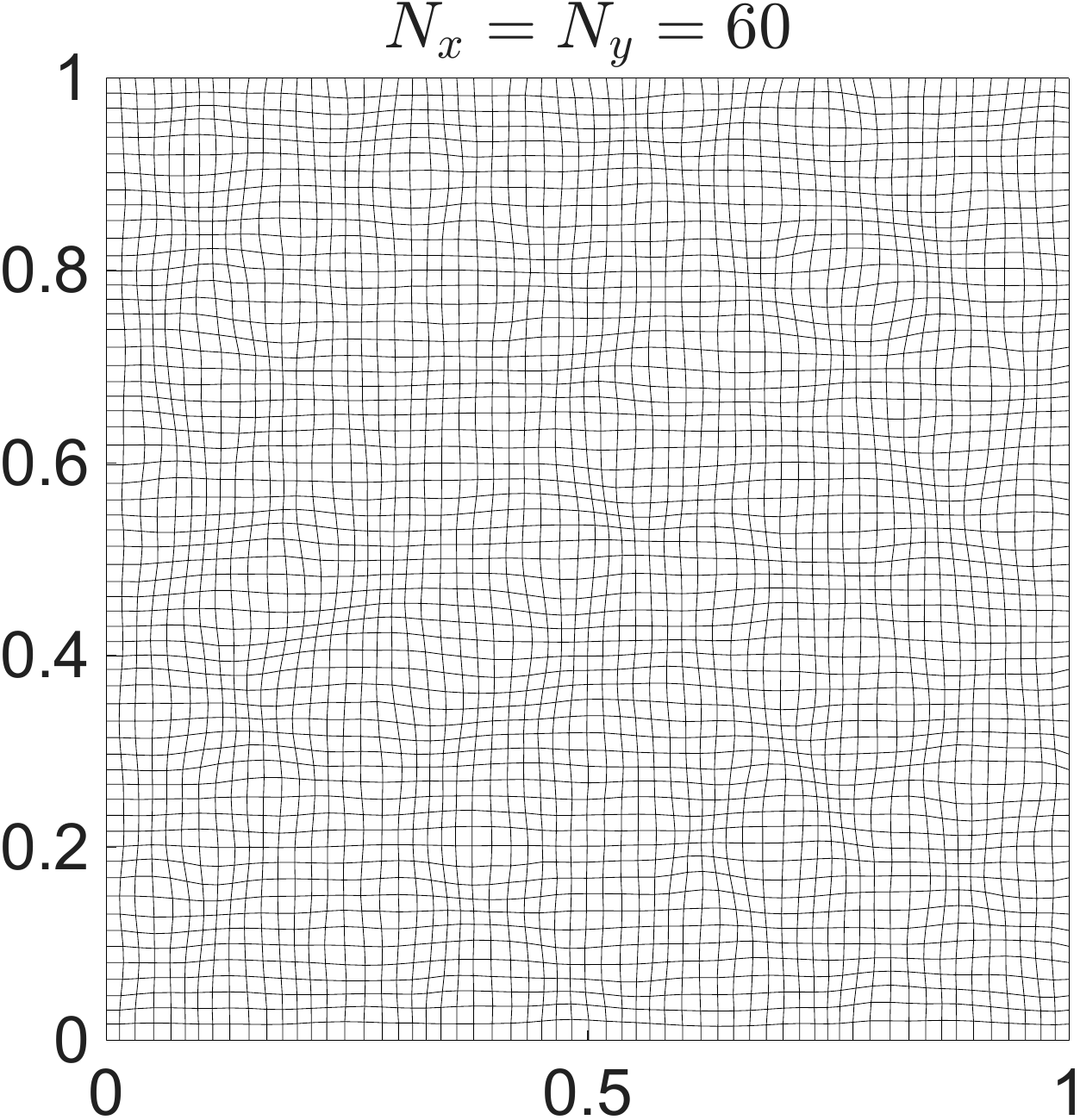}
\caption{Example \ref{Ex:GCL}. Computational meshes at $t=0.1$ with $30\times30$ cells (left) and $60\times60$ cells (right). \label{Fig:GCL-Mesh}}
\end{figure}

Since the exact solution is spatially uniform, the
gradient-based monitor function \eqref{EQ:Monitor_Func} is always a constant and thus does not lead to moving meshes. We therefore initialize $\varsigma_{j,k}^0$ with a random value between $0$ and $1$. The monitor function $\sigma_{j,k}$ is then defined as
\begin{equation*}
\sigma_{j,k} = \left(\frac{\varsigma_{j,k}^m}{\frac{1}{N_xN_y}\sum_{j=1}^{N_x}\sum_{k=1}^{N_y}\varsigma_{j,k}^m}\right)^4.
\end{equation*} 
Figure \ref{Fig:GCL-Mesh} shows the resulting computational meshes at $t=0.1$ for $N=30$ (left) and $N=60$ (right).

\begin{figure}[ht!]
\centering
\includegraphics[width=0.6\textwidth]{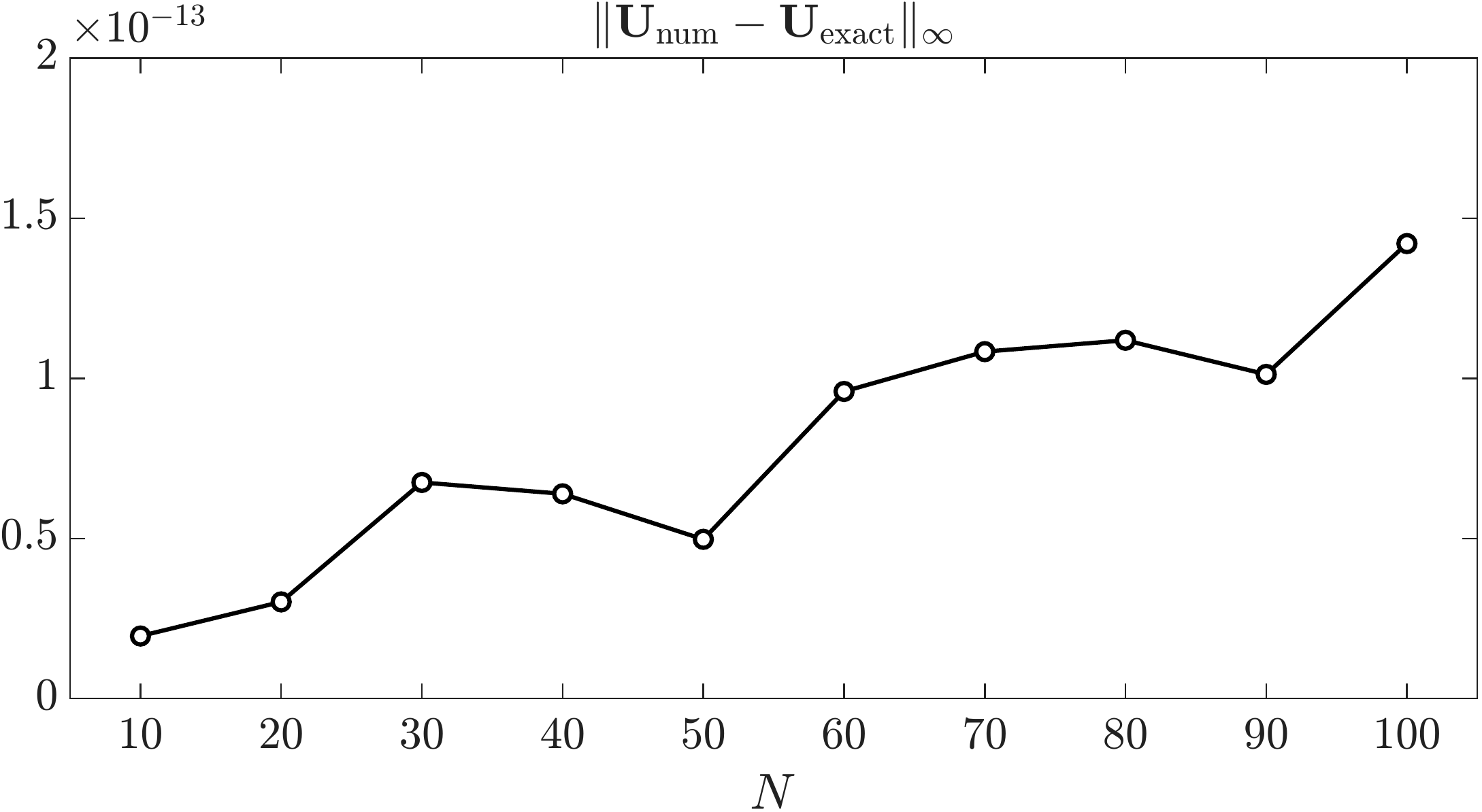}
\caption{Example \ref{Ex:GCL}. $L^\infty$ errors
$\dVert{\U_{\mathrm{num}}-\U_{\mathrm{exact}}}_\infty$ at $t=0.1$ for different mesh resolutions.
\label{Fig:GCL}}
\end{figure}

To verify that the convex limiting procedure preserves the D-GCL, we assign random values between $0$ and $1$ to the limiter $\theta_s^{(\ell-1)}$ in \eqref{EQ:theta-s}. Figure \ref{Fig:GCL} reports the $L^\infty$ errors $\dVert{\U_\text{num}-\U_\text{exact}}_\infty$ for a series of mesh resolutions. The errors remain at the level of round-off error,
confirming that the AMM-PCCU scheme preserves the initially uniform solution under mesh motion even when the correction is applied. These results verify that the convex limiting procedure preserves the D-GCL.

\begin{example}\label{Ex:Accuracy-E-Property}
Accuracy and E-property tests
\end{example}
In this numerical example, we first assess the accuracy of the BP AMM-PCCU scheme numerically. The initial conditions are prescribed as follows:
\begin{equation*}
\rho_1 = 1, \quad
\rho_2 = 1.5+0.4\cos(\pi(x+y)), \quad
u = v = p = 1, \quad
z_1 = 0.5+0.499999\sin(\pi(x+y)),
\end{equation*}
with $\gamma_1 = 1.4$, $\pi_{\infty,1}=0$, and $\gamma_2 = 1.6$, $\pi_{\infty,2}=7.5$.
Periodic boundary conditions are imposed on all boundaries
of the physical domain $\Omega=(-1,1)^2$, which is initially
decomposed into $N\times N$ computational cells.
The final time is $t=1$.

To examine the influence of mesh adaptation on the accuracy of the scheme, we take $N_q=2$ and $(\Phi_1,\Phi_2) = (\rho,z_1)$ in \eqref{EQ:Monitor_Func}, with two sets of coefficients $(\alpha_1,\alpha_2)=(10,10)$
and $(\alpha_1,\alpha_2)=(1000,1000)$.

The BP convex limiting procedure is applied throughout the computation. We report the $L^1$ errors in $\rho$ and $z_1$, together with the corresponding convergence rates in Table \ref{Tab:Accuracy}, where the convergence rate is calculated by
\begin{equation*}
\mathcal{R}^{2N} = \dfrac{\log_{10} \left( \varepsilon^{N}/\varepsilon^{2N} \right)}{\log_{10} \sqrt{\dvert{C_{j,k}}_{\max}^{N}/\dvert{C_{j,k}}_{\max}^{2N}}}.
\end{equation*}
Here, $\varepsilon^N$ denotes the corresponding $L^1$ error on the mesh with $N\times N$ cells, and
$\dvert{C_{j,k}}_{\max}^{N}$ is the maximum cell area of that mesh. The results demonstrate that the BP AMM-PCCU scheme retains the expected third-order accuracy for both choices of monitor coefficients, even with the convex limiting procedure applied
throughout the computation.

We next examine the E-property of the proposed scheme using the same test problem. Since the velocity components and pressure are initially uniform, the E-property requires that these quantities remain constant throughout the computation. Table \ref{Tab:E-property} presents the
$L^\infty$ errors in $u$, $v$, and $p$, with each error rounded
to three effective digits. The errors remain close to the level of round-off error, confirming that the proposed BP AMM-PCCU scheme preserves the E-property.

\begin{table}[htb!]
\caption{\sf Example \ref{Ex:Accuracy-E-Property}. $L^1$ errors and convergence rates of the BP AMM-PCCU scheme at $t=1$.}
\label{Tab:Accuracy}
\begin{center}
\begin{tabular}{||c|c|cc|cc||}
\hline
\multicolumn{6}{||c||}{$(\Phi_1,\Phi_2) = (\rho,z_1)$, $(\alpha_1,\alpha_2) = (10,10)$}\\ \hline
$N\times N$ &$\dvert{C_{j,k}}_{\max}$
&$\dVert{\rho_\mathrm{num}-\rho_\mathrm{exact}}_1$  &Rate $\mathcal{R}$
&$\dVert{(z_1)_\mathrm{num}-(z_1)_\mathrm{exact}}_1$  &Rate $\mathcal{R}$ \\ \hline     
$20\times 20$ &1.16E-02 
&2.03E-01 &-- 
&1.09E-01 &--  \\

$40\times 40$ &3.87E-03 
&4.78E-02 &2.63 
&1.34E-02 &3.82  \\
      
$80\times 80$ &1.28E-03 
&7.89E-03 &3.26 
&2.03E-03 &3.41  \\

$160\times 160$ &3.81E-04 
&1.29E-03 &2.98 
&2.85E-04 &3.24  \\\hline
\multicolumn{6}{||c||}{$(\Phi_1,\Phi_2) = (\rho,z_1)$, $(\alpha_1,\alpha_2) = (1000,1000)$}\\ \hline
$N\times N$ &$\dvert{C_{j,k}}_{\max}$
&$\dVert{\rho_\mathrm{num}-\rho_\mathrm{exact}}_1$  &Rate $\mathcal{R}$
&$\dVert{(z_1)_\mathrm{num}-(z_1)_\mathrm{exact}}_1$  &Rate $\mathcal{R}$ \\ \hline     
$20\times 20$ &1.18E-02 
&2.02E-01 &-- 
&1.07E-01 &--  \\

$40\times 40$ &4.20E-03 
&4.84E-02 &2.77 
&1.33E-02 &4.04  \\
      
$80\times 80$ &1.53E-03 
&8.62E-03 &3.42 
&2.11E-03 &3.65  \\

$160\times 160$ &5.54E-04 
&1.64E-03 &3.27 
&3.12E-04 &3.76  \\ \hline
\end{tabular}
\end{center}
\end{table}

\begin{table}[htb!]
\caption{\sf Example \ref{Ex:Accuracy-E-Property}. $L^\infty$ errors in $u$, $v$, and $p$ at $t=1$,
reported to three effective digits.}
\label{Tab:E-property}
\begin{center}
\begin{tabular}{||c|c|c|c|c|c|c|c||}
\hline
\multicolumn{4}{||c|}{$(\Phi_1,\Phi_2) = (\rho,z_1)$, $(\alpha_1,\alpha_2) = (10,10)$}
&\multicolumn{4}{c||}{$(\Phi_1,\Phi_2) = (\rho,z_1)$, $(\alpha_1,\alpha_2) = (1000,1000)$}
\\ \hline
$N\times N$ 
&$\dVert{u-1}_\infty$
&$\dVert{v-1}_\infty$
&$\dVert{p-1}_\infty$
&$N\times N$ 
&$\dVert{u-1}_\infty$
&$\dVert{v-1}_\infty$
&$\dVert{p-1}_\infty$ \\ \hline
      
$20\times 20$ 
&2.66E-15
&2.44E-15
&1.20E-14
&$20\times 20$ 
&2.22E-15
&2.44E-15
&1.08E-14 \\

$40\times 40$ 
&7.11E-15
&5.55E-15
&1.53E-14
&$40\times 40$ 
&5.77E-15
&4.66E-15
&1.51E-14 \\
      
$80\times 80$ 
&9.66E-15
&1.13E-14 
&2.16E-14
&$80\times 80$ 
&9.33E-15
&8.66E-15
&1.80E-14  \\

$160\times 160$ 
&1.52E-14 
&1.33E-14
&2.80E-14
&$160\times 160$ 
&1.13E-14 
&1.24E-14
&2.66E-14  \\ \hline
\end{tabular}
\end{center}
\end{table}

\begin{figure}[ht!]
\centering
\includegraphics[width=0.3\textwidth]{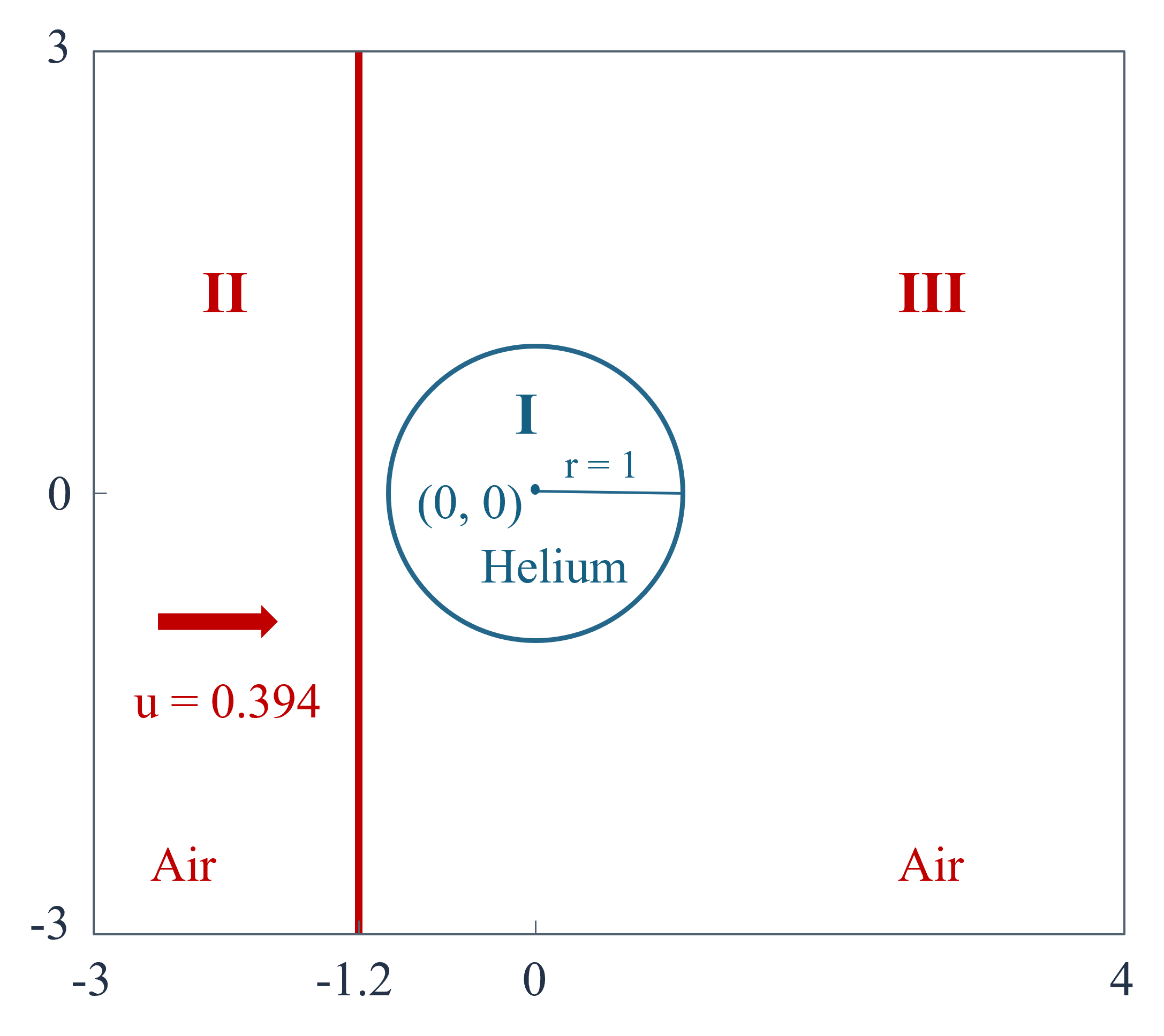}
\caption{Example \ref{Ex:ASHB}. Schematic of the initial configuration. \label{Fig:ASHB-Domain}}
\end{figure}

\begin{example}\label{Ex:ASHB}
Interaction of a shock in air with a helium bubble
\end{example}
In this example, we consider the interaction of a shock in air with a helium bubble, following \cite{Luo2021AII,Qiu2008Simulations}. The computational domain is
$\Omega=(-3,4)\times(-3,3)$ and is initially divided into three regions, as illustrated in Figure \ref{Fig:ASHB-Domain}. Region I contains a helium bubble, while regions II and III are filled with air. The initial conditions are prescribed as follows:
\begin{equation*}
(\rho_1, \rho_2, u, v, p, z_1) = 
\left\{
\begin{array}{
 @{\bigl(}
l@{,\quad}
r@{,\quad}
l@{,\quad}
l@{,\quad}
l@{,\quad}
r
@{\bigr),\qquad}
l@{}
}
1 & 0.138 & 0 & 0 & 1 & \varepsilon_z
& x^2+y^2<1 \,(\text{region I}), \vspace{+3pt}\\
1.3764 & 0.138 & 0.394 & 0 & 1.5698 & 1-\varepsilon_z  & x<-1.2 \,(\text{region II}), \vspace{+3pt}\\
1 & 0.138 & 0 & 0 & 1 & 1-\varepsilon_z
& \text{otherwise} \,(\text{region III}),
\end{array}
\right.
\end{equation*}
together with $\gamma_1=1.4$, $\gamma_2 = \nicefrac{5}{3}$, and $\pi_{\infty,1} = \pi_{\infty,2} = 0$.
Reflective boundary conditions are imposed on the top and bottom boundaries, while free boundary conditions are prescribed on the left and right boundaries.

\begin{figure}[ht!]
\centering
\includegraphics[width=0.32\textwidth]{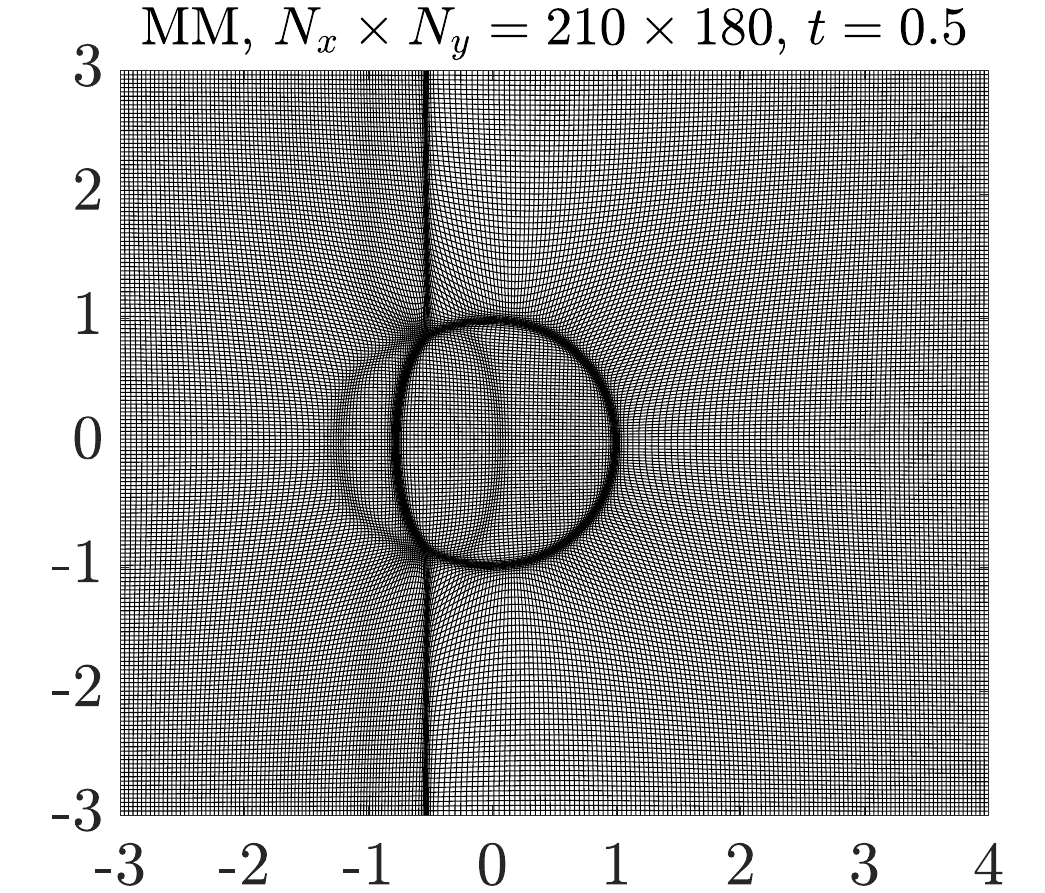}
\includegraphics[width=0.32\textwidth]{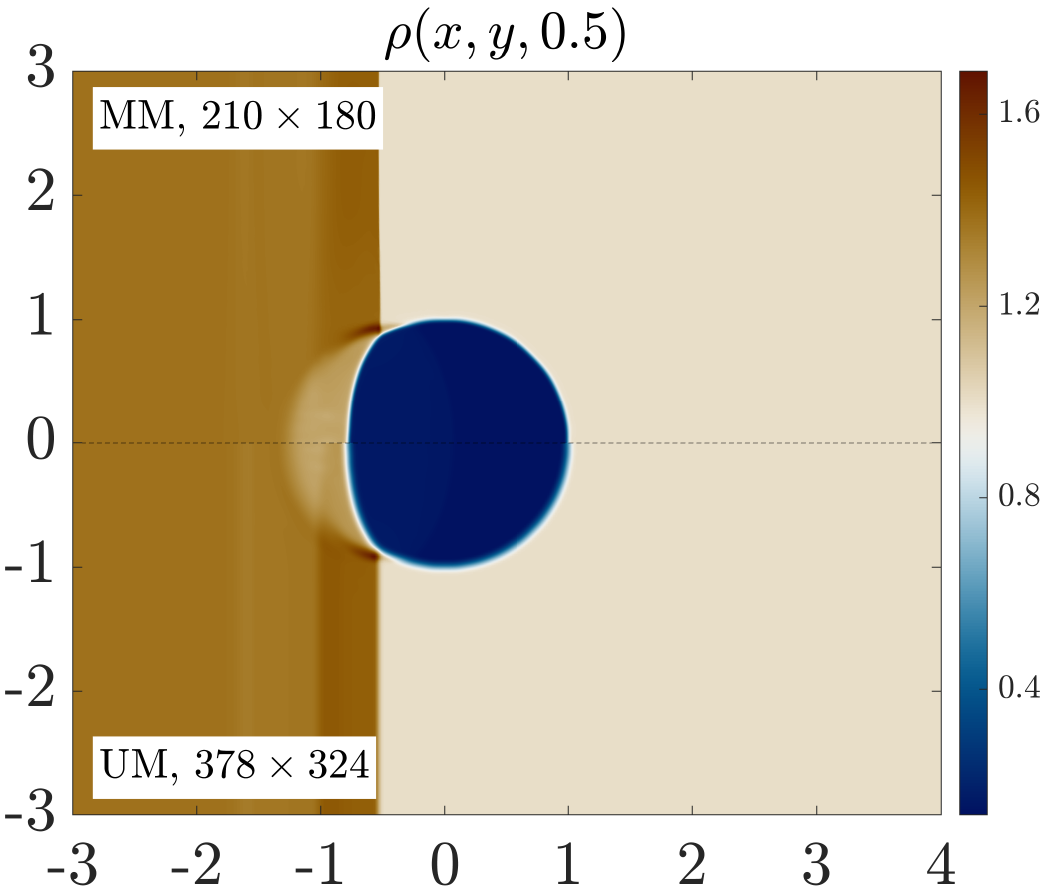}
\includegraphics[width=0.32\textwidth]{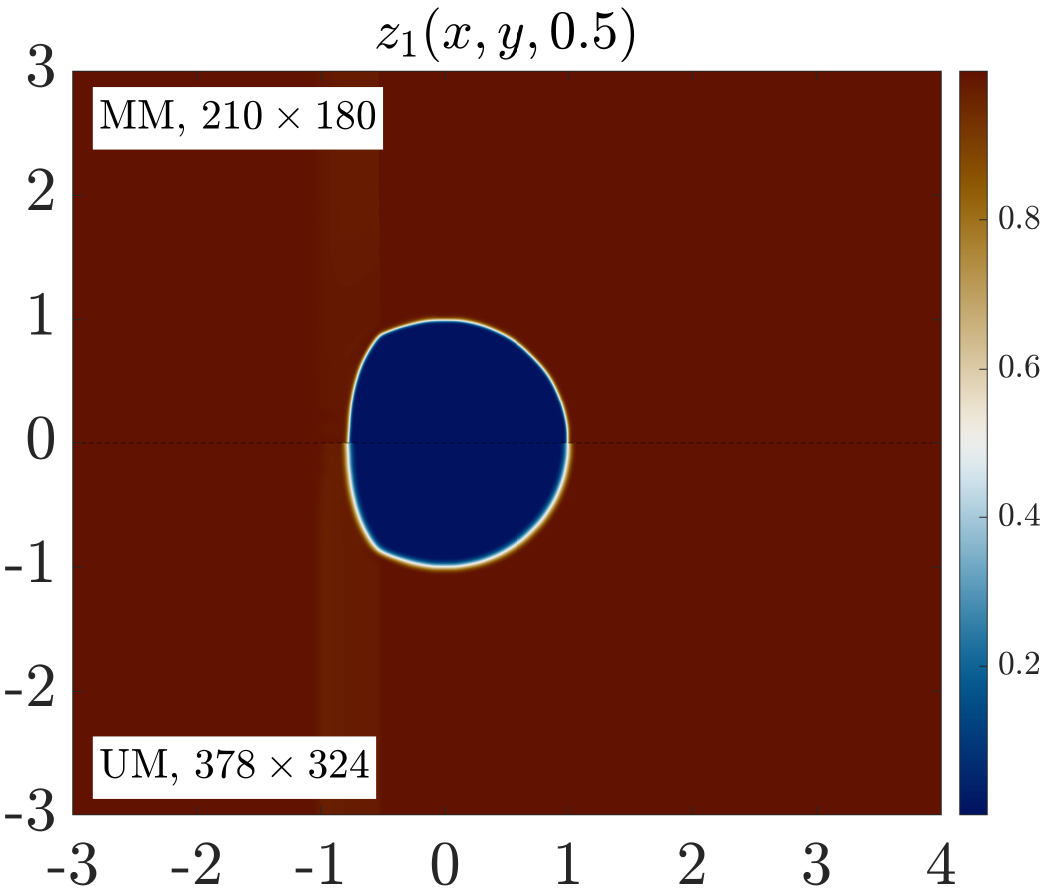} \\

\includegraphics[width=0.32\textwidth]{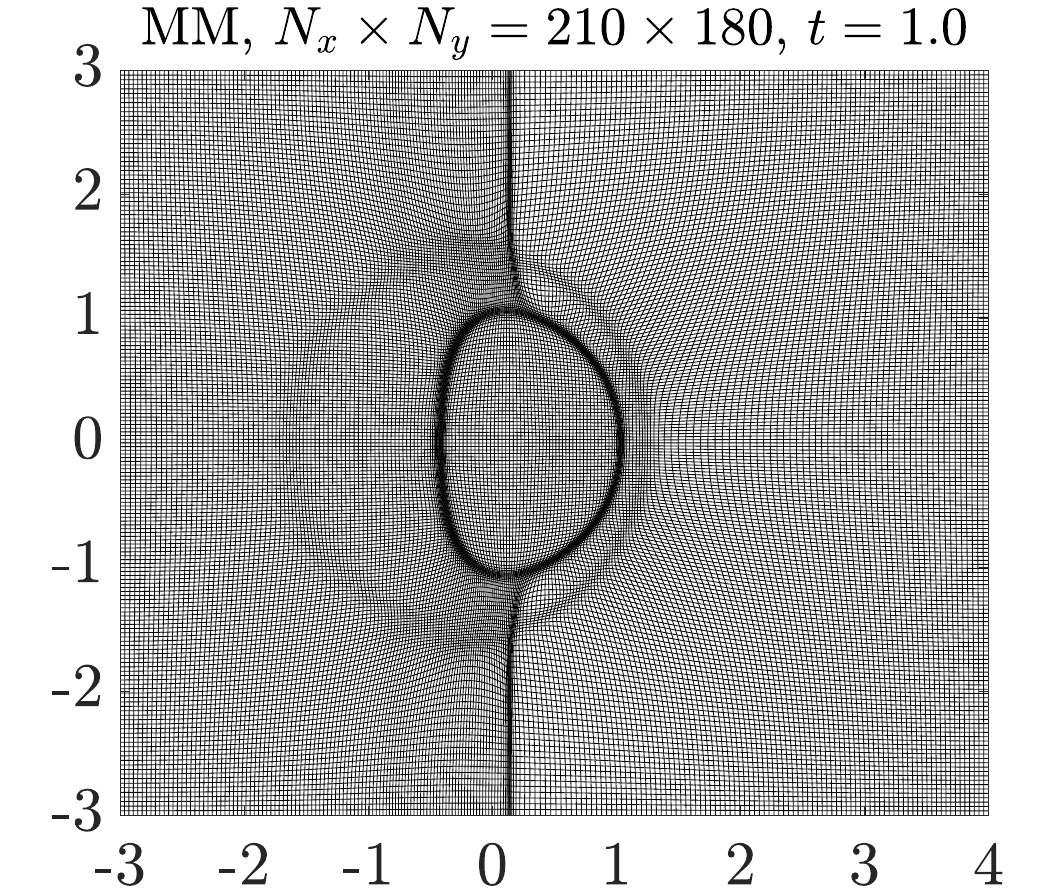}
\includegraphics[width=0.32\textwidth]{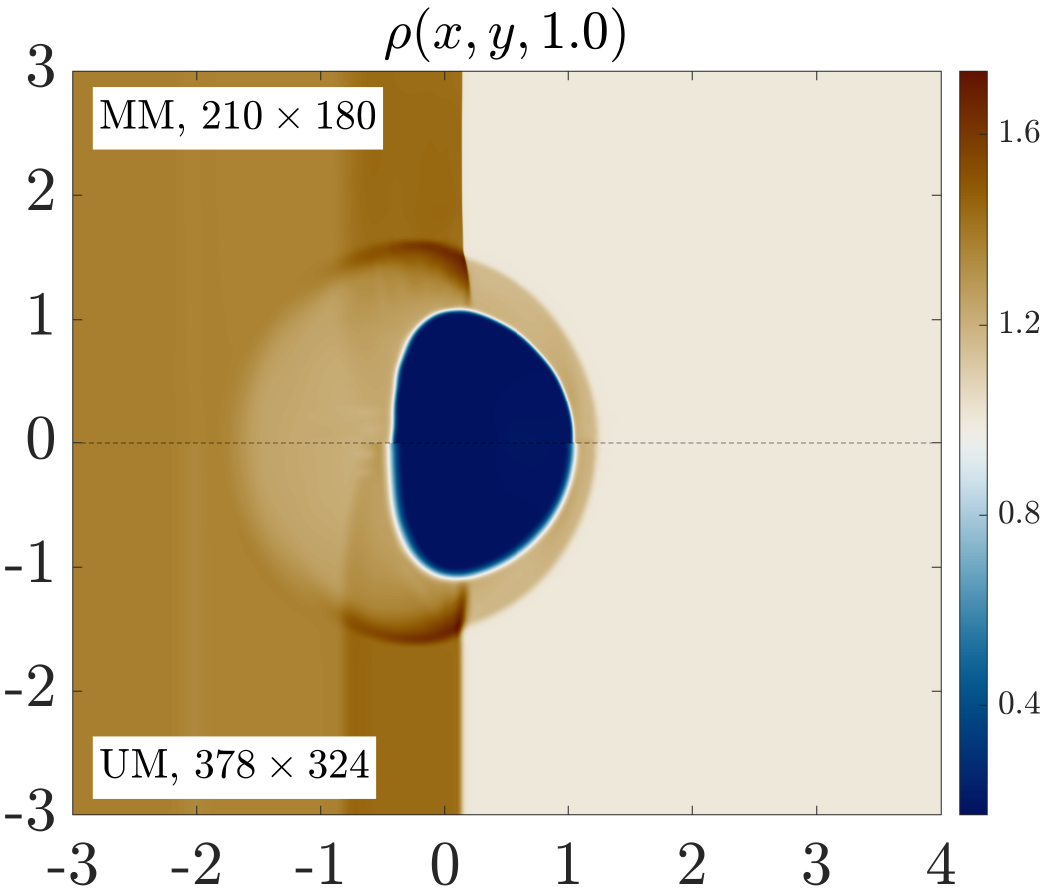}
\includegraphics[width=0.32\textwidth]{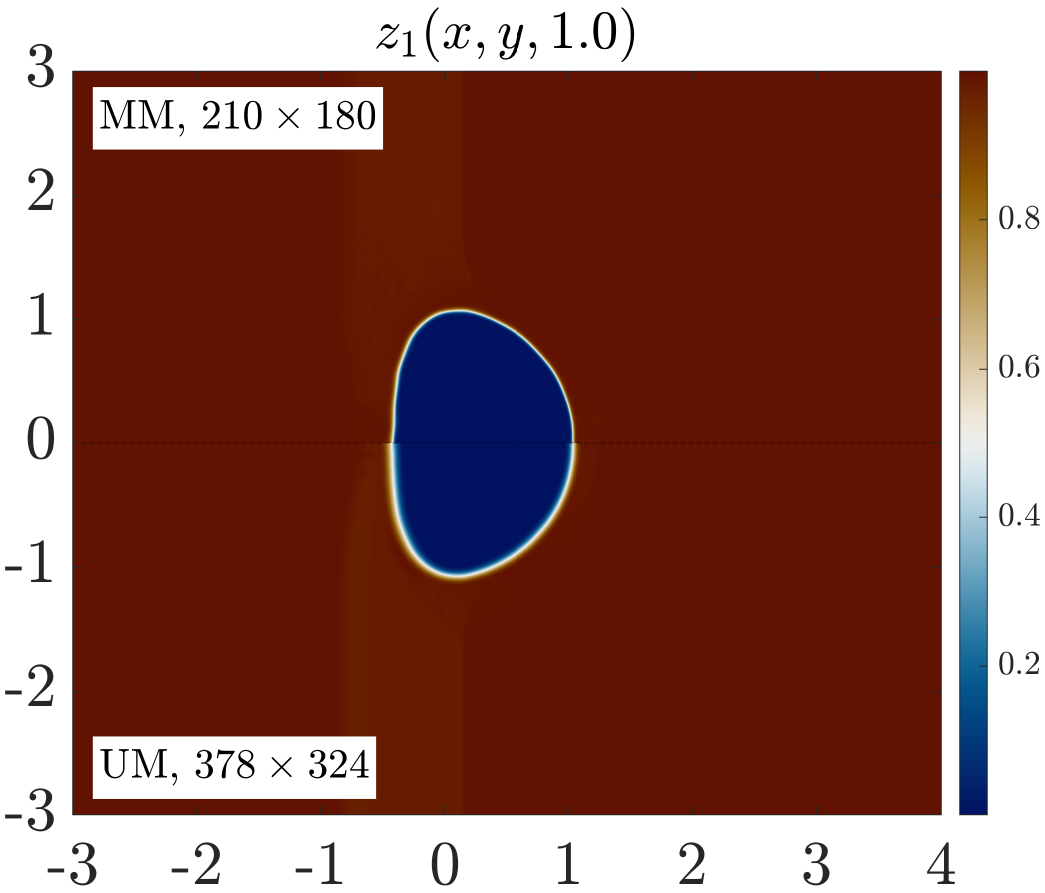} \\

\includegraphics[width=0.32\textwidth]{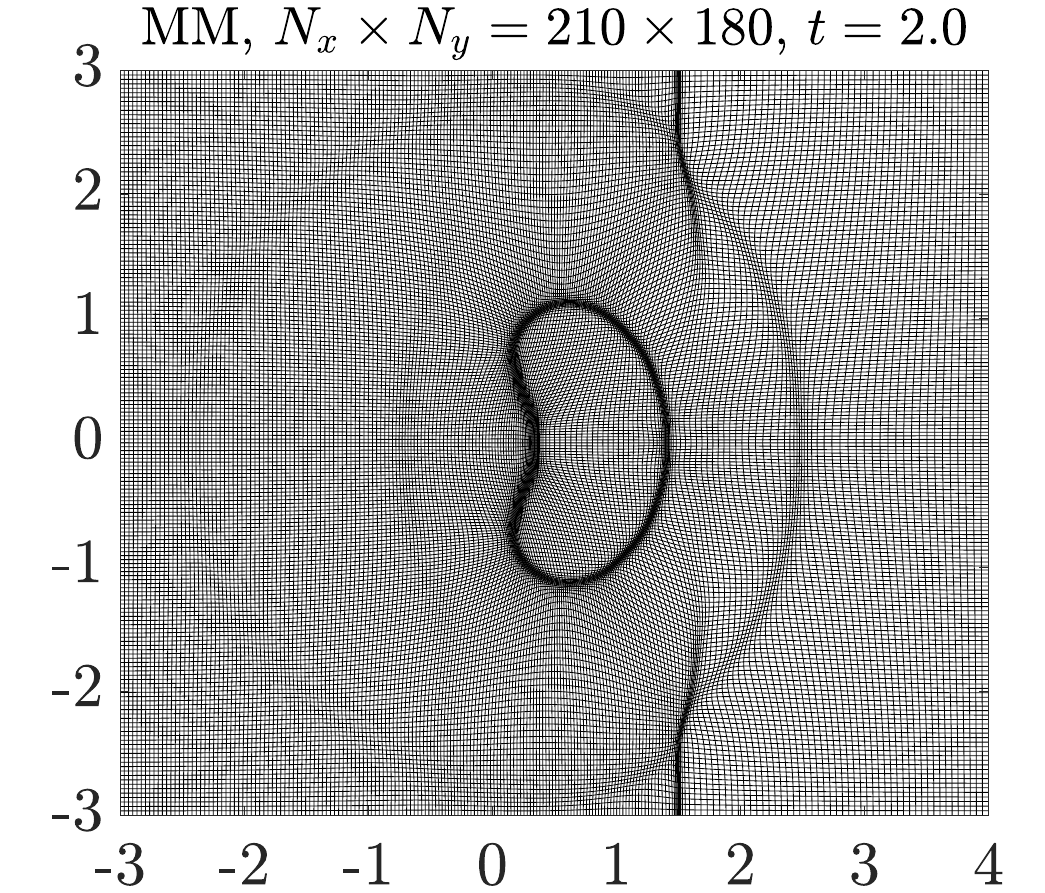}
\includegraphics[width=0.32\textwidth]{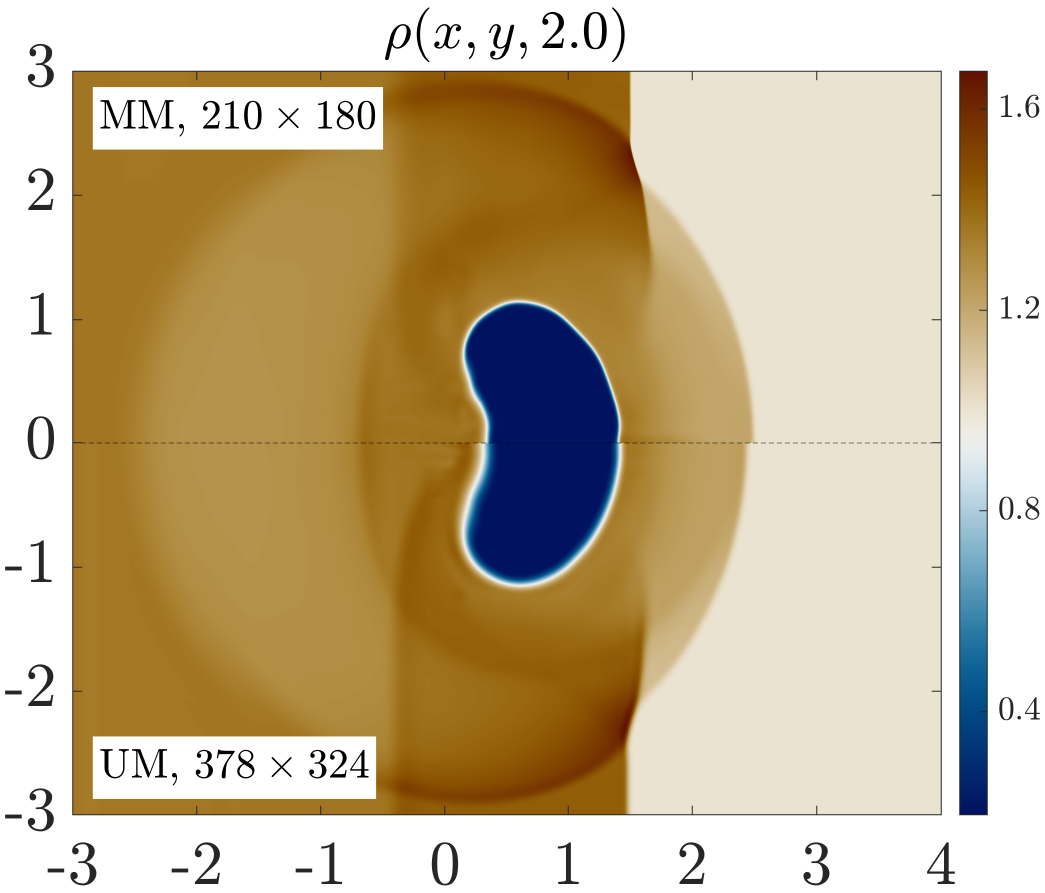}
\includegraphics[width=0.32\textwidth]{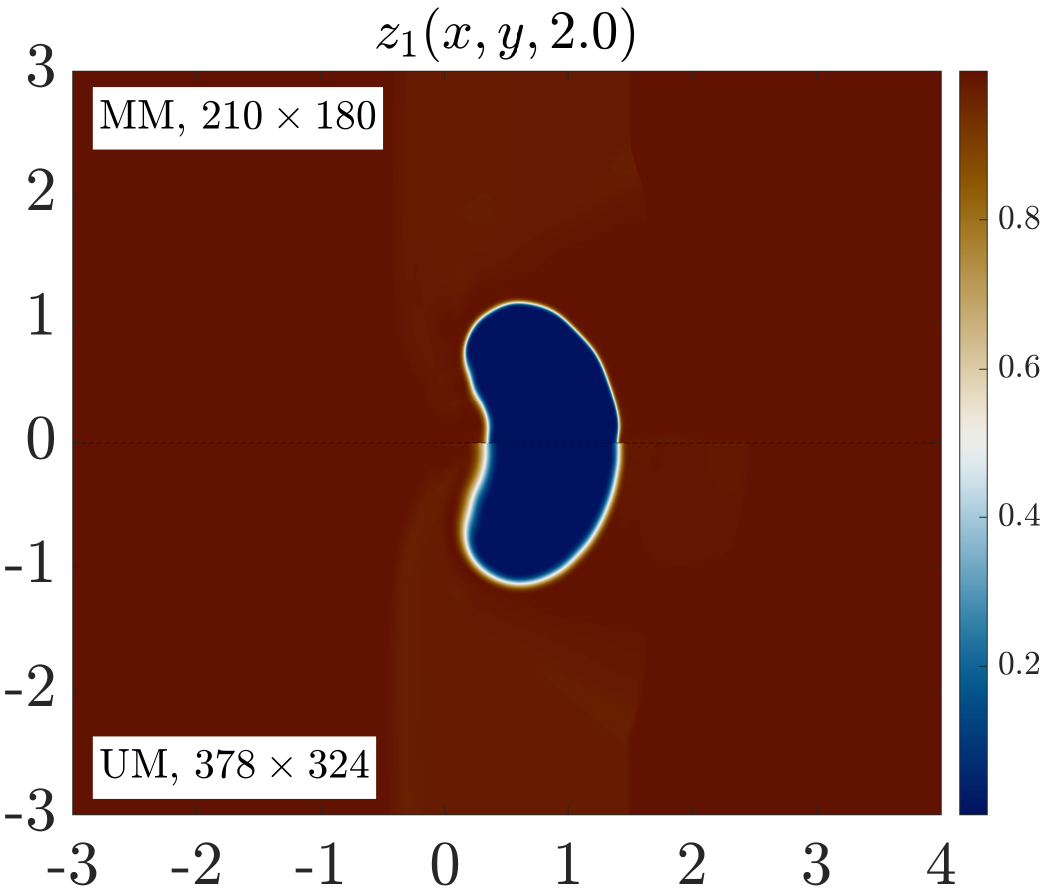} \\

\includegraphics[width=0.32\textwidth]{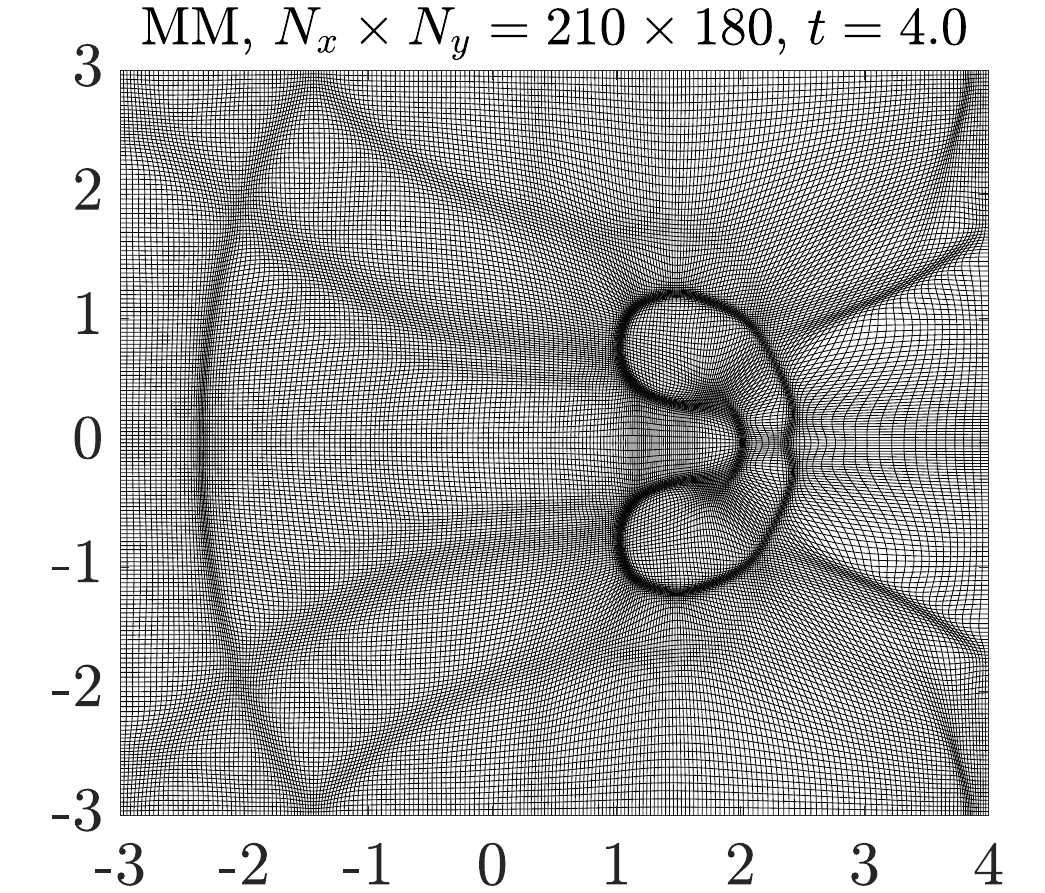}
\includegraphics[width=0.32\textwidth]{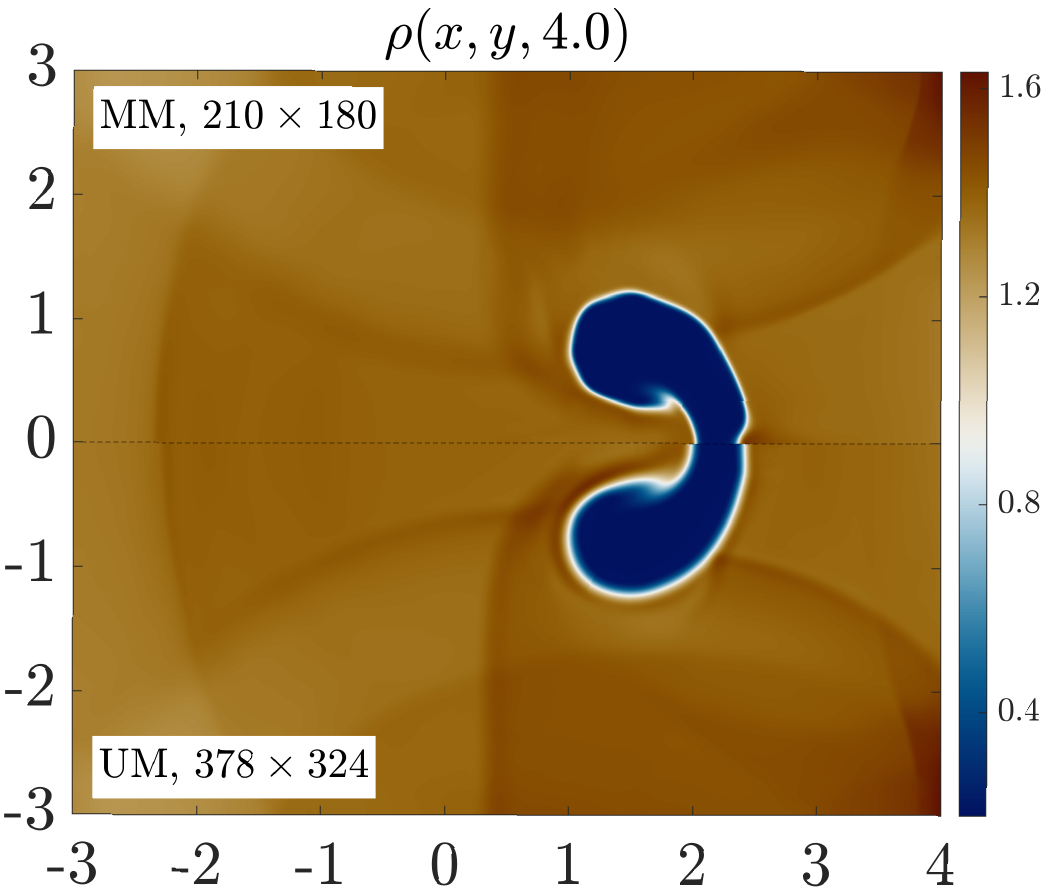}
\includegraphics[width=0.32\textwidth]{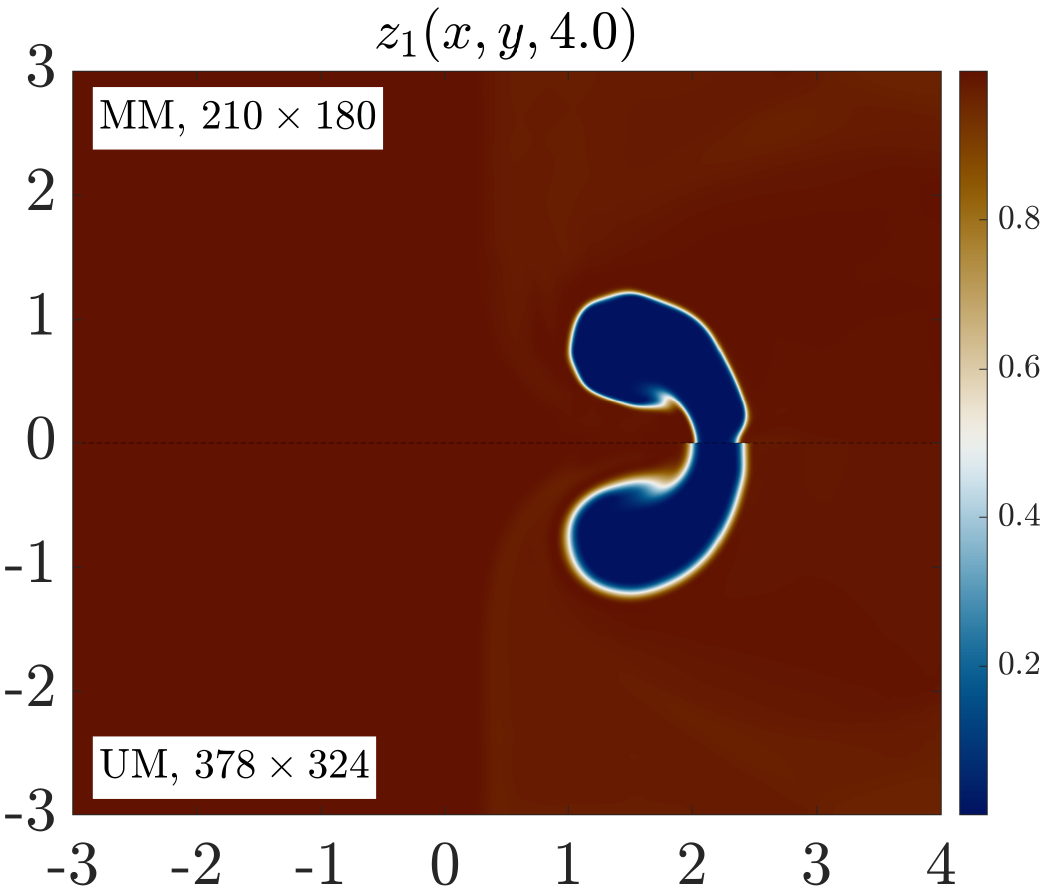}
\caption{Example \ref{Ex:ASHB}. From top to bottom: output time instants $t = 0.5$, $1$, $2$, and $4$. From left to right: adaptive meshes (first column) with $210\times 180$ cells, density (second column) and volume fraction (third column) contours obtained by the BP AMM-PCCU scheme (top half) with $210\times 180$ cells and the BP UM-PCCU scheme (bottom half) with $378\times 324$ cells. \label{Fig:ASHB-210}}
\end{figure}

The monitor function is initialized by \eqref{EQ:Monitor_Func}, with $N_q=2$, $(\Phi_1,\Phi_2)=(\rho, p)$, and $(\alpha_1,\alpha_2)=(500,200)$. Figure \ref{Fig:ASHB-210} presents the numerical results at $t=0.5$, $1$, $2$, and $4$. 

To assess the computational efficiency of the BP AMM-PCCU scheme, we compare 
the results of the BP AMM-PCCU scheme using $210\times 180$ cells with those of the BP UM-PCCU scheme using $378\times 324$ cells. As reported in Table \ref{Tab:CPU-Time-ASHB}, the BP AMM-PCCU scheme requires less CPU time. 
Despite using fewer cells and less CPU time, the BP AMM-PCCU scheme resolves shock waves and material interfaces more sharply than the BP UM-PCCU scheme. This improvement results from the adaptive redistribution of mesh points, which effectively concentrates them near steep gradients and discontinuities.

\begin{table}[htb!]
\caption{Example \ref{Ex:ASHB}. CPU times of the BP AMM-PCCU and BP UM-PCCU schemes.}
\label{Tab:CPU-Time-ASHB}
\begin{center}
\begin{tabular}{c|cc} 
\hline

Mesh Info.
&AMM-PCCU, $N_x\times N_y=210\times 180$
&UM-PCCU, $N_x\times N_y=378\times 324$
\\ \hline

CPU Time (s)
&$5766$
&$6125$
\\ \hline
\end{tabular}
\end{center}
\end{table}

\begin{figure}[ht!]
\centering
\includegraphics[width=0.5\textwidth]{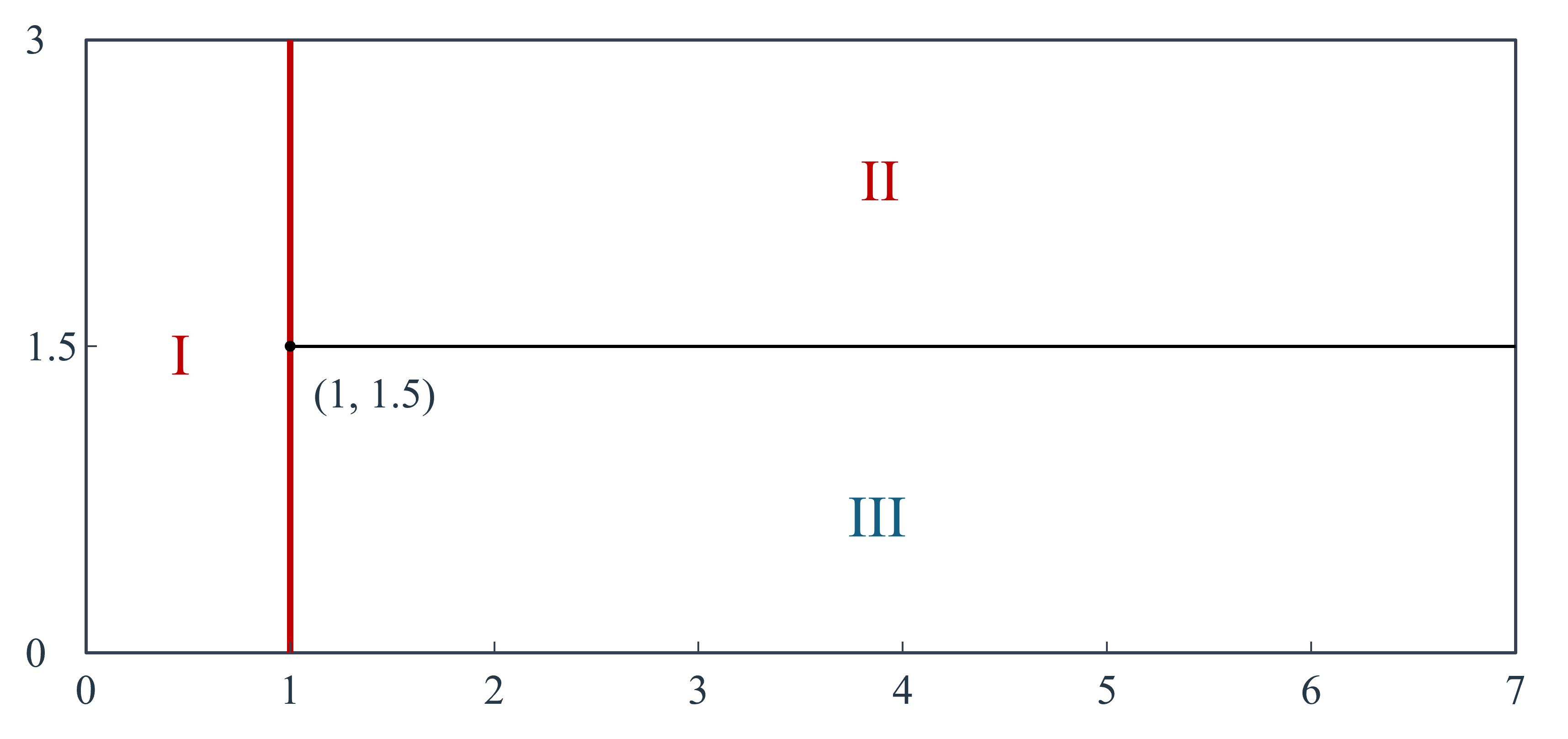}
\caption{Example \ref{Ex:TP}.
Schematic of the initial configuration. \label{Fig:TP-Domain}}
\end{figure}

\begin{example}\label{Ex:TP}
Triple point problem
\end{example}
We further assess the efficiency of the BP AMM-PCCU scheme using the triple-point problem from \cite{Zhang2024A}. The computational domain
$\Omega = (0,7)\times(0,3)$ is initially divided into three regions, as illustrated in Figure \ref{Fig:TP-Domain}. The corresponding initial data are
\begin{equation*} 
(\rho_1, \rho_2, u, v, p, z_1) = 
\left\{
\begin{array}{
 @{\bigl(}
l@{,\quad}
r@{,\quad}
l@{,\quad}
l@{,\quad}
l@{,\quad}
r
@{\bigr),\qquad}
l@{}
}
1 & 1 & 0 & 0 & 1 & 1-\varepsilon_z  & x<1 \,(\text{region I}), \vspace{+3pt}\\
0.125 & 1 & 0 & 0 & 0.1 & 1-\varepsilon_z
& x\geq 1, \,y > 1.5 \,(\text{region II}), \vspace{+3pt}\\
0.125 & 1 & 0 & 0 & 0.1 & \varepsilon_z
& \text{otherwise} \,(\text{region III}),
\end{array}
\right.
\end{equation*}
with $\gamma_1=1.5$, $\gamma_2 = 1.4$, and $\pi_{\infty,1} = \pi_{\infty,2} = 0$. 
Free boundary conditions are imposed on all physical boundaries.

\begin{figure}[ht!]
\centering
\includegraphics[width=0.328\textwidth]{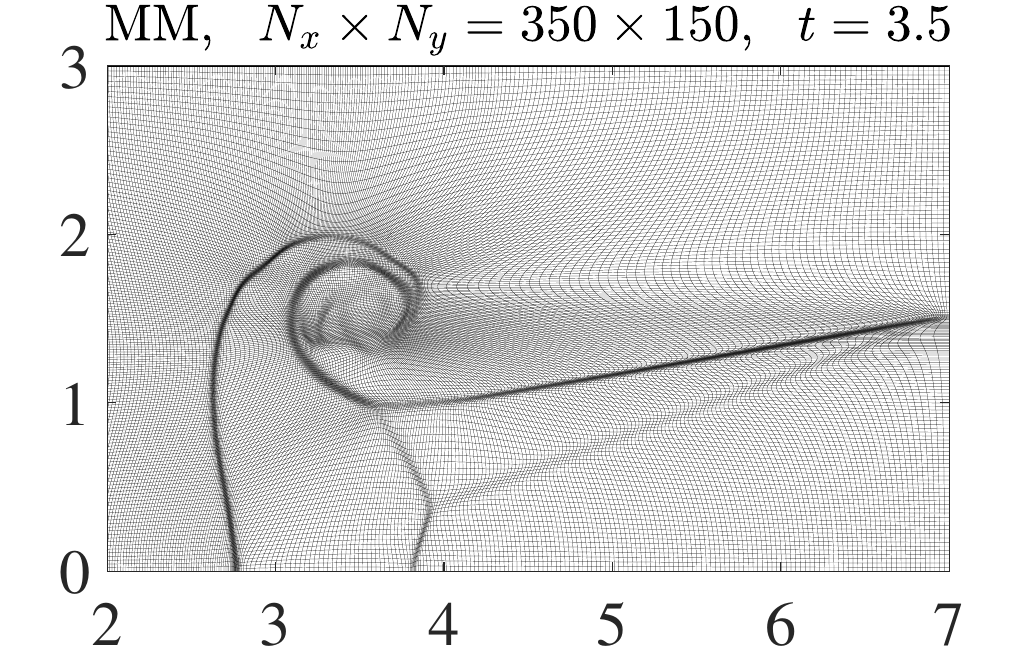}
\includegraphics[width=0.328\textwidth]{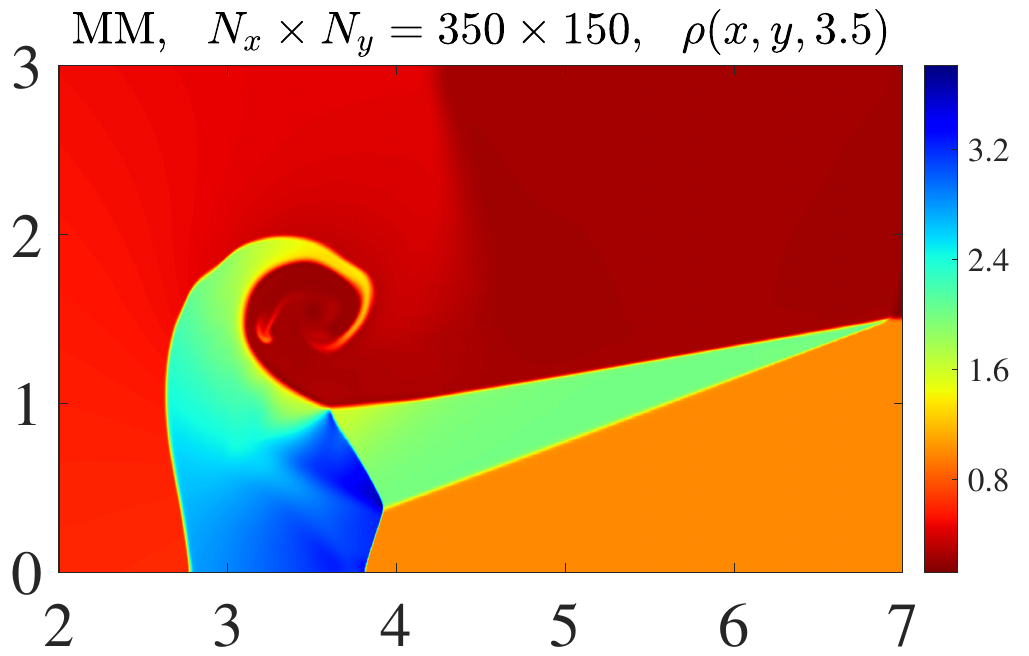}\,
\includegraphics[width=0.328\textwidth]{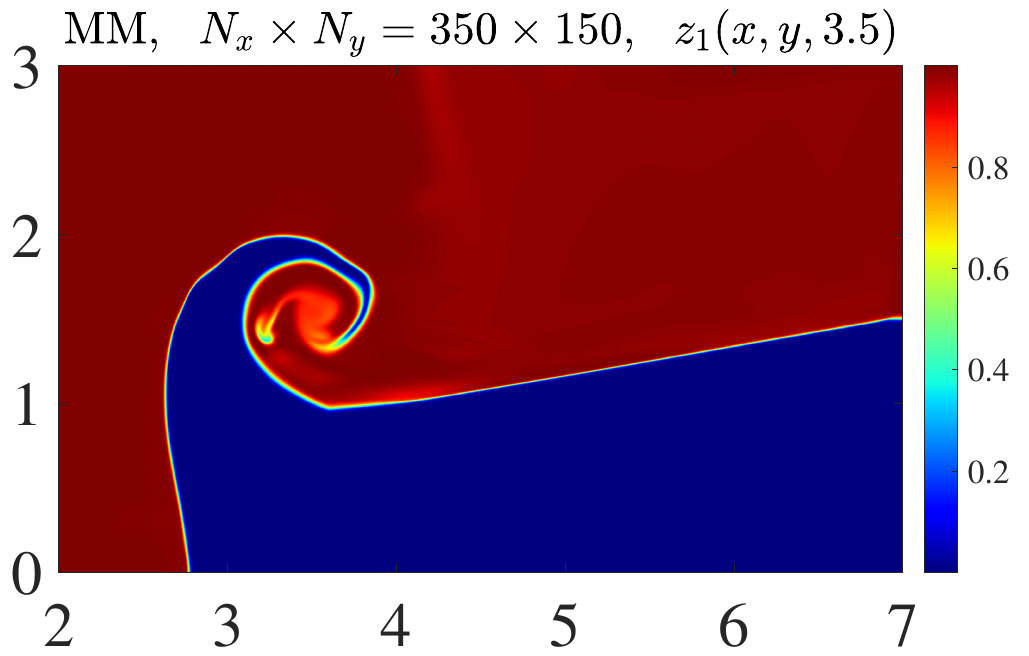} \vspace{+3pt}\\

\includegraphics[width=0.328\textwidth]{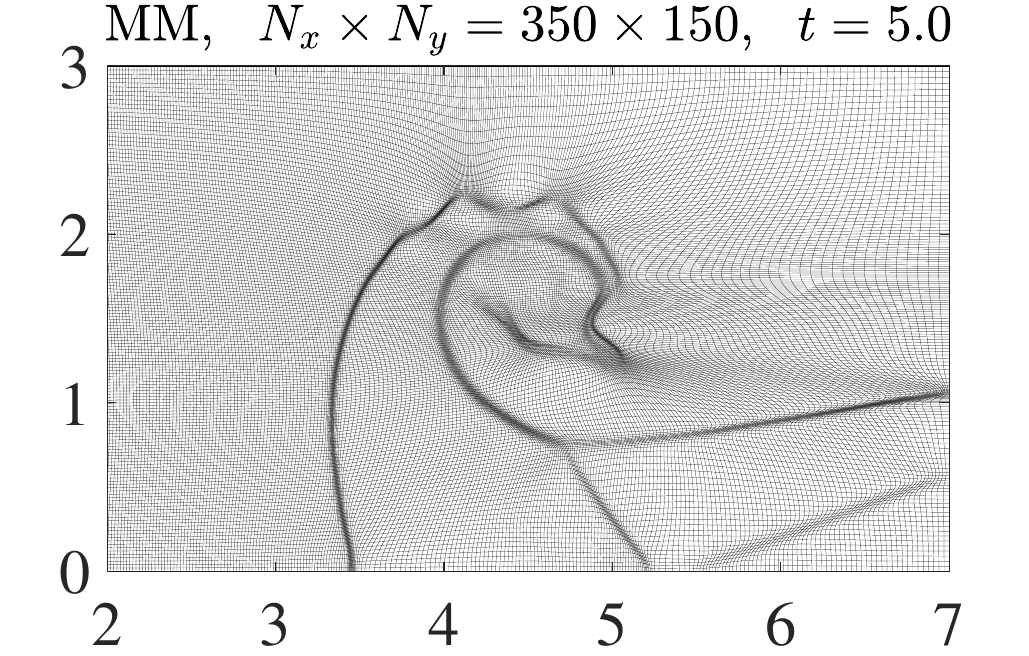}
\includegraphics[width=0.328\textwidth]{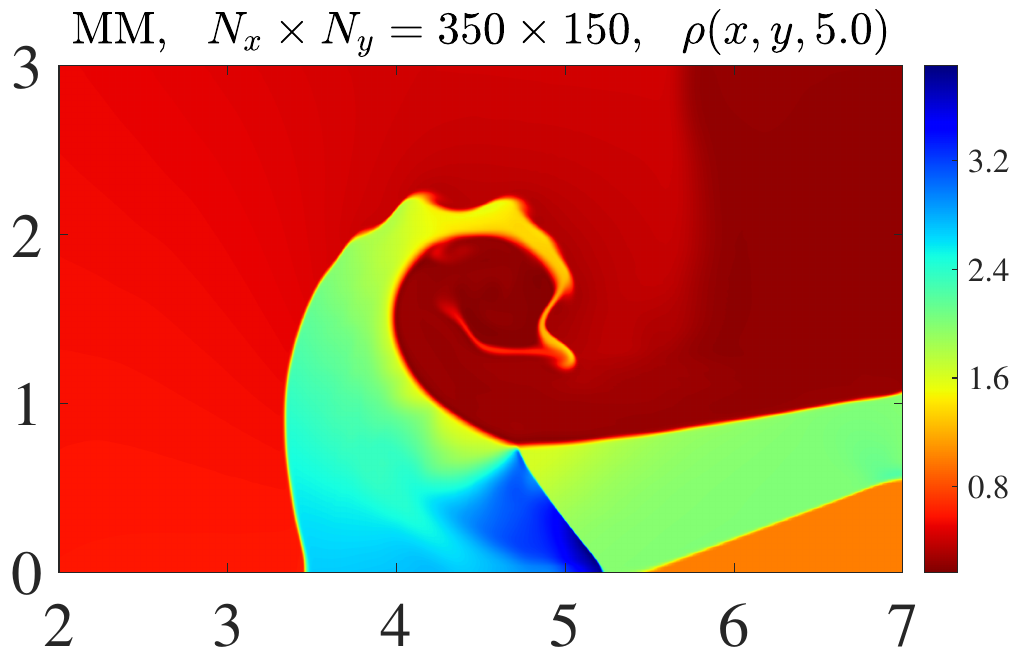}\,
\includegraphics[width=0.328\textwidth]{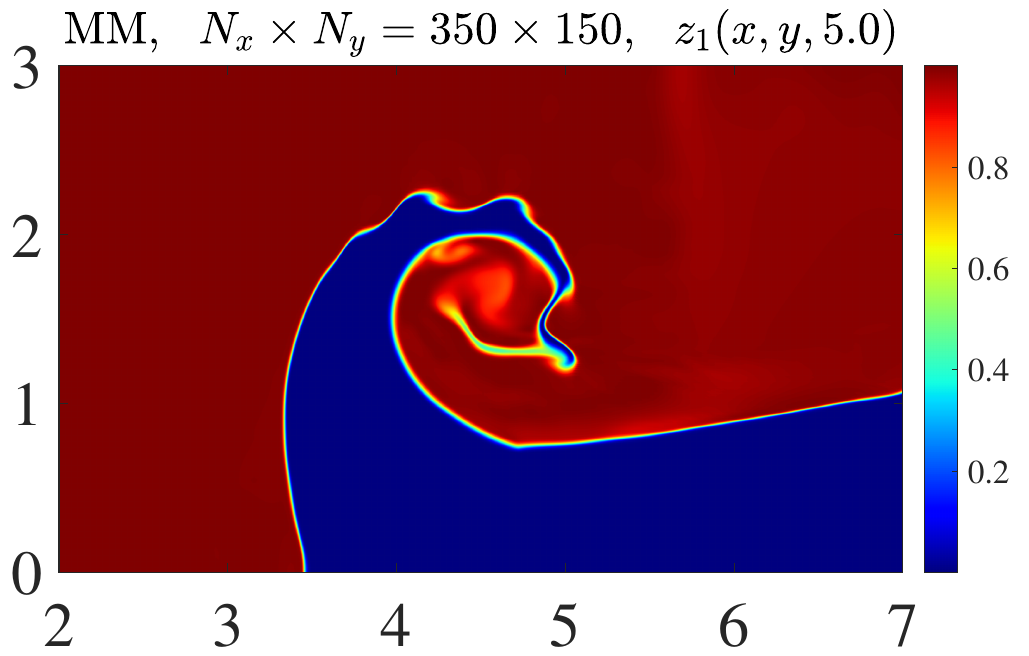}
\caption{Example \ref{Ex:TP}. 
From top to bottom: output time instants $t = 3.5$ and $5$. From left to right: adaptive meshes, density and volume fraction contours obtained by BP AMM-PCCU scheme using $350\times 150$ cells.
\label{Fig:TP-350}}
\end{figure}

\begin{figure}[ht!]
\centering
\includegraphics[width=0.328\textwidth]{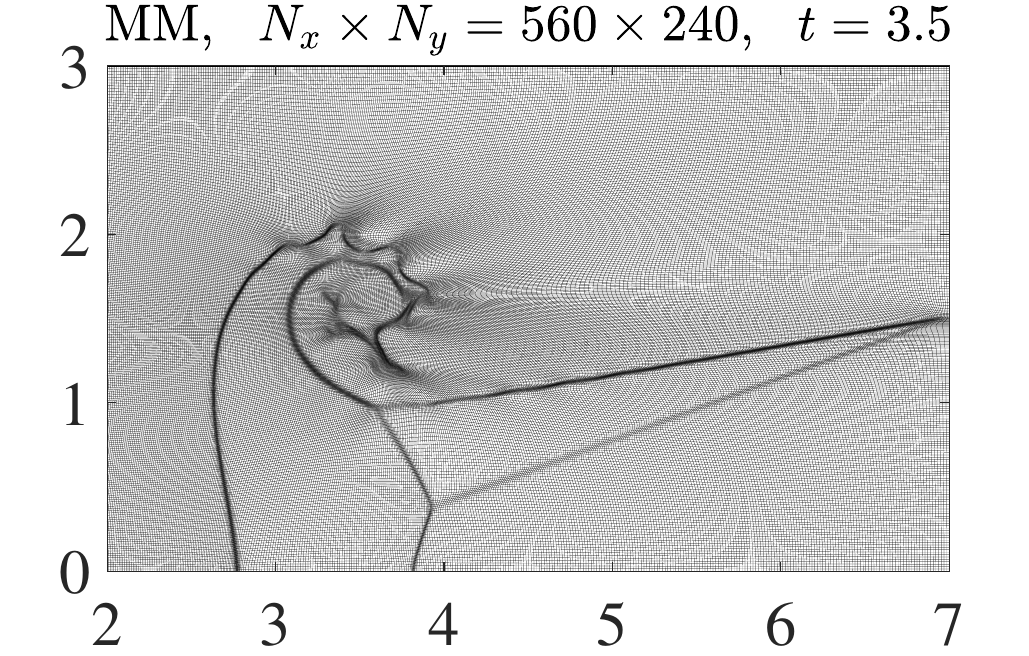}
\includegraphics[width=0.328\textwidth]{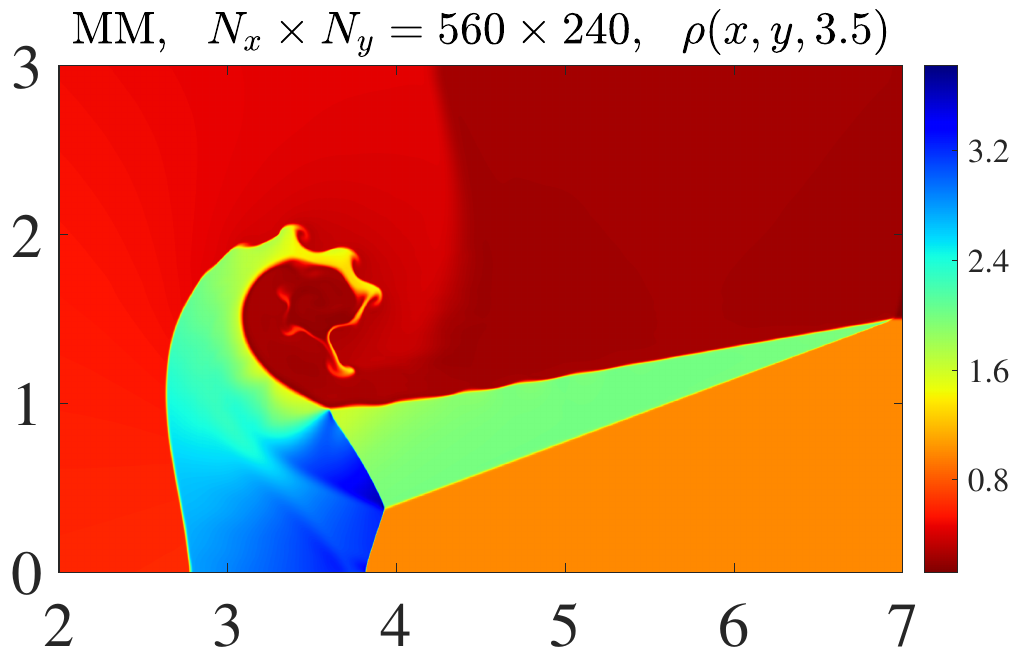}\,
\includegraphics[width=0.328\textwidth]{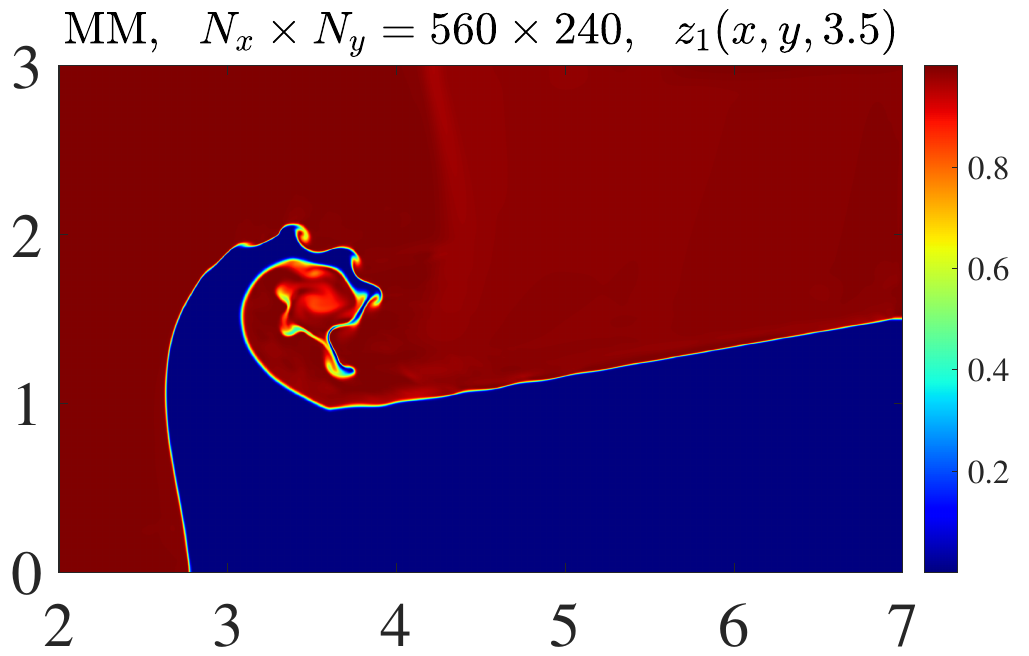} \vspace{+3pt}\\

\includegraphics[width=0.328\textwidth]{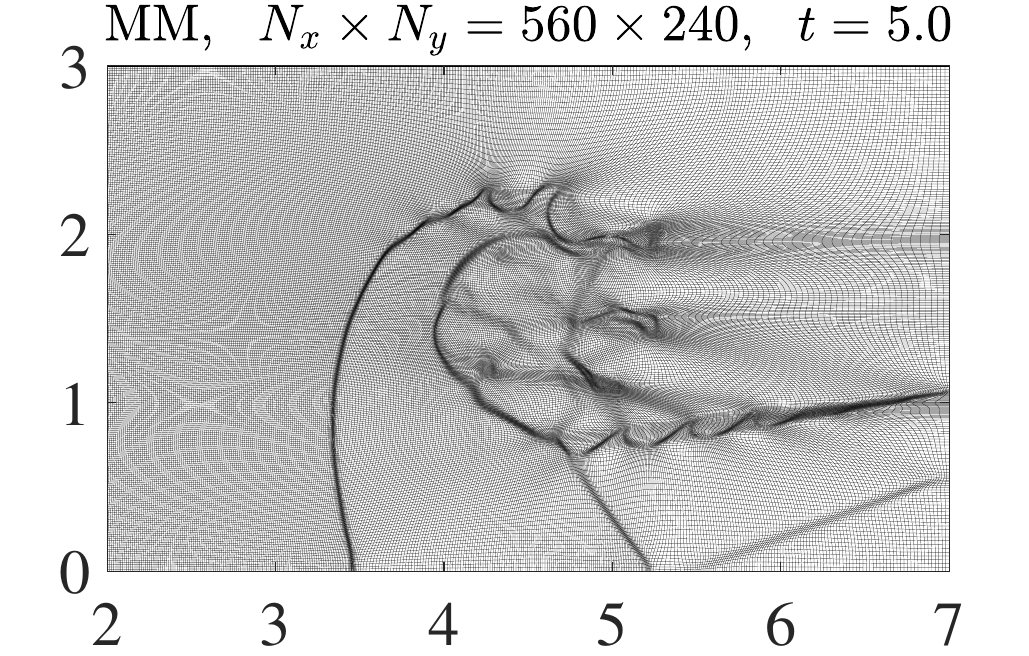}
\includegraphics[width=0.328\textwidth]{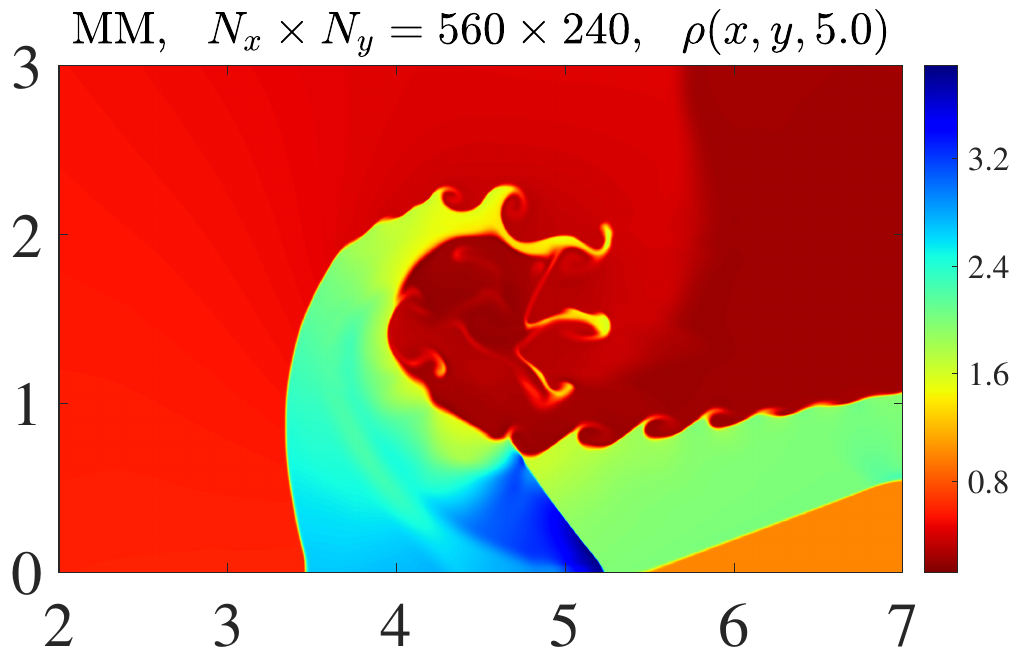}\,
\includegraphics[width=0.328\textwidth]{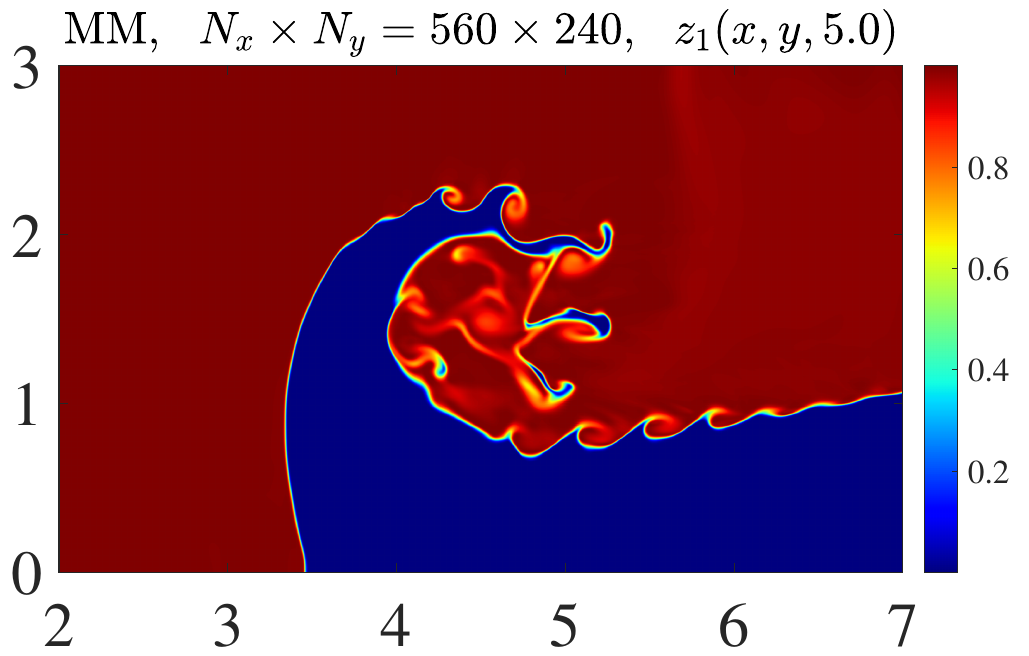}
\caption{Example \ref{Ex:TP}. 
From top to bottom: output time instants $t = 3.5$ and $5$. From left to right: adaptive meshes, density and volume fraction contours obtained by BP AMM-PCCU scheme using $560\times 240$ cells.
\label{Fig:TP-560}}
\end{figure}

In the simulation, the monitor function is initialized by \eqref{EQ:Monitor_Func}, with $N_q=2$, $(\Phi_1,\Phi_2)=(\rho, z_1)$, and $(\alpha_1,\alpha_2)=(500,500)$.
Figures \ref{Fig:TP-350} and \ref{Fig:TP-560} present the results obtained by the BP AMM-PCCU scheme using $350\times 150$ and $560\times 240$ cells, respectively. Each figure shows the adaptive meshes, mixture density, and volume fraction at both $t=3.5$ and $t=5$. It can be observed that the mesh points concentrate near shock waves and material interfaces, enabling these structures to be sharply resolved. In addition, increasing the number of cells further improves the resolution of fine flow structures.

\begin{figure}[ht!]
\centering
\includegraphics[width=0.24\textwidth]{TP_MM_Rho_350_35}\,
\includegraphics[width=0.24\textwidth]{TP_MM_vol_350_35}\,
\includegraphics[width=0.24\textwidth]{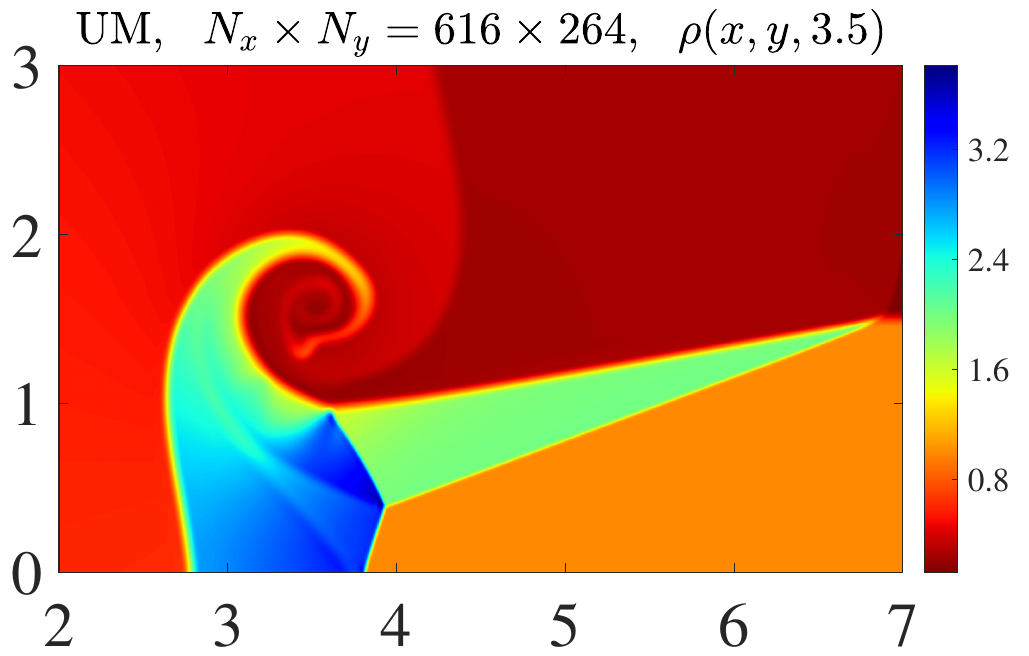}\,
\includegraphics[width=0.24\textwidth]{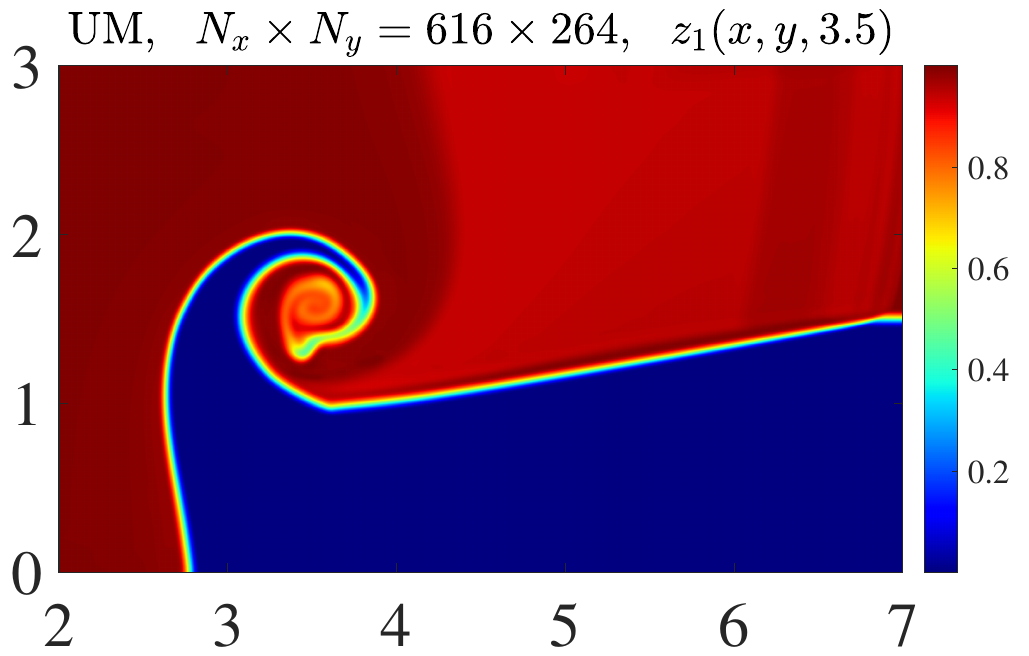}\vspace{+3pt}\\

\includegraphics[width=0.24\textwidth]{TP_MM_Rho_350_50}\,
\includegraphics[width=0.24\textwidth]{TP_MM_vol_350_50}\,
\includegraphics[width=0.24\textwidth]{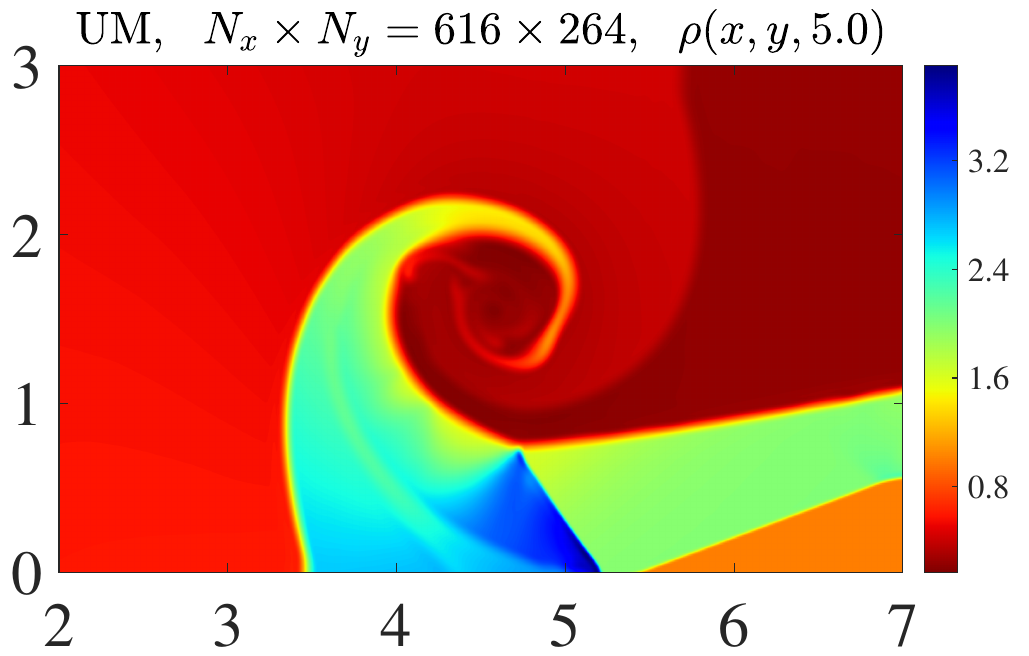}\,
\includegraphics[width=0.24\textwidth]{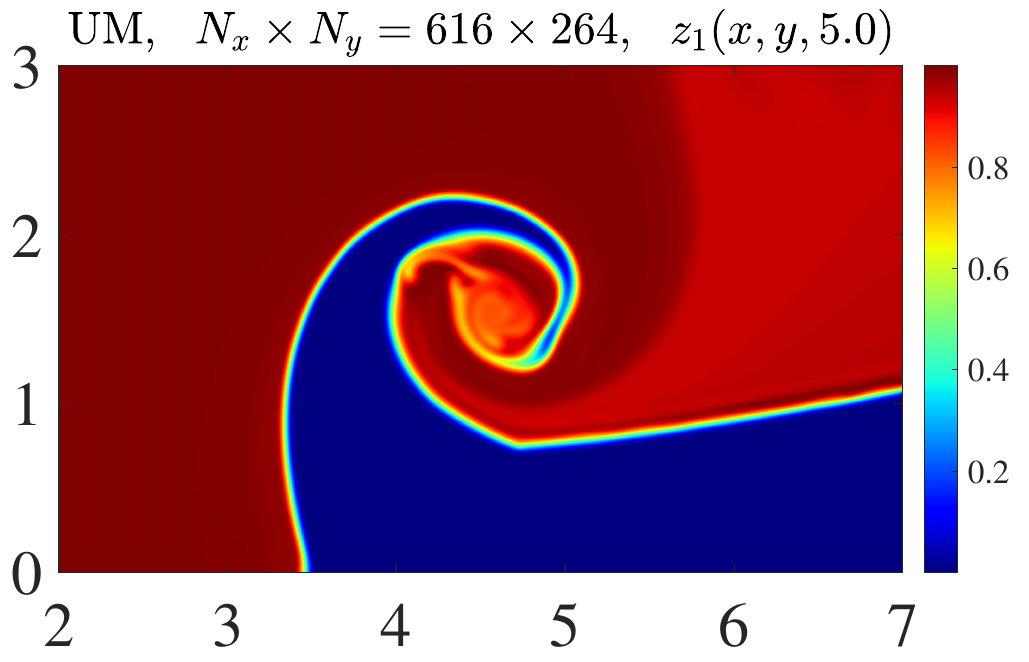}
\caption{Example \ref{Ex:TP}. 
From top to bottom: output time instants $t = 3.5$ and $5$. From left to right: density and volume fraction contours obtained by the BP AMM-PCCU and BP UM-PCCU schemes using $350\times 150$ cells (first two columns) and $616\times 264$ cells (last two columns), respectively.
\label{Fig:TP-Comp-350-616}}
\end{figure}

\begin{figure}[ht!]
\centering
\includegraphics[width=0.24\textwidth]{TP_MM_Rho_560_35}\,
\includegraphics[width=0.24\textwidth]{TP_MM_vol_560_35}\,
\includegraphics[width=0.24\textwidth]{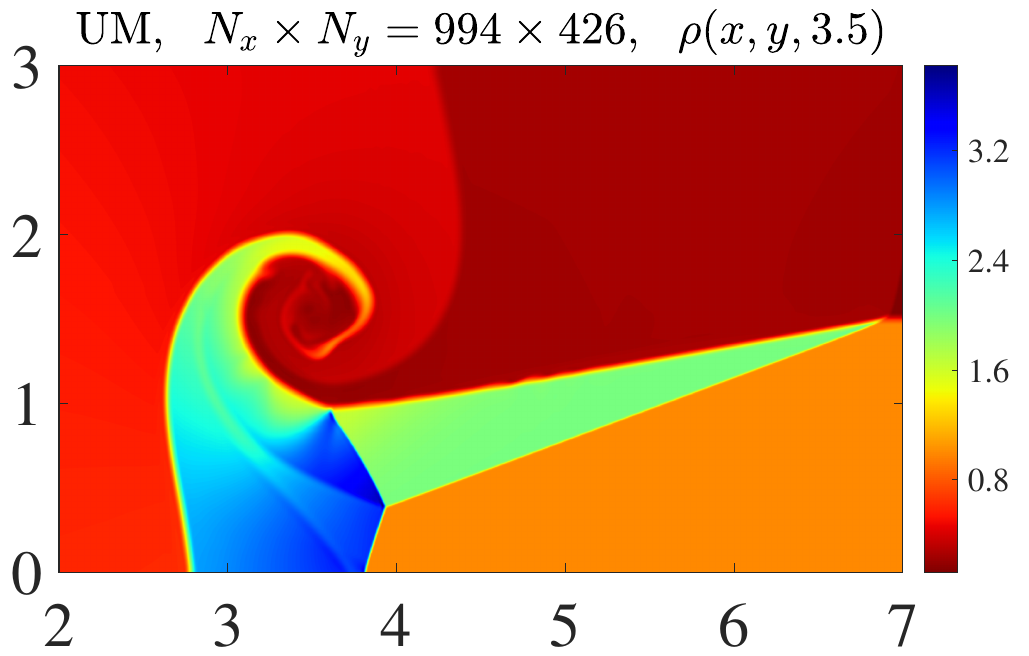}\,
\includegraphics[width=0.24\textwidth]{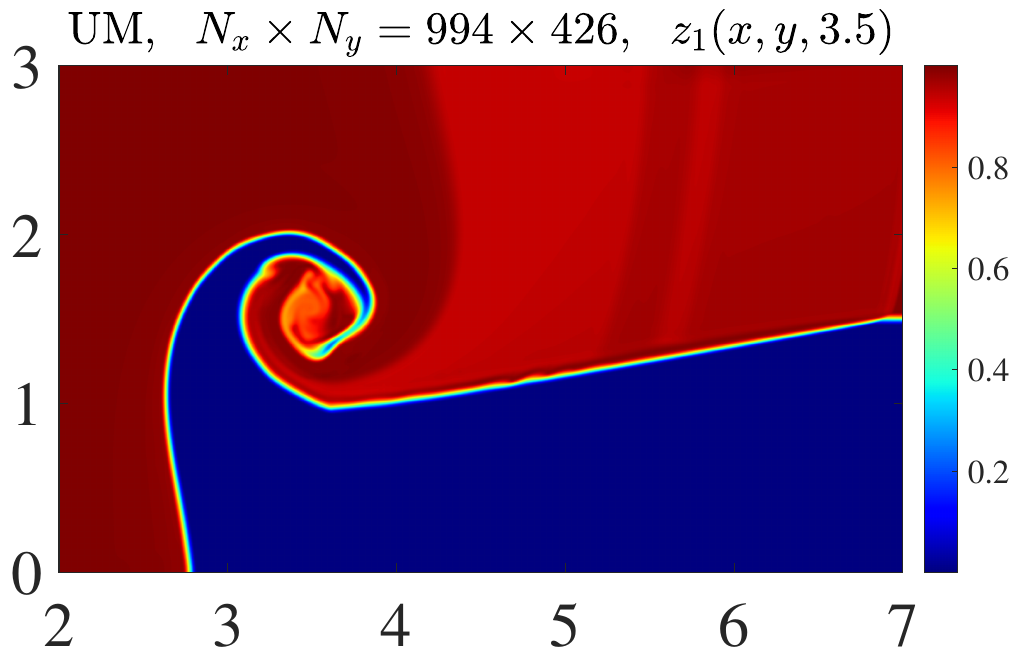}\vspace{+3pt}\\

\includegraphics[width=0.24\textwidth]{TP_MM_Rho_560_50}\,
\includegraphics[width=0.24\textwidth]{TP_MM_vol_560_50}\,
\includegraphics[width=0.24\textwidth]{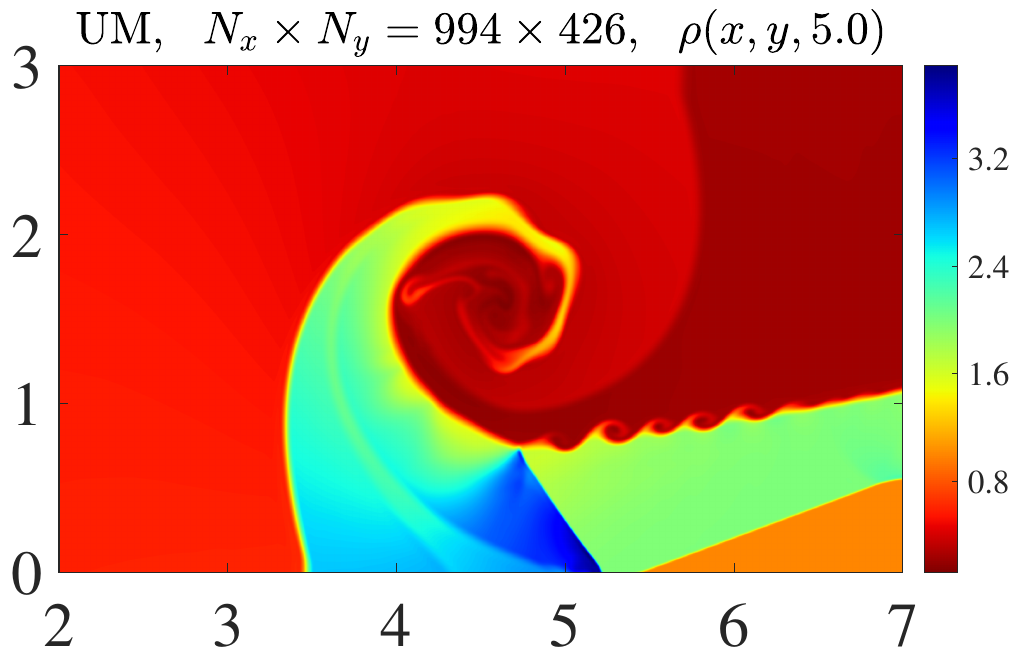}\,
\includegraphics[width=0.24\textwidth]{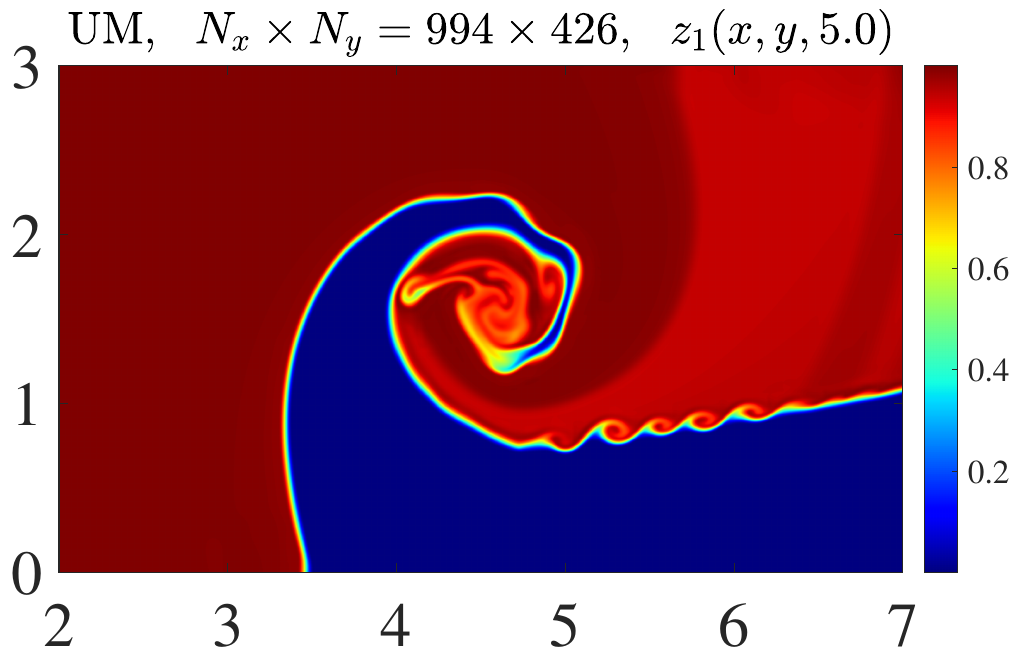}
\caption{Example \ref{Ex:TP}. 
From top to bottom: output time instants $t = 3.5$ and $5$. From left to right: density and volume fraction contours obtained by the BP AMM-PCCU and BP UM-PCCU schemes using $560\times 240$ cells (first two columns) and $994\times 426$ cells (last two columns), respectively.
\label{Fig:TP-Comp-560-994}}
\end{figure}

To compare computational efficiency, Figures \ref{Fig:TP-Comp-350-616} and \ref{Fig:TP-Comp-560-994} compare the BP AMM-PCCU and
BP UM-PCCU solutions. The first comparison uses $350\times 150$ adaptive cells and $616\times 264$ uniform cells, while the second uses $560\times 240$ adaptive cells and $994\times 426$ uniform
cells. In both comparisons, the BP AMM-PCCU scheme requires less CPU time; see Table \ref{Tab:CPU-Time-TP}. Despite using substantially fewer cells, the BP AMM-PCCU scheme resolves finer flow structures by concentrating mesh points in regions of interest. In particular, the vortical structures associated with the Kelvin--Helmholtz instability are more clearly resolved in the BP AMM-PCCU solutions.

\begin{table}[htb!]
\caption{Example \ref{Ex:TP}. CPU times of the BP AMM-PCCU and BP UM-PCCU schemes.}
\label{Tab:CPU-Time-TP}
\begin{center}
\begin{tabular}{c|cc} 
\hline

Mesh Info.
&AMM-PCCU, $N_x\times N_y=350\times 150$
& UM-PCCU, $N_x\times N_y=616\times 264$
\\ \hline

CPU Time (s)
&$17626$
&$19960$
\\ \hline

Mesh Info.
&AMM-PCCU, $N_x\times N_y=560\times 240$
& UM-PCCU, $N_x\times N_y=994\times 426$
\\ \hline

CPU Time (s)
&$83363$
&$86489$
\\ \hline
\end{tabular}
\end{center}
\end{table}

\begin{figure}[ht!]
\centering
\includegraphics[width=0.3\textwidth]{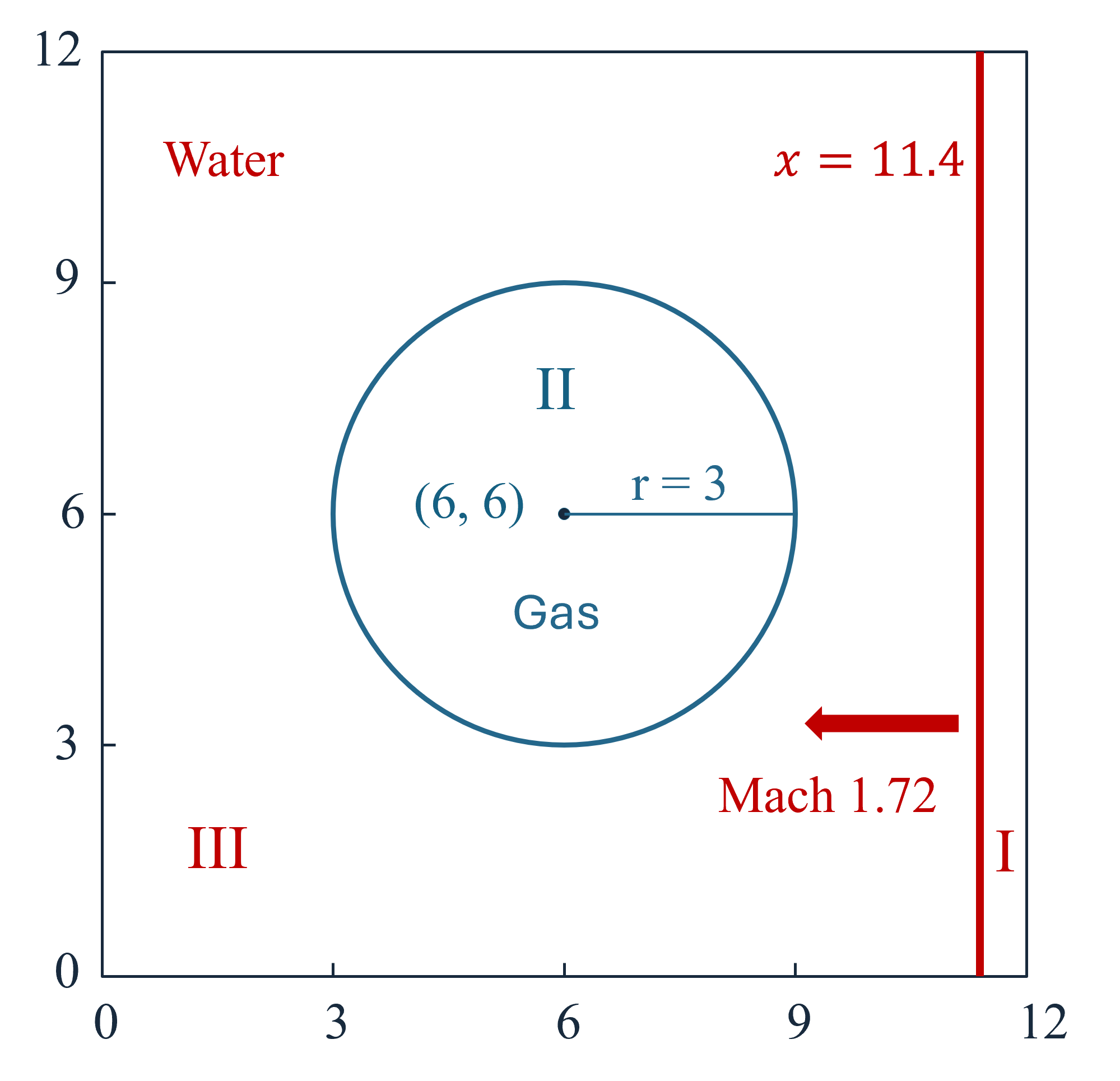}
\caption{Example \ref{Ex:CSB}.
Schematic of the initial configuration. \label{Fig:CSB-Domain}}
\end{figure}

\begin{example}\label{Ex:CSB}
Interaction of a shock in water with a gas bubble
\end{example}
We consider the shock-bubble interaction problem from \cite{CHENG2020A,Gu2021A,
NOURGALIEV2006500}, in which a left-propagating Mach $1.72$ shock in water interacts with a gas bubble. The computational domain is $\Omega = (0,12)^2$. Initially, the shock is located at $x=11.4$, and the gas bubble is centered at $(6,6)$ with a radius of $3$; see schematic illustration in Figure \ref{Fig:CSB-Domain}. The initial data are
\begin{equation*} 
(\rho_1, \rho_2, u, v, p, z_1) = 
\left\{
\begin{array}{
 @{\bigl(}
l@{,\quad}
l@{,\quad}
r@{,\quad}
l@{,\quad}
r@{,\quad}
r
@{\bigr),\qquad}
l@{}
}
1.2\times 10^{-3} & 1.325 & -68.525 & 0 & 19153 & \varepsilon_z
& x>11.4 \,(\text{region I}), \vspace{+3pt}\\
1.2\times 10^{-3} & 1 & 0 & 0 & 1 & 1-\varepsilon_z  & (x-6)^2+(y-6)^2<9 \,(\text{region II}), \vspace{+3pt}\\
1.2\times 10^{-3} & 1 & 0 & 0 & 1 & \varepsilon_z
& \text{otherwise} \,(\text{region III}),
\end{array}
\right.
\end{equation*}
with $\gamma_1 = 1.4$, $\pi_{\infty,1} = 0$, and $\gamma_2 = 4.4$, $\pi_{\infty,2} = 6 \times 10^3$. 
We set $\varepsilon_z=10^{-10}$, so that the minimum initial partial density satisfies
$\min z_1\rho_1(x,y,0) =1.2\times10^{-13}$, which
is slightly larger than the BP threshold $\varepsilon_{\mathrm{BP}} = 10^{-13}$.
The boundary conditions are the same as those in Example \ref{Ex:ASHB}.

In this simulation, the monitor function is initialized by \eqref{EQ:Monitor_Func}, with $N_q=1$, $\Phi_1=\rho$, and $\alpha_1=200$.
Without the BP limiters, the computations fail rapidly. To assess computational efficiency, we compare the BP AMM-PCCU scheme using $200\times 200$ cells with the BP UM-PCCU scheme using $280\times 280$ cells. The BP UM-PCCU scheme requires more CPU times, as reported in Table \ref{Tab:CPU-Time-CSB}.

\begin{figure}[ht!]
\centering
\includegraphics[width=0.32\textwidth]{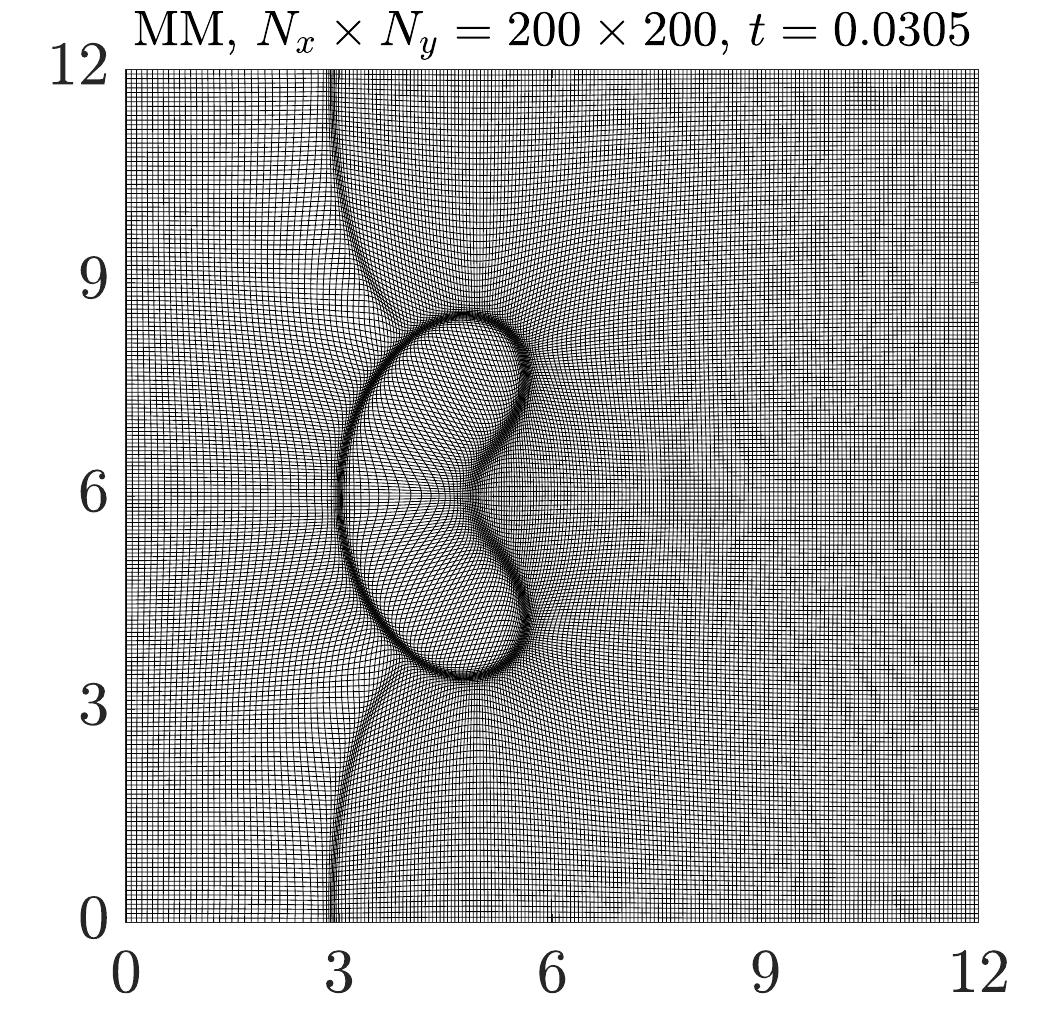}
\includegraphics[width=0.32\textwidth]{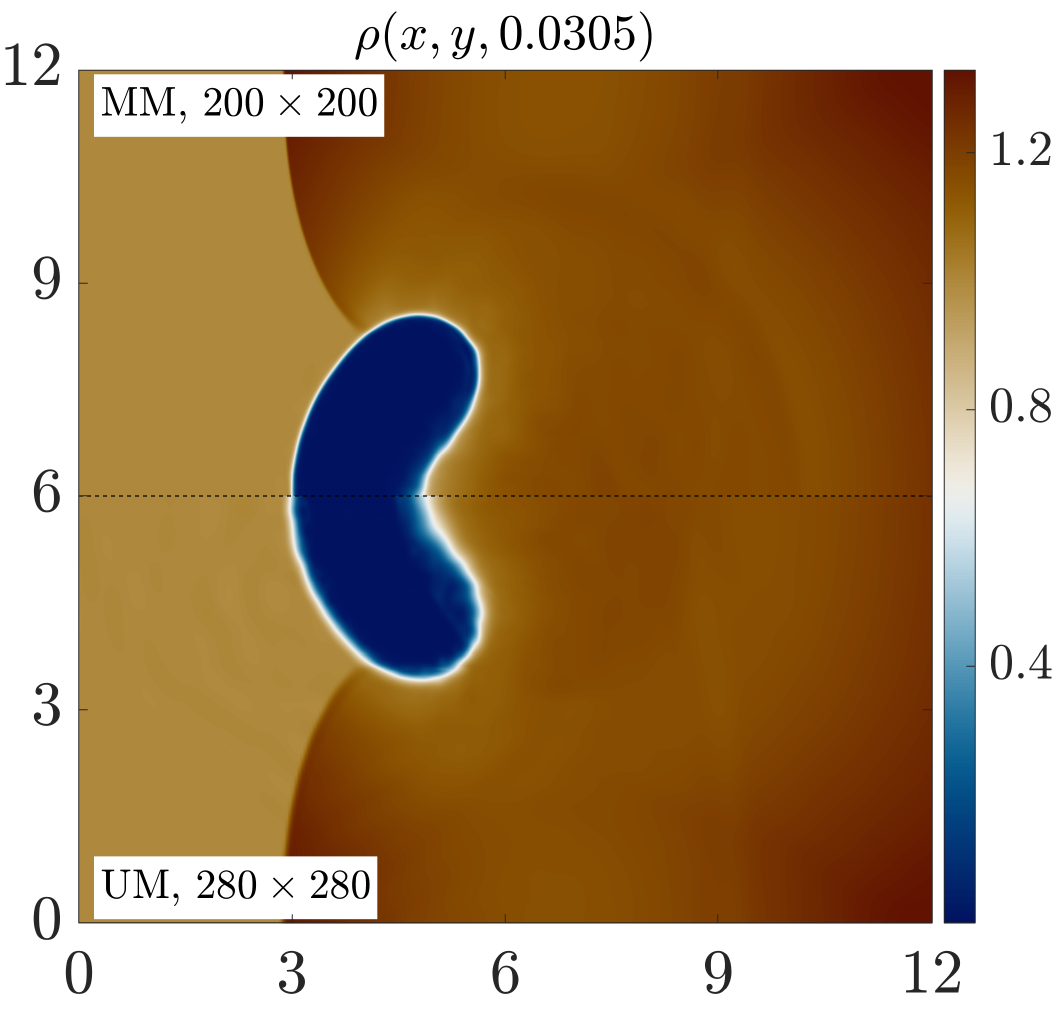}\quad
\includegraphics[width=0.32\textwidth]{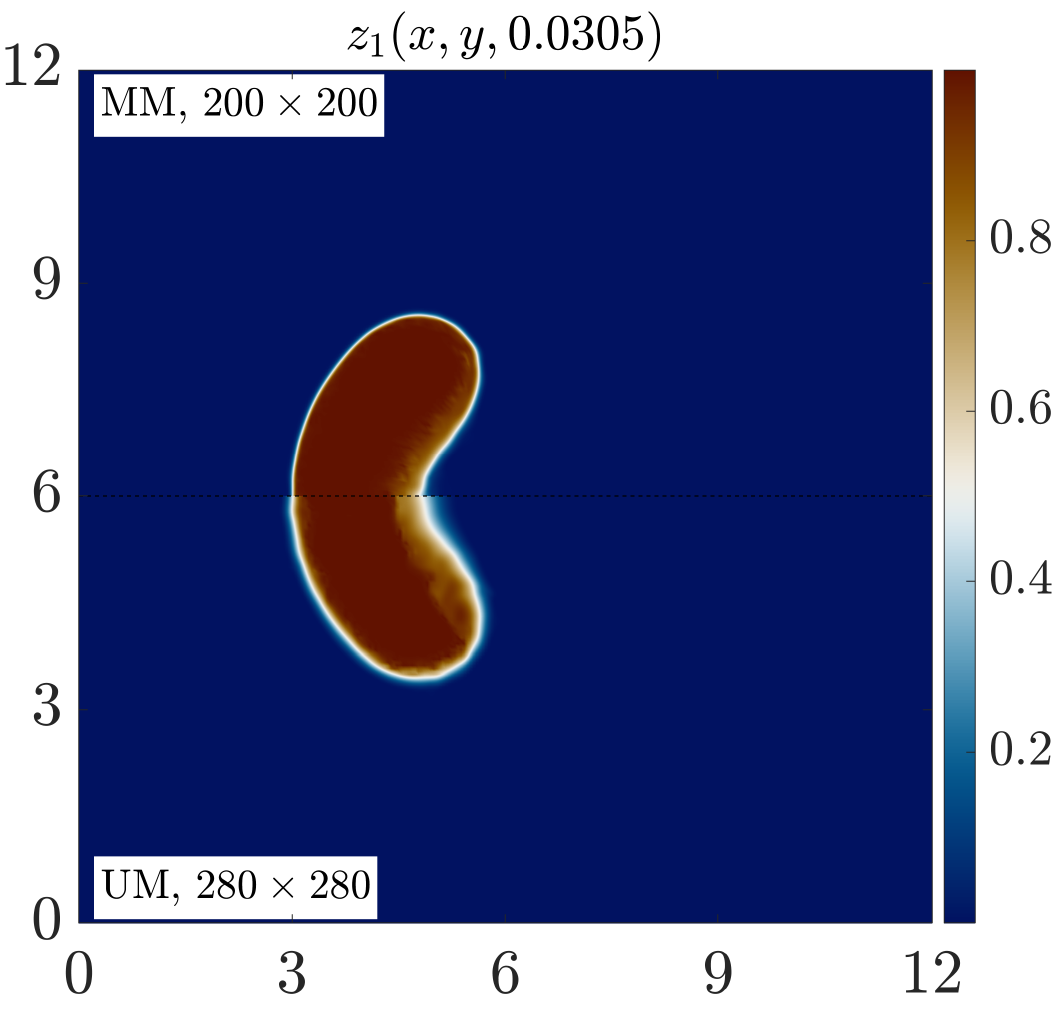} \vspace{+10pt}\\

\includegraphics[width=0.32\textwidth]{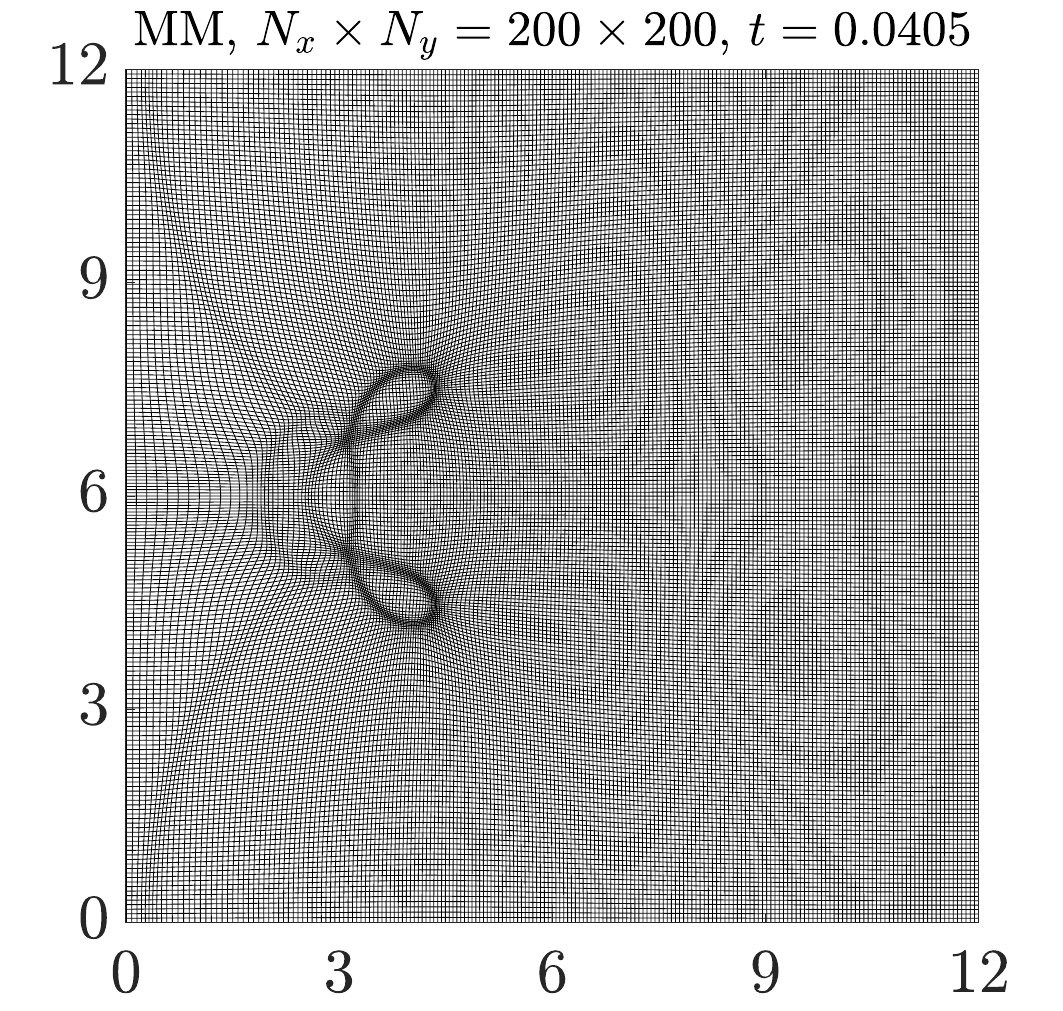}
\includegraphics[width=0.32\textwidth]{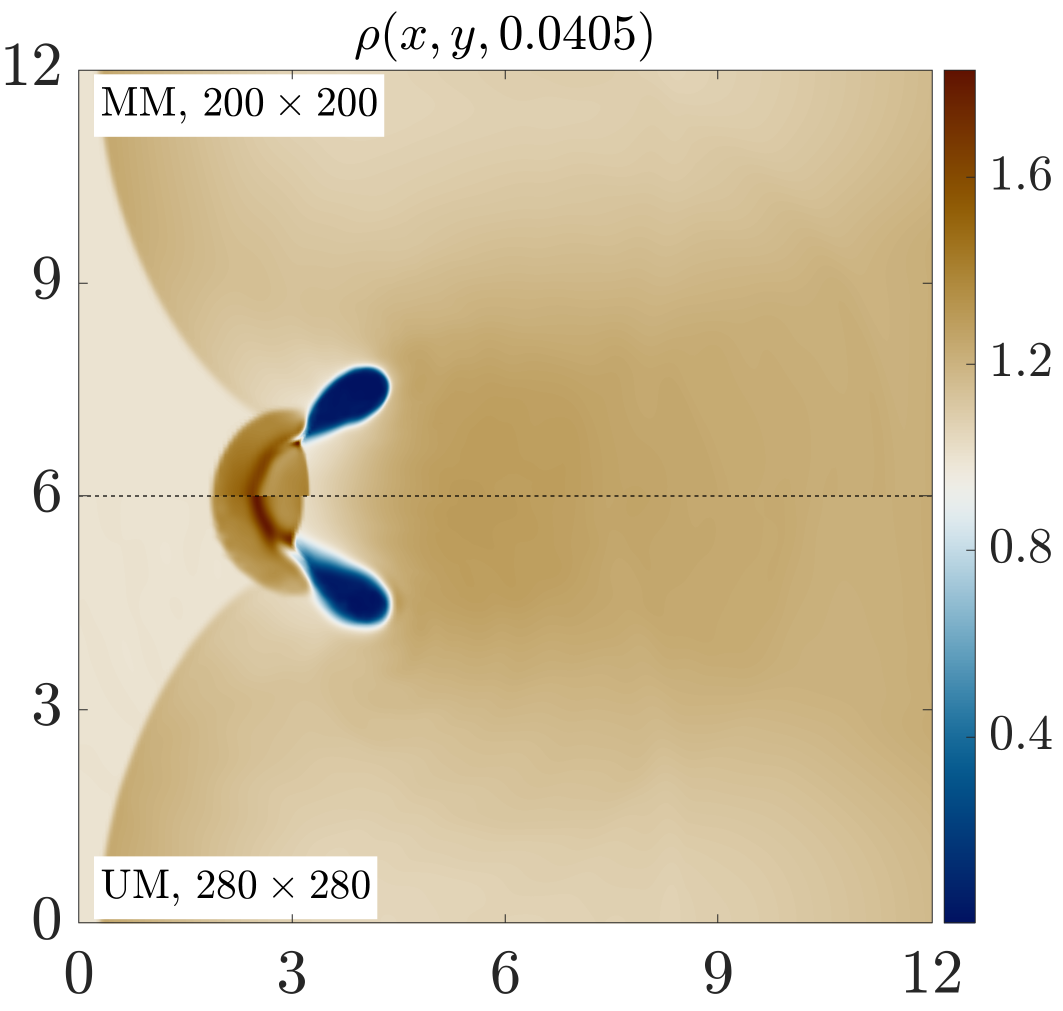}\quad
\includegraphics[width=0.32\textwidth]{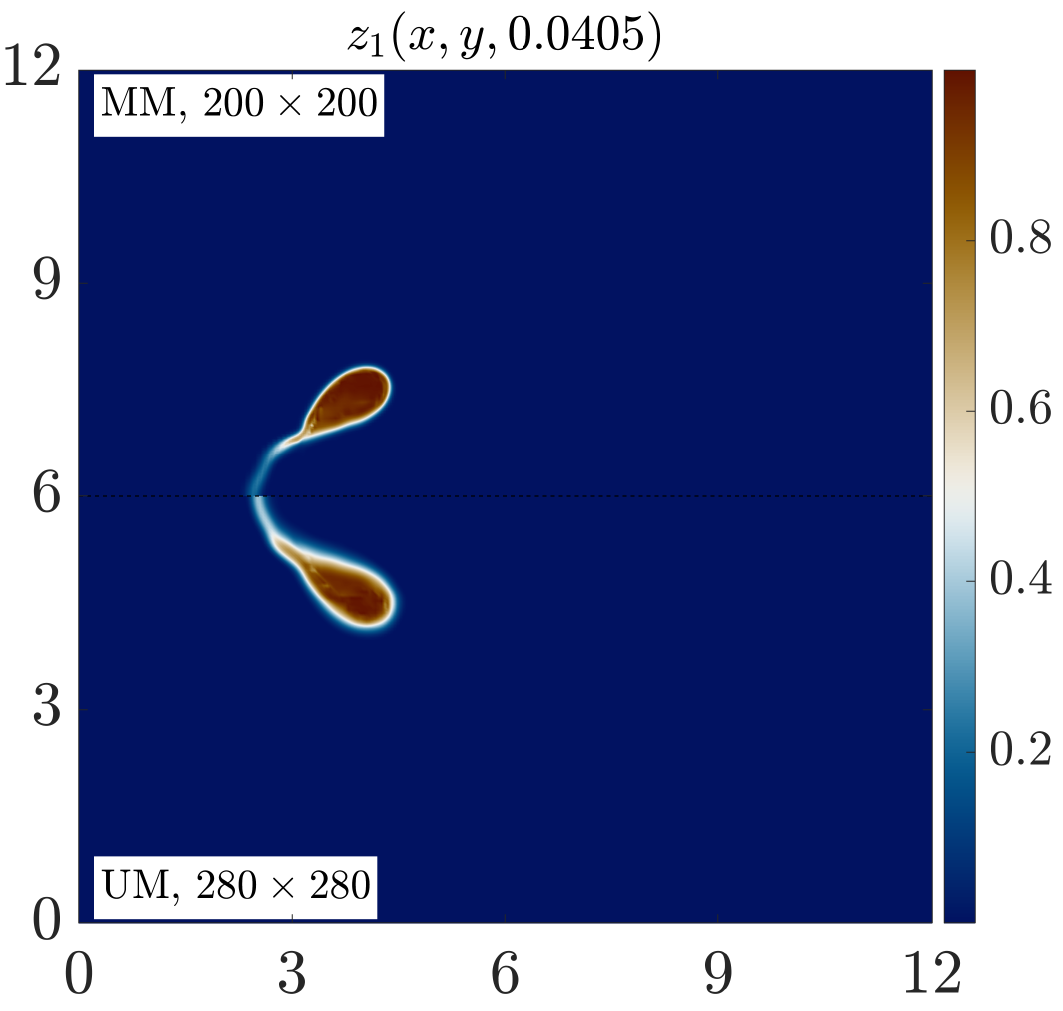} \vspace{+10pt}\\

\includegraphics[width=0.32\textwidth]{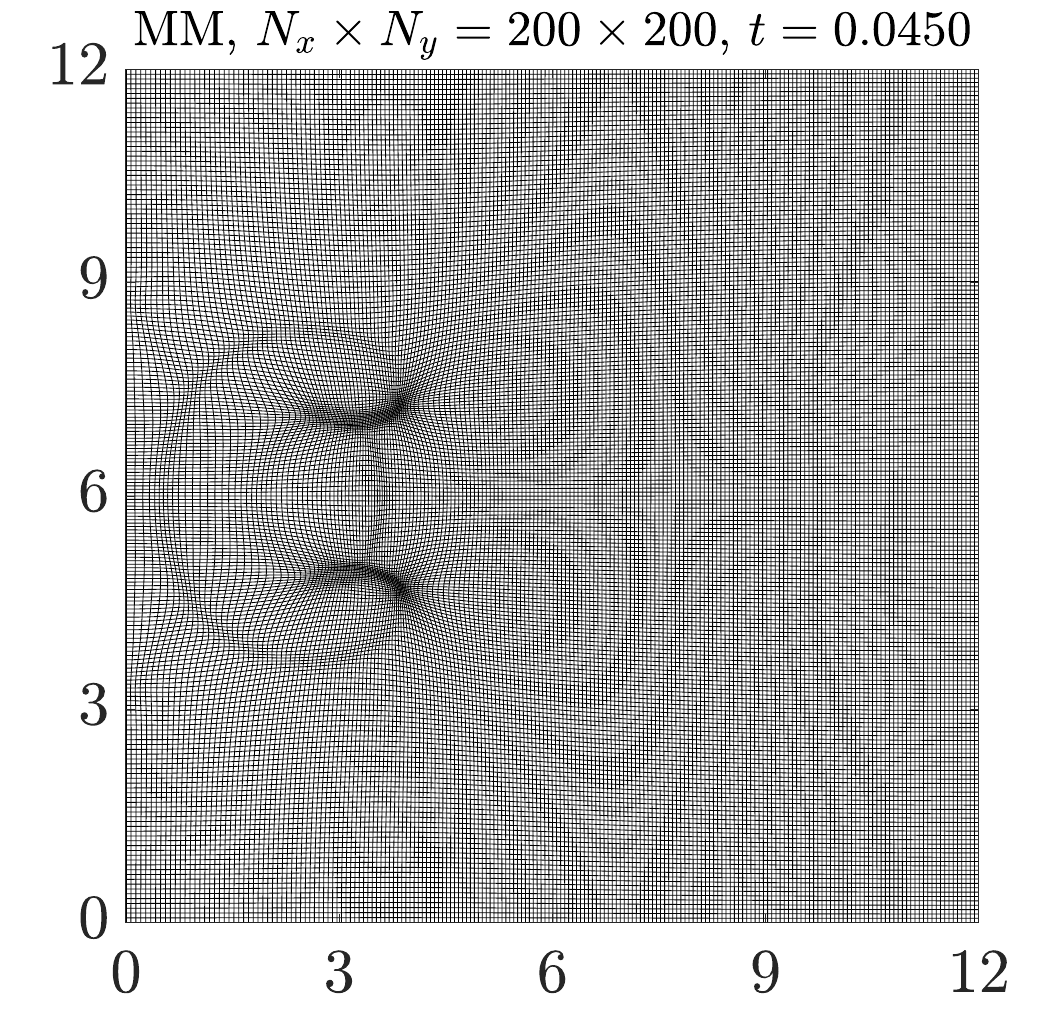}
\includegraphics[width=0.32\textwidth]{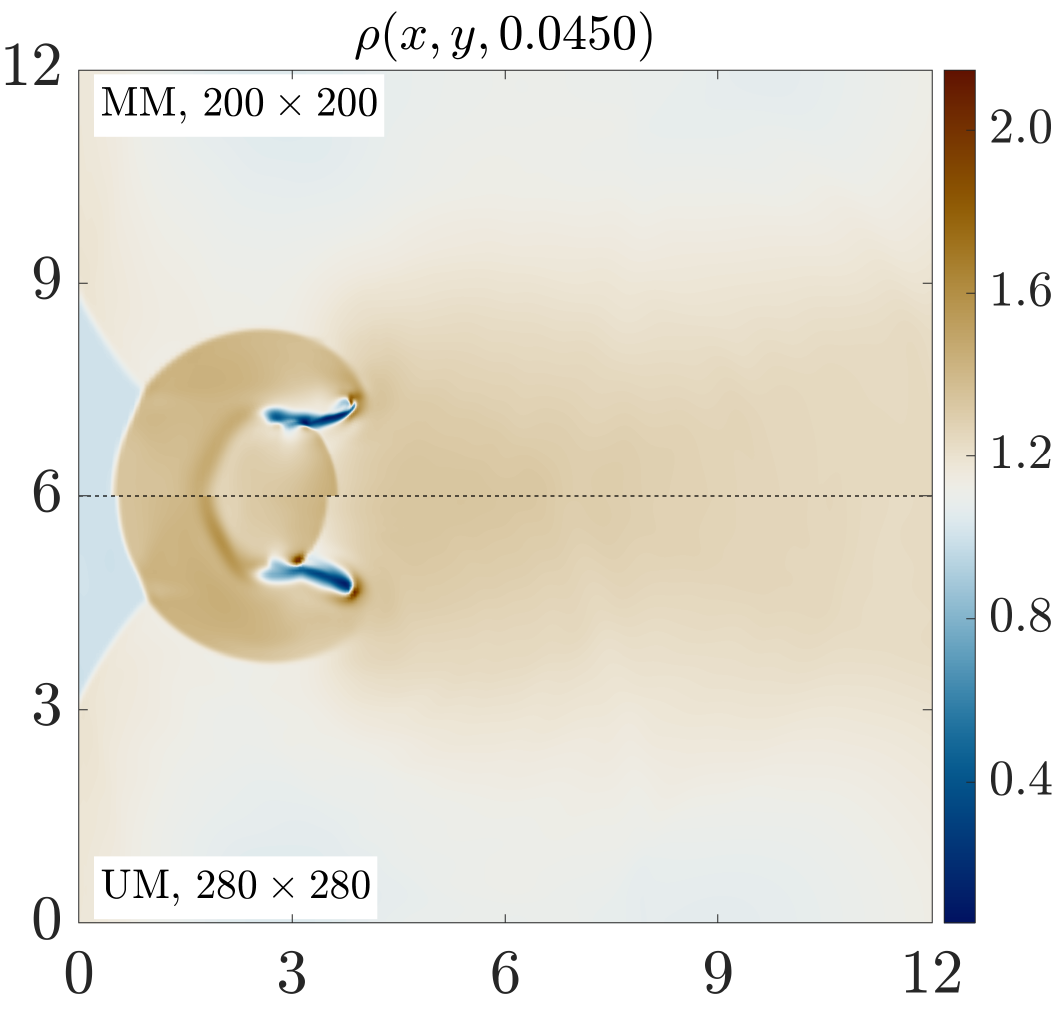}\quad
\includegraphics[width=0.32\textwidth]{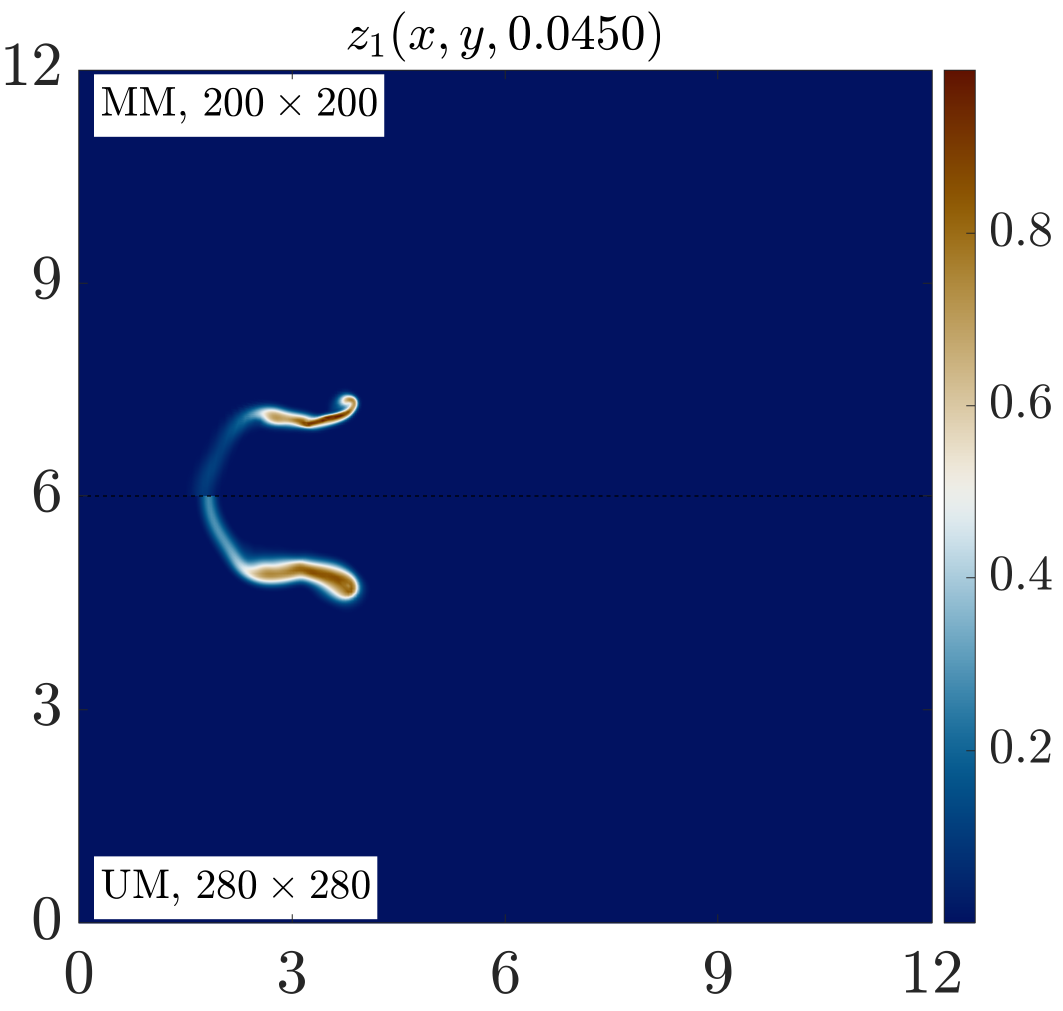}
\caption{Example \ref{Ex:CSB}. 
From top to botoom: output time instants $t = 0.0305$, $0.0405$, and $0.045$. From left to right: adaptive meshes (first column) with $200\times200$ cells, density (second column) and volume fraction (third column) contours obtained by the BP AMM-PCCU scheme (top half) with $200\times200$ cells and BP UM-PCCU scheme (bottom half) with $280\times280$ cells.
\label{Fig:CSB-200-280}}
\end{figure}

Figure \ref{Fig:CSB-200-280} presents the adaptive meshes, mixture density, and volume fraction at $t=0.0305$, $0.0405$, and $0.045$. By concentrating mesh points near shock waves and material interfaces, the BP AMM-PCCU
scheme resolves these structures more sharply than the BP UM-PCCU scheme. These results demonstrate that adaptive mesh redistribution improves resolution while using fewer cells and less CPU time.

\begin{table}[htb!]
\caption{Example \ref{Ex:CSB}. CPU times of the BP AMM-PCCU and BP UM-PCCU schemes.}
\label{Tab:CPU-Time-CSB}
\begin{center}
\begin{tabular}{c|cc} 
\hline

Mesh Info.
&AMM-PCCU, $N_x\times N_y=200\times 200$
&UM-PCCU,  $N_x\times N_y=280\times 280$
\\ \hline

CPU Time (s)
&$2595$
&$2844$
\\ \hline
\end{tabular}
\end{center}
\end{table}

\begin{figure}[ht!]
\centering
\includegraphics[width=0.6\textwidth]{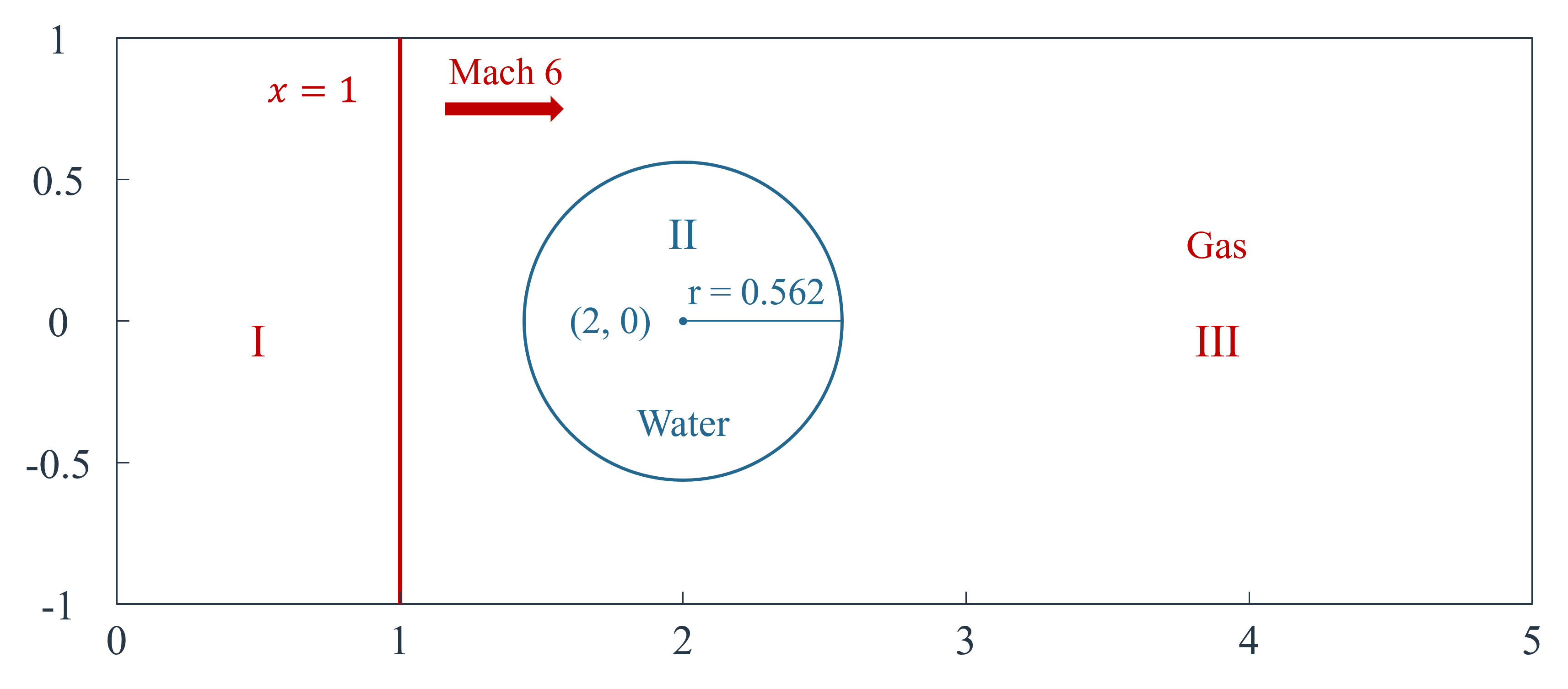}
\caption{Example \ref{Ex:SWC}.
Schematic of the initial configuration. \label{Fig:SWC-Domain}}
\end{figure}

\begin{example}\label{Ex:SWC}
Interaction of a Mach $6$ shock in air with a water cylinder
\end{example}
In the last example, we simulate the interaction of a right-propagating Mach $6$ shock in air with a water cylinder. The computational domain is $\Omega=(0,5)\times(-1,1)$. Initially, the shock is located at $x=1$, and the water cylinder is centered at $(x,y)=(2,0)$, with a radius of $0.562$; see schematic illustration in Figure \ref{Fig:SWC-Domain}. 
The initial data are
\begin{equation*} 
(\rho_1, \rho_2, u, v, p, z_1) = 
\left\{
\begin{array}{
 @{\bigl(}
l@{,\quad}
l@{,\quad}
l@{,\quad}
l@{,\quad}
l@{,\quad}
r
@{\bigr),\qquad}
l@{}
}
10^3 & 5.26829 & 5.79 & 0 & 42.39 & \varepsilon_z
& x<1 \,(\text{region I}), \vspace{+3pt}\\
10^3 & 1 & 0 & 0 & 1.013 & 1-\varepsilon_z  & \sqrt{(x-2)^2+y^2}<0.562 \,(\text{region II}), \vspace{+3pt}\\
10^3 & 1 & 0 & 0 & 1.013 & \varepsilon_z
& \text{otherwise} \,(\text{region III}),
\end{array}
\right.
\end{equation*}
with $\gamma_1 = 4.4$, $\pi_{\infty,1} = 6\times 10^3$, and $\gamma_2 = 1.4$, $\pi_{\infty,2} = 0$. 
Solid wall boundary conditions are imposed on the top and bottom boundaries, while free boundary conditions are prescribed on the left and right boundaries.

In this example, the monitor function is initialized by \eqref{EQ:Monitor_Func}, with $N_q=2$, $(\Phi_1,\Phi_2) = (\log_{10}(1+\dvert{\nabla \rho}), z_1)$, and $(\alpha_1,\alpha_2) = (200,200)$. The BP limiters are essential to prevent computational
failure. 

\begin{figure}[ht!]
\centering
\includegraphics[width=0.325\textwidth]{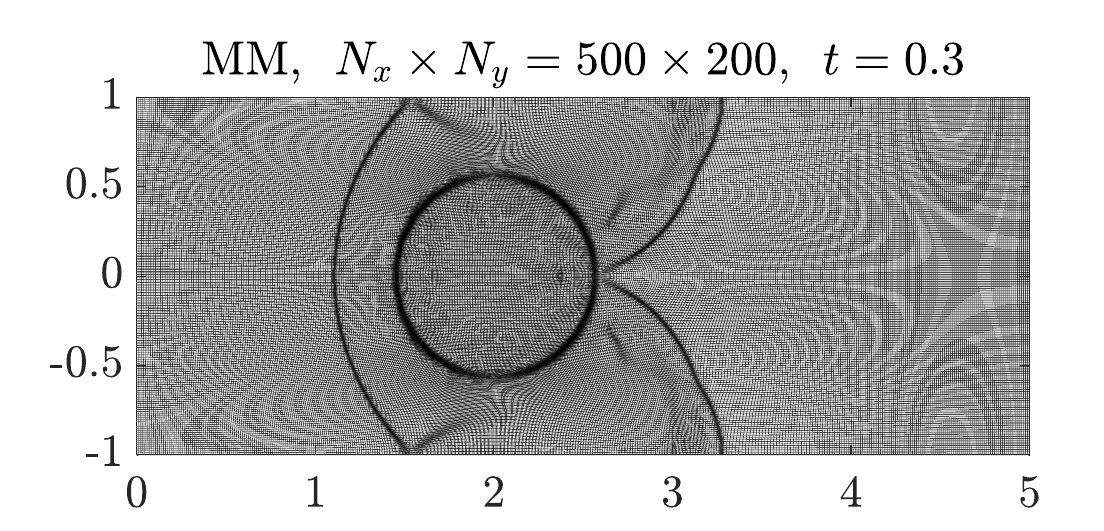}
\includegraphics[width=0.325\textwidth]{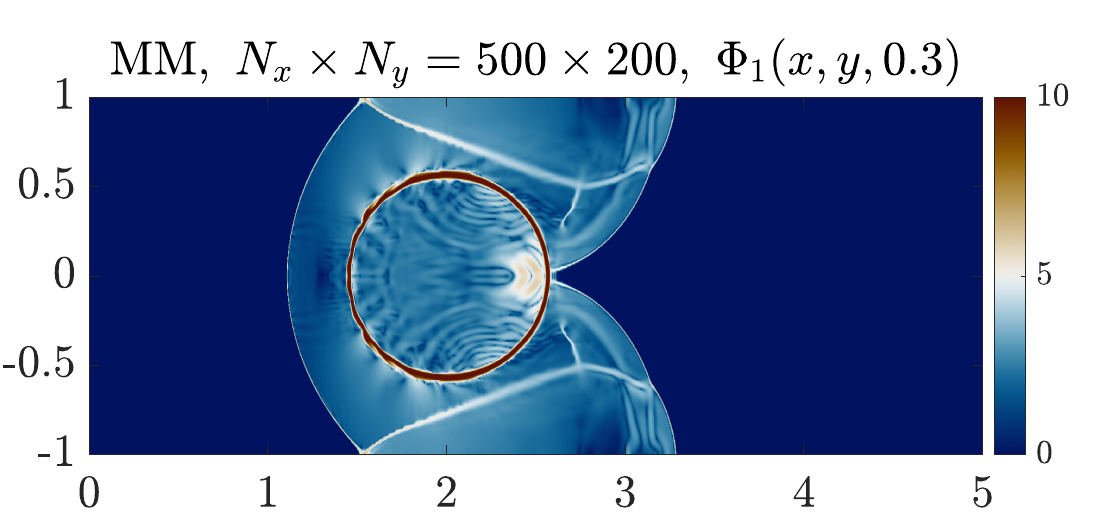}
\includegraphics[width=0.325\textwidth]{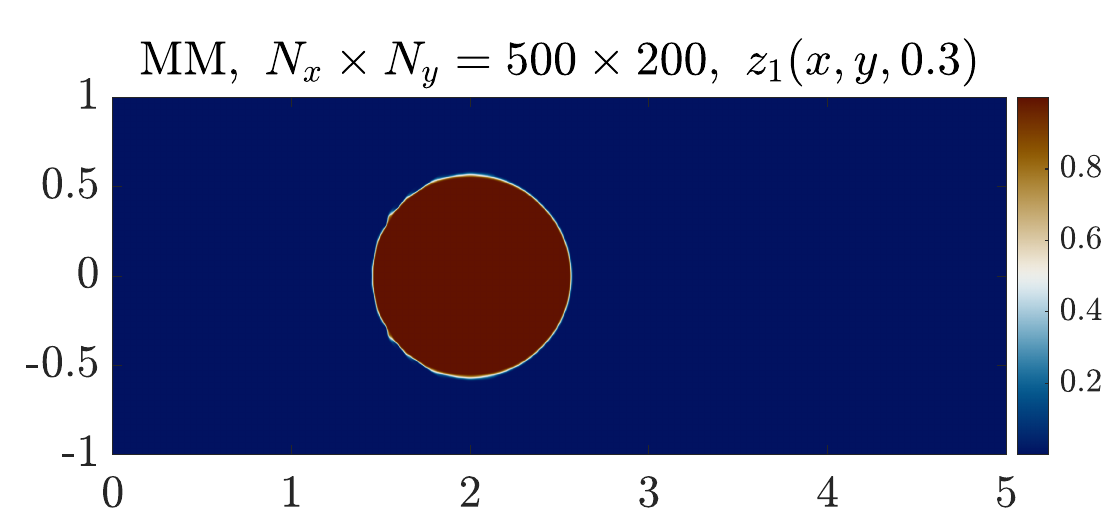} \\

\includegraphics[width=0.325\textwidth]{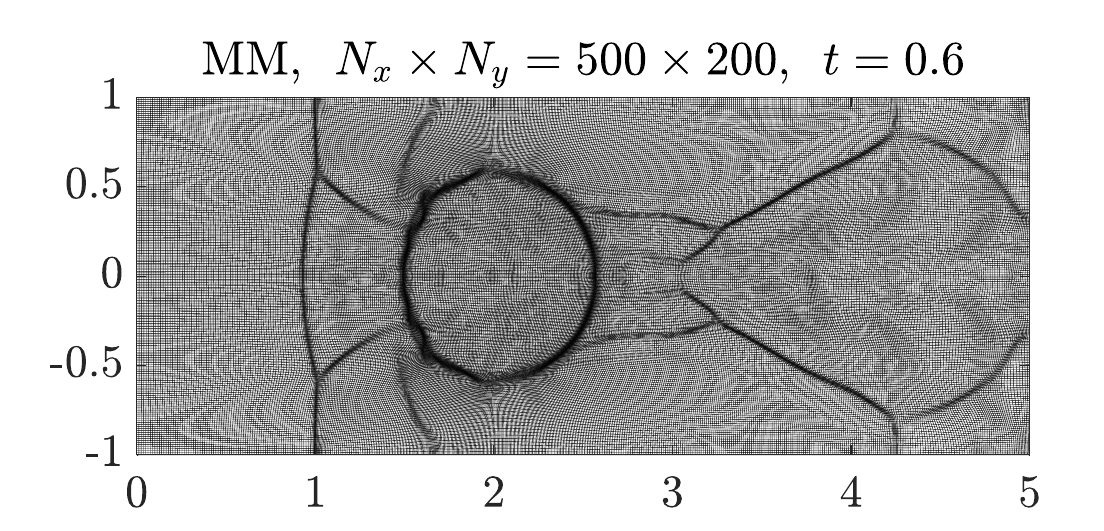}
\includegraphics[width=0.325\textwidth]{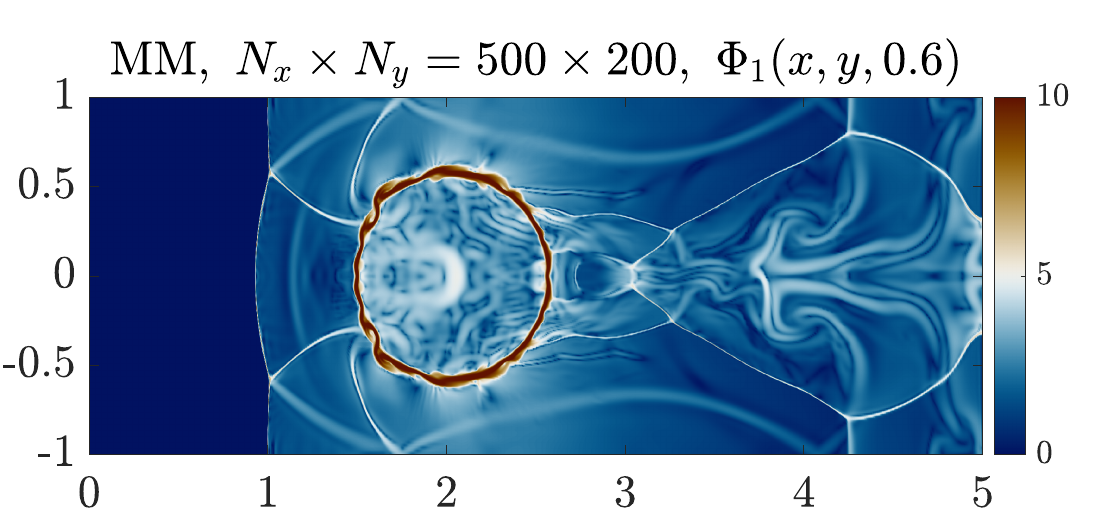}
\includegraphics[width=0.325\textwidth]{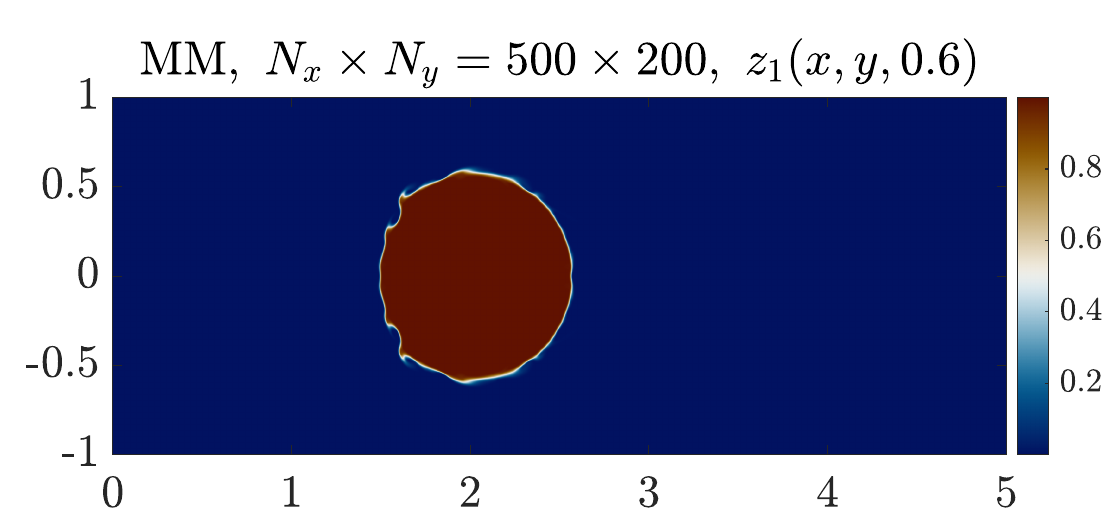} \\

\includegraphics[width=0.325\textwidth]{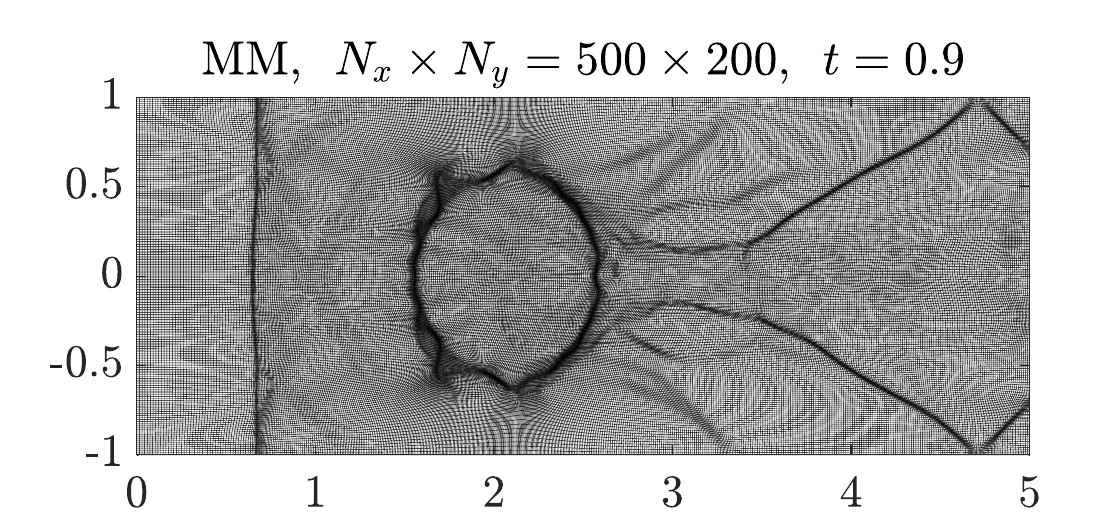}
\includegraphics[width=0.325\textwidth]{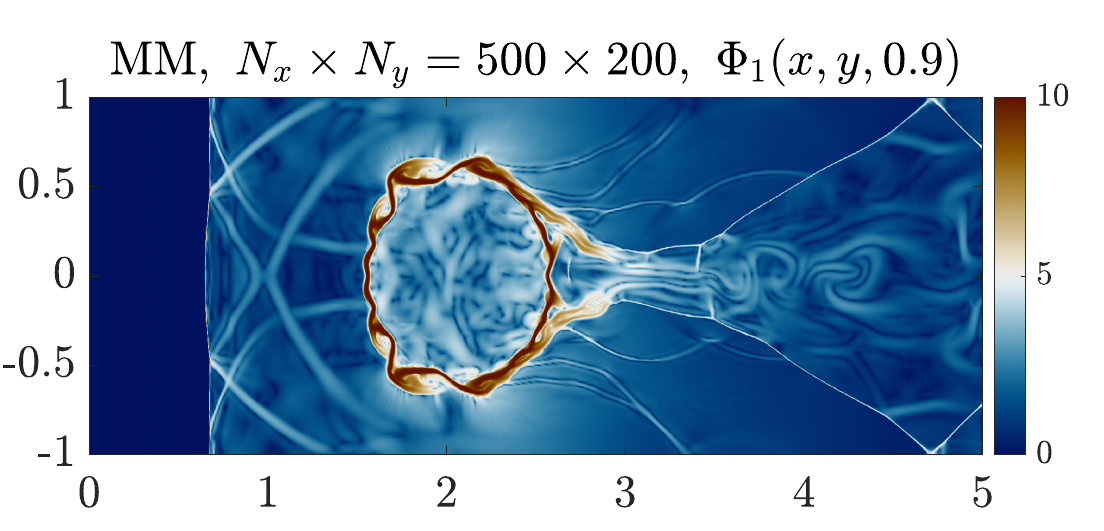}
\includegraphics[width=0.325\textwidth]{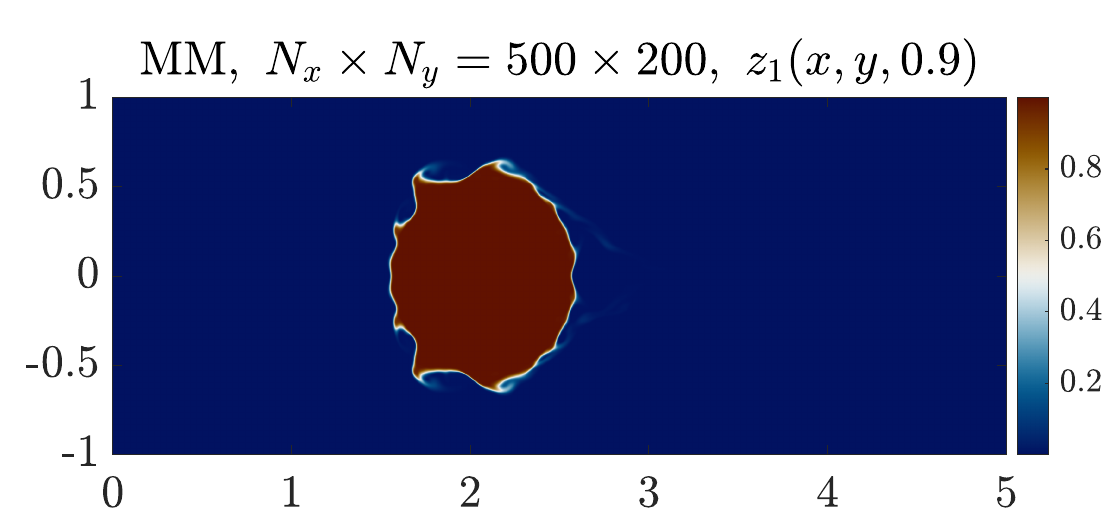}
\caption{Example \ref{Ex:SWC}. From top to bottom: output time instants $t = 0.3$, $0.6$, and $0.9$. From left to right: adaptive meshes (first column), Schlieren images of density (second column) and volume fraction contours (third column) obtained by the BP AMM-PCCU scheme using $500\times 200$ cells. \label{Fig:SWC-MM-500}}
\end{figure}

Figure \ref{Fig:SWC-MM-500} presents the adaptive meshes, Schlieren images of mixture density, and volume fraction computed by the BP AMM-PCCU scheme using $500\times 200$ cells at $t=0.3$, $0.6$, and $0.9$. Here, the shading function defining Schlieren images is taken as $\Phi_1$. The chosen monitor function effectively identifies shock waves and gas-water interfaces. By adaptively concentrating mesh points near these structures, the BP AMM-PCCU scheme produces numerical solutions with high resolution.

\begin{figure}[ht!]
\centering
\includegraphics[width=0.48\textwidth]{SWC_MM_Schlieren_500_3} \quad
\includegraphics[width=0.48\textwidth]{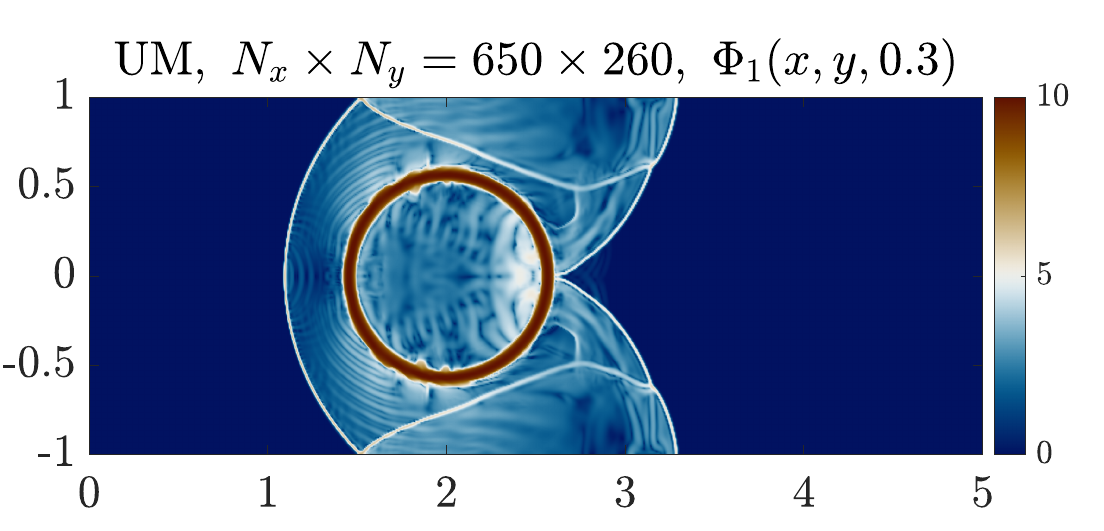} \vspace{+5pt} \\

\includegraphics[width=0.48\textwidth]{SWC_MM_Schlieren_500_6} \quad
\includegraphics[width=0.48\textwidth]{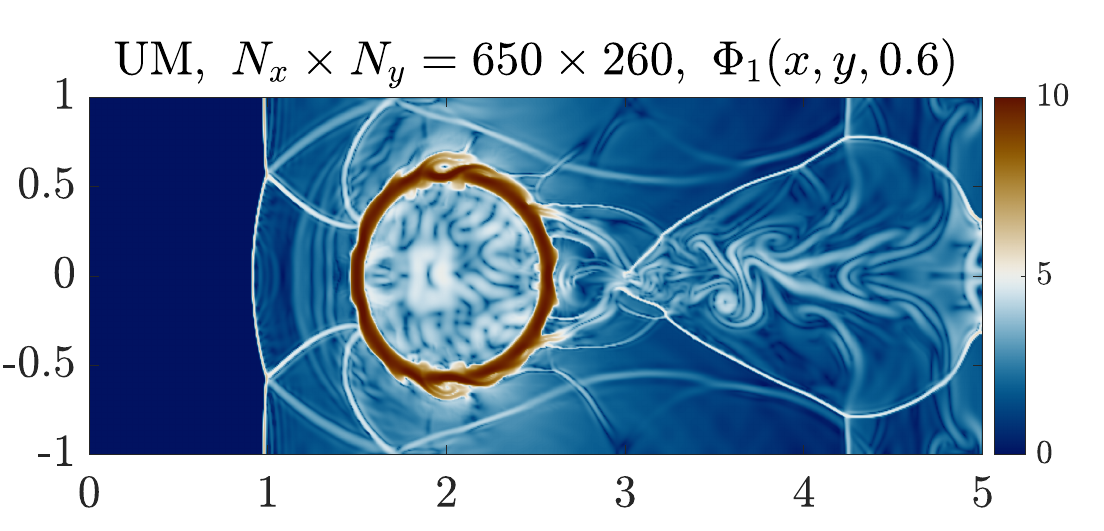} \vspace{+5pt} \\

\includegraphics[width=0.48\textwidth]{SWC_MM_Schlieren_500_9} \quad
\includegraphics[width=0.48\textwidth]{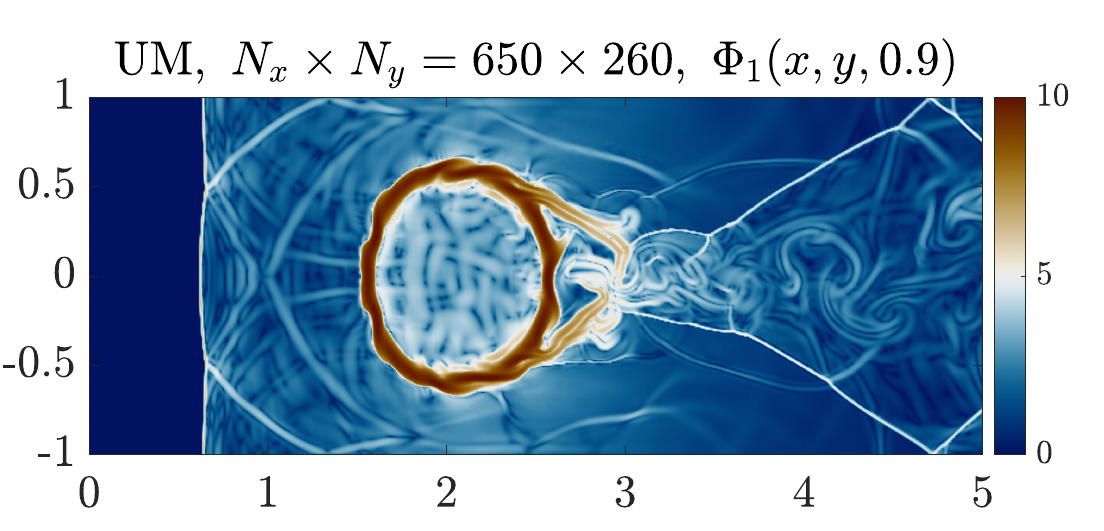}
\caption{Example \ref{Ex:SWC}. From top to bottom: output time instants $t = 0.3$, $0.6$, and $0.9$. From left to right: Schlieren images of density obtained by the BP AMM-PCCU scheme (left) using $500\times 200$ cells and the BP UM-PCCU scheme (right) using $650\times 260$ cells. \label{Fig:SWC-Compare-Schlieren}}
\end{figure}

\begin{figure}[ht!]
\centering
\includegraphics[width=0.48\textwidth]{SWC_MM_Vol_500_3} \quad
\includegraphics[width=0.48\textwidth]{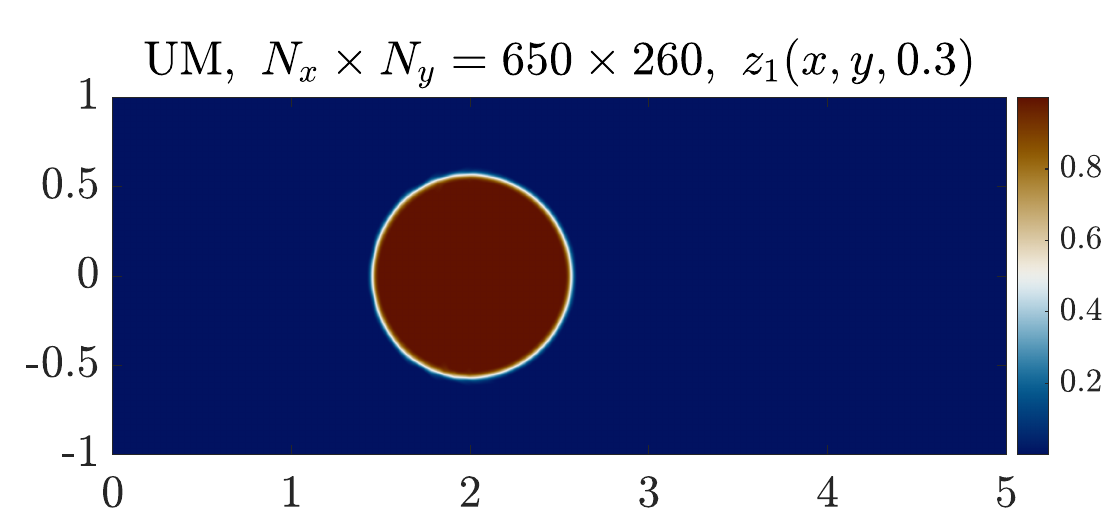} \vspace{+5pt} \\

\includegraphics[width=0.48\textwidth]{SWC_MM_Vol_500_6} \quad
\includegraphics[width=0.48\textwidth]{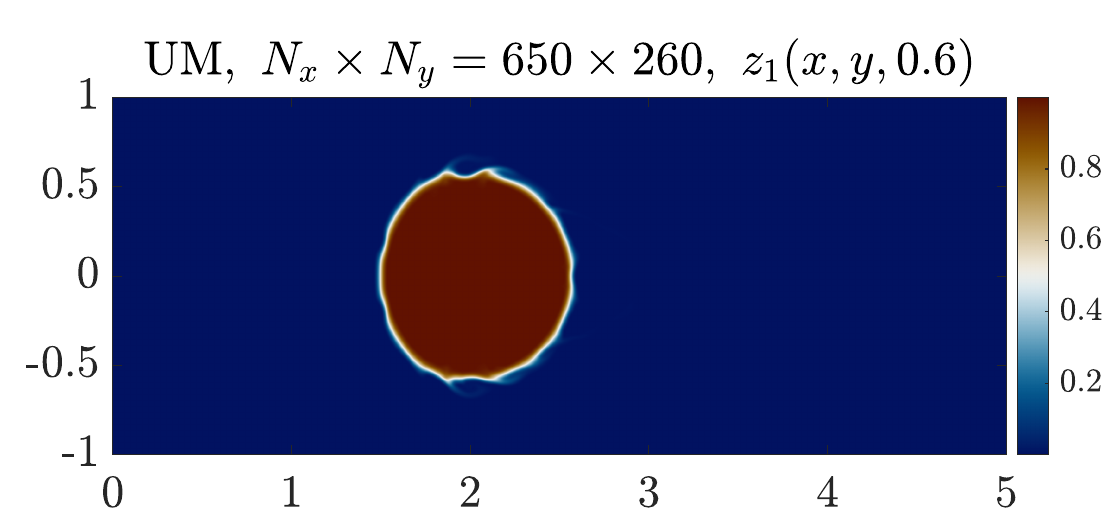} \vspace{+5pt} \\

\includegraphics[width=0.48\textwidth]{SWC_MM_Vol_500_9} \quad
\includegraphics[width=0.48\textwidth]{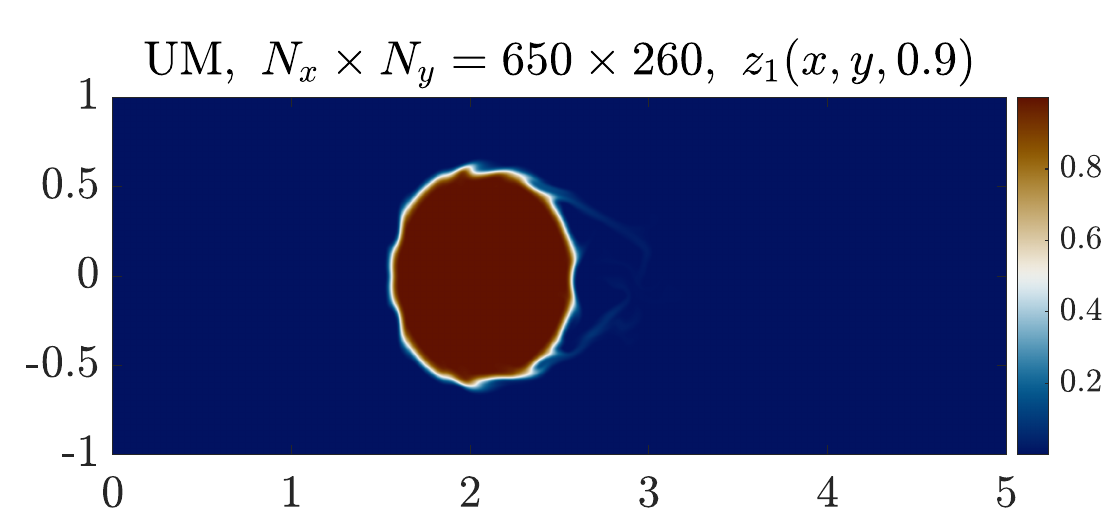}
\caption{Example \ref{Ex:SWC}. From top to bottom: output time instants $t = 0.3$, $0.6$, and $0.9$. From left to right: volume fraction contours obtained by the BP AMM-PCCU scheme (left) using $500\times 200$ cells and the BP UM-PCCU scheme (right) using $650\times 260$ cells. \label{Fig:SWC-Compare-Vol}}
\end{figure}

To assess computational efficiency of the BP AMM-PCCU scheme, we compare these results with those obtained by the BP UM-PCCU scheme using $650\times 260$ cells. Figures \ref{Fig:SWC-Compare-Schlieren} and \ref{Fig:SWC-Compare-Vol} show the comparisons of the Schlieren images and volume fraction contours, respectively. As reported in Table \ref{Tab:CPU-Time-SWC}, the two computations require essentially the same CPU time. At this comparable computational cost, the BP AMM-PCCU scheme resolves shock waves and material interfaces more sharply while using fewer cells. This demonstrates the efficiency of the BP AMM-PCCU scheme.

\begin{table}[htb!]
\caption{Example \ref{Ex:SWC}. CPU times of the BP AMM-PCCU and BP UM-PCCU schemes.}
\label{Tab:CPU-Time-SWC}
\begin{center}
\begin{tabular}{c|cc} 
\hline

Mesh Info.
&AMM-PCCU, $N_x\times N_y=500\times 200$
&UM-PCCU,  $N_x\times N_y=650\times 260$
\\ \hline

CPU Time (s)
&$37947$
&$40755$
\\ \hline
\end{tabular}
\end{center}
\end{table}

\section{Conclusion}
In this paper, we have developed a bound-preserving adaptive moving-mesh path-conservative central-upwind (BP AMM-PCCU) scheme for two-dimensional hyperbolic systems with non-conservative products.
The underlying AMM-PCCU scheme satisfies the discrete geometric conservation law (D-GCL), which enables a convex decomposition of the fully-discrete scheme into cell averages and high-order
sub-cell schemes. Bound preservation is then enforced by blending each high-order sub-cell scheme with its first-order BP counterpart while preserving the D-GCL. The resulting BP conditions depend only on the first-order sub-cell schemes, allowing mild BP restrictions on time-step size. To simplify this construction, we have proposed a flux-localization procedure that combines the contributions of the conservative flux and non-conservative products at each cell interface into a single numerical flux operator, facilitating both the application and analysis of the scheme.

The proposed BP framework is applicable to a broad class of hyperbolic systems with non-conservative products. We have systematically studied its application to the five-equation model of compressible two-medium flows with ideal gas and stiffened gas equations of state. By reformulating the governing equations and choosing a velocity path consistent with the intermediate state in the CU flux, we obtain a discretization that simultaneously
satisfies the D-GCL, preserves the admissible set, and maintains the E-property. The choice of velocity path also allows mild BP restrictions on time-step size.

Extending the proposed BP AMM-PCCU scheme to three dimensions and applying it to other hyperbolic systems with non-conservative products are interesting directions that we plan to explore in future work. We also expect that the proposed flux-localization procedure is capable of facilitating the design of well-balanced schemes for balance laws, such as the shallow water equations and the Euler equations with gravitational fields.

\appendix
\section{Eigen-System}\label{Append:Eigen-System}
The two-dimensional five-equation model can be written into the following quasi-conservative form:
\begin{equation*}
\U_t + (A^x(\U)-B^x(\U))\U_x + (A^y(\U)-B^y(\U))\U_y = 0,
\end{equation*} 
where $A^x(\U) = \frac{\partial\F}{\partial\U}$, $A^y(\U) = \frac{\partial\G}{\partial\U}$, and

\begin{equation*}
\begin{array}{c}
A^x(\U)-B^x(\U) = \begin{bmatrix}
uy_2  &-uy_1  &y_1  &0  &0  &0\\
-uy_2  &uy_1  &y_2  &0  &0  &0\\
\beta-u^2 &\beta-u^2 &\left(2-\frac{1}{\Gamma}\right)u &-\frac{v}{\Gamma} &\frac{1}{\Gamma} &M\\
-uv &-uv &v &u &0 &0\\
u(\beta-H) &u(\beta-H) &H-\frac{u^2}{\Gamma} &-\frac{uv}{\Gamma} &\left(1+\frac{1}{\Gamma} \right)u &uM\\
0 &0 &0 &0 &0 &u
\end{bmatrix}, \vspace{+3pt}\\

A^y(\U)-B^y(\U) = \begin{bmatrix}
vy_2  &-vy_1  &0  &y_1  &0  &0\\
-vy_2  &vy_1  &0  &y_2  &0  &0\\
-uv &-uv &v &u &0 &0\\
\beta-v^2 &\beta-v^2 &-\frac{u}{\Gamma} &\left(2-\frac{1}{\Gamma}\right)v  &\frac{1}{\Gamma} &M\\
v(\beta-H) &v(\beta-H) &-\frac{uv}{\Gamma} &H-\frac{v^2}{\Gamma} &\left(1+\frac{1}{\Gamma} \right)v &vM\\
0 &0 &0 &0 &0 &v
\end{bmatrix},\vspace{+3pt}\\

\Gamma = \dfrac{1}{\gamma-1}, \qquad
\beta = \dfrac{u^2+v^2}{2\Gamma}, \qquad
M=\dfrac{\rhoe{2}-\rhoe{1}}{\Gamma}, \qquad
y_1 = \dfrac{\zrho{1}}{\rho}, \qquad
y_2 = \dfrac{\zrho{2}}{\rho}, \qquad
H = \dfrac{E+p}{\rho}.
\end{array}
\end{equation*}

For an arbitrary unit normal vector $\n=(\cos\theta,\sin\theta)^\top=(n_x,n_y)^\top$, the corresponding directional Jacobian matrix takes the form
\begin{equation*}
\begin{aligned}
\mathcal{A}(\U,\n) &= (A^x(\U)-B^x(\U))n_x + (A^y(\U)-B^y(\U))n_y \vspace{+3pt}\\
&= \begin{bmatrix}
\widehat{u}y_2  &-\widehat{u}y_1  &y_1n_x  &y_1n_y  &0  &0 \vspace{+3pt}\\
-\widehat{u}y_2  &\widehat{u}y_1  &y_2n_x  &y_2n_y  &0  &0 \vspace{+3pt}\\
\beta n_x-u\widehat{u} &\beta n_x-u\widehat{u} &\left(2-\frac{1}{\Gamma}\right)un_x+vn_y &-\frac{v}{\Gamma}n_x+un_y &\frac{1}{\Gamma}n_x &Mn_x \vspace{+3pt}\\
\beta n_y-v\widehat{u} &\beta n_y-v\widehat{u} 
&vn_x-\frac{u}{\Gamma}n_y &un_x+\left(2-\frac{1}{\Gamma}\right)vn_y &\frac{1}{\Gamma}n_y &Mn_y \vspace{+3pt}\\
\widehat{u}(\beta-H) &\widehat{u}(\beta-H) &Hn_x-\frac{u\widehat{u}}{\Gamma} &Hn_y-\frac{v\widehat{u}}{\Gamma} &\left(1+\frac{1}{\Gamma} \right)\widehat{u} &M\widehat{u} \vspace{+3pt}\\
0 &0 &0 &0 &0 &\widehat{u}
\end{bmatrix},
\end{aligned}
\end{equation*}
where $\widehat{u} = un_x + vn_y$ and $\widehat{v} = vn_x - un_y$ denote the rotated velocity components.

The matrix $\mathcal{A}$ admits the eigen-decomposition $\mathcal{A} = \bR\bm{\Lambda}\bL$, where $\bm{\Lambda} = \text{diag}\,(\widehat{u}-c, \widehat{u}, \widehat{u}, \widehat{u}, \widehat{u}, \widehat{u}+c)$. The corresponding left and right eigen-matrices,
$\bL$ and $\bR$, respectively, are given by
\begin{footnotesize}
\begin{equation*}
\bL = \begin{bmatrix}
\dfrac{\beta+\widehat{u}c}{2c^2} &\dfrac{\beta+\widehat{u}c}{2c^2} &-\dfrac{c\Gamma n_x+u}{2c^2\Gamma} &-\dfrac{c\Gamma n_y+v}{2c^2\Gamma} &\dfrac{1}{2c^2\Gamma} &\dfrac{M}{2c^2} \vspace{+3pt}\\
1-\dfrac{y_1\beta}{c^2} &-\dfrac{y_1\beta}{c^2} &\dfrac{y_1 u}{c^2\Gamma} &\dfrac{y_1 v}{c^2\Gamma} &-\dfrac{y_1}{c^2\Gamma} &-\dfrac{y_1 M}{c^2} \vspace{+3pt}\\
-\dfrac{y_2\beta}{c^2} &1-\dfrac{y_2\beta}{c^2}  &\dfrac{y_2 u}{c^2\Gamma} &\dfrac{y_2 v}{c^2\Gamma} &-\dfrac{y_2}{c^2\Gamma} &-\dfrac{y_2 M}{c^2} \vspace{+3pt}\\
0 &0 &0 &0 &0 &1 \vspace{+3pt}\\
-\widehat{v} &-\widehat{v} &-n_y &n_x &0 &0 \vspace{+3pt}\\
\dfrac{\beta-\widehat{u}c}{2c^2} &\dfrac{\beta-\widehat{u}c}{2c^2} &\dfrac{c\Gamma n_x-u}{2c^2\Gamma} &\dfrac{c\Gamma n_y-v}{2c^2\Gamma} &\dfrac{1}{2c^2\Gamma} &\dfrac{M}{2c^2}
\end{bmatrix}, \qquad
\bR = \begin{bmatrix}
y_1  &1 &0 &0 &0 &y_1 \vspace{+3pt}\\
y_2  &0 &1 &0 &0 &y_2 \vspace{+3pt}\\
u-cn_x &u &u &0 &-n_y &u+cn_x \vspace{+3pt}\\
v-cn_y &v &v &0 & n_x &v+cn_y \vspace{+3pt}\\
H-\widehat{u}c &\beta\Gamma &\beta\Gamma &-M\Gamma &\widehat{v} &H+\widehat{u}c \vspace{+3pt}\\
0    &0 &0 &1 &0 &0 
\end{bmatrix}.
\end{equation*}
\end{footnotesize}

\section{Affine-invariant WENO reconstruction}\label{Append:AI-WENO}
In this section, we briefly review the $k$-exact-based WENO reconstruction \cite{DUMBSER2007693,DUMBSER2007204,
HU2016235,Li2012High,Meng2023A,PAN2020109558}, which is adapted to quadrilateral meshes in the present work. Besides, the affine-invariant non-linear weights proposed in \cite{WANG2022630} are incorporated. For a given variable $f$, the reconstruction is performed over each computational cell $C_{j,k}$. We also incorporate the affine-invariant nonlinear weights introduced in \cite{WANG2022630}.

The reconstruction stencil associated with $C_{j,k}$ is defined as $S_{j,k}=\{C_{m,n}\}$, where $m=j-2,\ldots,j+2$ and $n=k-2,\ldots,k+2$. This stencil is further divided into nine sub-stencils
$S_{\widehat{m},\widehat{n}}^\mathrm{sub}
=\{C_{p,q}\}$, where $\widehat{m}=j-1,\ldots,j+1$, $\widehat{n}=k-1,\ldots,k+1$,
$p=\widehat{m}-1,\ldots,\widehat{m}+1$,
and $q=\widehat{n}-1,\ldots,\widehat{n}+1$.

On each sub-stencil $S_{\widehat{m},\widehat{n}}^\mathrm{sub}$, a quadratic polynomial $p_{\widehat{m},\widehat{n}}(x,y)$ is reconstructed using the $k$-exact reconstruction by solving the following least-squares problem:
\begin{equation*}
\begin{array}{l}
p_{\widehat{m},\widehat{n}}(x,y) = \mathop{\arg\min}\limits_{g(x,y)\in P^2}\sum\limits_{\begin{array}{c}
C_{p,q}\in S_{\widehat{m},\widehat{n}}^\mathrm{sub},\\
(p,q)\neq(j,k)
\end{array}}
\dVert{\dfrac{1}{\dvert{C_{p,q}}}\displaystyle\iint_{C{p,q}}g(x,y)\,\md x\md y - \overline{f}_{p,q}}_2^2,\\
\text{subject to}\quad
\displaystyle\iint_{C{j,k}}g(x,y)\,\md x\md y = \overline{f}_{j,k},
\end{array}
\end{equation*}
where $P^2$ denotes the space of polynomials of degree at most $2$.

The final WENO reconstruction polynomial
$p_{j,k}^\mathrm{WENO}(x,y)$ is obtained as a convex combination of nine candidate polynomials:
\begin{equation*}
p_{j,k}^\mathrm{WENO}(x,y) = \sum_{\widehat{m},\widehat{n}} \omega_{\widehat{m},\widehat{n}}p_{\widehat{m},\widehat{n}}(x,y), 
\end{equation*}
where the affine-invariant nonlinear weights are defined by
\begin{equation*}
\omega_{\widehat{m},\widehat{n}} = \frac{\alpha_{\widehat{m},\widehat{n}}}{\sum\alpha_{\widehat{m},\widehat{n}}}, 
\end{equation*}
with
\begin{equation*}
\alpha_{\widehat{m},\widehat{n}} = \frac{\lambda_{\widehat{m},\widehat{n}}}{(\beta_{\widehat{m},\widehat{n}}+\varepsilon\mu^2)^2}, \quad
\lambda_{\widehat{m},\widehat{n}} = \begin{cases}
1000, &(\widehat{m},\widehat{n}) = (j,k),\\
1, &(\widehat{m},\widehat{n}) \neq (j,k),
\end{cases}\quad
\xi = \frac{\sum\limits_{m,n} \dvert{C_{m,n}}\overline{f}_{m,n}}{\sum\limits_{m,n}\dvert{C_{m,n}}}, \quad
\mu = \frac{\sum\limits_{m,n} \dvert{C_{m,n}}\dvert{\overline{f}_{m,n}-\xi}}{\sum\limits_{m,n}\dvert{C_{m,n}}} + 10^{-40}.
\end{equation*}
Here, $\varepsilon=10^{-12}$ is a small positive parameter introduced to avoid division by zero, and the smoothness indicator $\beta_{\widehat{m},\widehat{n}}$ is given by
\begin{equation*}
\beta_{\widehat{m},\widehat{n}} =  \sum_{\dvert{\ell}=1}^2 \displaystyle\iint_{C_{j,k}} \dvert{C_{j,k}}^{\dvert{\ell}} \left(
\frac{\partial^{\dvert{\ell}}}{\partial x^{\ell_1}\partial y^{\ell_2}} p_{\widehat{m},\widehat{n}}(x,y)
\right)^2 \,\md x\md y, 
\end{equation*}
where $\ell = (\ell_1, \ell_2)^\top$, and $\dvert{\ell} = \ell_1 + \ell_2$.

\begin{remark}
The WENO reconstruction is affine-invariant \cite{WANG2022630}, namely
\begin{equation*}
\mathcal{W}[\lambda f + c] = \lambda\mathcal{W}[f] + c,
\end{equation*}
for any constant scaling parameter $\lambda$ and translation $c$.
\end{remark}

\begin{remark}
The WENO reconstruction needs to be performed in characteristic space in order to satisfy the E-property, as well as reducing spurious oscillations.
\end{remark}

\bibliographystyle{siam}
\bibliography{Reference}

\end{document}